\documentclass[11pt]{article}
\usepackage[a4paper,margin=27mm]{geometry}
\usepackage{amsmath,amssymb,amsthm,hyperref}
\numberwithin{equation}{section}
\hypersetup{colorlinks=true,linkcolor=blue,urlcolor=blue,citecolor=blue,pdftitle={Global stability, sharp local asymptotics and two-point concentration for the Euclidean Onofri inequality},pdfauthor={Wenjing Chen and Shengbing Deng}}
\newtheorem{theorem}{Theorem}[section]
\newtheorem{proposition}[theorem]{Proposition}
\newtheorem{lemma}[theorem]{Lemma}
\newtheorem{corollary}[theorem]{Corollary}
\theoremstyle{remark}\newtheorem{remark}[theorem]{Remark}
\title{Global stability, sharp local asymptotics and two-point concentration for the Euclidean Onofri inequality}
\author{Wenjing Chen and Shengbing Deng\\
School of Mathematics and Statistics\\
Southwest University, Chongqing 400715, People's Republic of China\\
\texttt{wjchen@swu.edu.cn}, \texttt{shbdeng@swu.edu.cn}}
\date{}
\begin{document}\maketitle
\begin{abstract}
For $N\ge3$ we prove global stability for the Euclidean Onofri inequality
\[
 S(u):=\log\int e^u\,d\mu-\int u\,d\mu\le F(u),
\]
where $F$ is the relative $N$-Dirichlet energy at an $N$-Liouville
profile of mass $M$ and $\mu$ is its normalized measure.
The deficit is comparable to a mixed energy minimized over extremals.
Fixing the quadratic weight at the reference profile invalidates both bounds.
For the gradient distance $d_N$ to the extremals, $Q=(F-S)/d_N^N$ satisfies
$\inf_{d_N>0}Q<\liminf_{d_N\to0}Q=\liminf_{d_N\to\infty}Q$.
We also prove a sharp logarithmic bound for the optimized reverse entropy.

Under translation and dilation moment constraints, $2S\le F+A_N$
holds with a two-bubble remainder. The sharp low-energy slope of $S$
relative to $F$ exceeds $1/2$ exactly for $N\ge5$, yet $A_4>0$ is necessary.
For balanced sequences with $F\to\infty$ and $S/F\to1/2$,
every joint limit of the mass and
energy measures has two common atoms, each carrying half the energy.
We estimate both concentration scales. Even for fixed atoms at $0$ and
$\infty$, the possible limits of $\|\nabla u\|_{L^N}^N/(NM F(u))$
fill $[N/(2(N-1)),1]$.
\end{abstract}



\section{Introduction}
\label{sec:introduction}

We study how the Euclidean Onofri deficit controls the distance to its
extremals in dimension $N\geq3$. The reference profile solves the finite-mass
$N$-Liouville equation
\begin{equation}\label{eq:intro-liouville}
 -\Delta_N U=e^U\quad\hbox{in }\mathbb R^N,
 \qquad \int_{\mathbb R^N}e^U\,dx<\infty,
 \qquad \Delta_N U=\operatorname{div}(|\nabla U|^{N-2}\nabla U).
\end{equation}
Its standard solution is
\begin{equation*}
 q=\frac{N}{N-1},\qquad
 U(x)=\log\frac{N(Nq)^{N-1}}{(1+|x|^q)^N},\qquad
 M=|\mathbb S^{N-1}|(Nq)^{N-1}.
\end{equation*}
Thus $M=\int e^Udx$. Set
\[
 d\mu=M^{-1}e^Udx=\frac{dx}{|B_1|(1+|x|^q)^N},
 \qquad
 R_N(A,B)=|A+B|^N-|A|^N-N|A|^{N-2}A\cdot B.
\]
The corresponding Euclidean Onofri deficit is
\begin{equation*}
 \begin{split}
 \mathcal D_N(u)&=F(u)-S(u),\\
 F(u)&=\frac1{NM}\int_{\mathbb R^N}R_N(\nabla U,\nabla u)\,dx,\\
 S(u)&=\log\int_{\mathbb R^N}e^u\,d\mu-\int_{\mathbb R^N}u\,d\mu.
 \end{split}
\end{equation*}

Del Pino and Dolbeault \cite{DelPinoDolbeault2013} obtained $S(u)\leq F(u)$
as a limit of Gagliardo--Nirenberg inequalities. For $N=2$ this is
Onofri's inequality \cite{Onofri1982,DolbeaultEstebanJankowiak2015},
dual to the logarithmic Hardy--Littlewood--Sobolev inequality
\cite{CarlenLoss1992}. For $N>2$ the relative energy contains the
nonlinear remainder $R_N$. The inequality also admits a transport proof
\cite{AguehBoroushakiGhoussoub2017} and weighted extensions \cite{LamLu2018}.
To study its deficit we use the energy space identified by Borgia,
Cingolani and Mancini \cite{BorgiaCingolaniMancini2025}. They related the
Euclidean inequality to the sharp logarithmic Moser--Trudinger inequality
on balls \cite{Trudinger1967,Moser1971,CarlesonChang1986}. For the bounded-domain
and trace problems see \cite{ChenLuWang2025,DouHanYuanZhou2025}.

The finite-mass solutions of \eqref{eq:intro-liouville} form the family
\[
 U_{\lambda,a}(x)=U(\lambda(x-a))+N\log\lambda,
 \qquad \lambda>0,\quad a\in\mathbb R^N,
\]
by the classification of Esposito \cite{Esposito2018}
(Chen and Li \cite{ChenLi1991} in dimension two).
Borgia, Cingolani, Fi\~nana Aranega and Mancini
\cite[Theorem~1.3 and Proposition~3.10]{BorgiaCingolaniFinanaMancini2026} identified
the corresponding Onofri extremals and proved invariance under
translations and dilations. Modulo constants, the extremals form an $(N+1)$-parameter family.

For the Sobolev inequality, Bianchi and Egnell
\cite{BianchiEgnell1991} obtained a quadratic remainder.
For the $p$-Dirichlet energy, the gradient estimates of
Figalli and Neumayer \cite{FigalliNeumayer2019} and
Figalli and Zhang \cite{FigalliZhang2022} also account for the
$p$th-order term. In weighted problems, the spectrum of the
linearization enters the remainder estimates both for fourth-order
Hardy--H\'enon inequalities and for $p$-Laplace inequalities
\cite{DengTian2023,DengTian2025}.

At the planar Onofri endpoint, Carlen
\cite[Theorem~4.3]{Carlen2025} used the inequality of Gui and
Moradifam \cite{GuiMoradifam2018} to bound both the gradient
distance and the reverse relative entropy. The higher-dimensional
spherical problem uses Beckner's conformal operator
\cite{Beckner1993}. For that functional, Chen, Lu and Tang
\cite{ChenLuTang2023} proved local stability and showed that the
corresponding global bound fails for their choice of distance.
Related global estimates for the Chang--Gui and CR Onofri functionals
appear in \cite{GhoshKarmakar2025,ChenLu2026CR}.

For the Euclidean functional, the Hessian at a bubble contains
the weight $|\nabla U_{\lambda,a}|^{N-2}$. This weight vanishes
at the center and decays at infinity. We measure the error by
a quadratic form at the comparison extremal and an unweighted
$N$-Dirichlet integral. With $e_r=x/|x|$ for $x\ne0$, set
\begin{equation*}
 \begin{split}
 A_U(x)&=|\nabla U|^{N-2}(I+(N-2)e_r\otimes e_r),\\
 B(u,v)&=\int_{\mathbb R^N}A_U\nabla u\cdot\nabla v\,dx,
 \qquad B(u)=B(u,u),\\
 P(u)&=\int_{\mathbb R^N}|\nabla u|^N\,dx,
 \qquad \mathcal R(u)=B(u)+P(u),\\
 X&=\{u\in L^1(\mu):\ \nabla u\in L^N(\mathbb R^N),\ B(u)<\infty\}.
 \end{split}
\end{equation*}
We equip $X$ with the norm
$\|u\|_X=\|u\|_{L^1(\mu)}+P(u)^{1/N}+B(u)^{1/2}$.
Gradients are understood distributionally.
The value of $A_U$ at the origin is immaterial.
For $T(x)=\lambda(x-a)$, put
\begin{equation*}
 h_T=U\circ T+N\log\lambda-U,
 \qquad G_Tu=u\circ T+h_T.
\end{equation*}
The equality set is
$\mathcal M=\{h_T+c:T(x)=\lambda(x-a),\ c\in\mathbb R\}$.
Define
\begin{equation*}
 r(u)=\inf_T\mathcal R(G_Tu),
 \qquad d_N(u)=\inf_{w\in\mathcal M}\|\nabla(u-w)\|_{L^N}.
\end{equation*}
Both quantities are invariant under $G_T$ and addition of constants.
A change of variables gives
\begin{equation}\label{eq:intro-moving-distance}
 r(u)=\inf_{\lambda,a}
 \left\{\int A_{U_{\lambda,a}}
 \nabla(u-h_{\lambda,a})\cdot\nabla(u-h_{\lambda,a})\,dx
 +\int|\nabla(u-h_{\lambda,a})|^N\,dx\right\}.
\end{equation}
Here $h_{\lambda,a}=U_{\lambda,a}-U$ and $A_{U_{\lambda,a}}$ is the
Hessian of $|\xi|^N/N$ at $\nabla U_{\lambda,a}$.
In particular, $r(u)\geq d_N(u)^N$.
We call $r$ the minimized mixed energy. If $r_0$ denotes the same infimum with
$A_{U_{\lambda,a}}$ replaced by $A_U$, Proposition~\ref{prop:fixed-weight}
gives
\[
 \inf_{u\in X\setminus\mathcal M}\frac{\mathcal D_N(u)}{r_0(u)}=0,\qquad
 \sup_{u\in X\setminus\mathcal M}\frac{\mathcal D_N(u)}{r_0(u)}=\infty .
\]

Write $\mu_{\lambda,a}=e^{U_{\lambda,a}}/M$ and
$\mu(x)=e^{U(x)}/M$ for the Lebesgue densities. Put
\[
 \rho_u(x)=\frac{e^{u(x)}\mu(x)}{\int e^u\,d\mu},\qquad
 \operatorname{KL}(f\|g)=\int f\log(f/g)\,dx.
\]
Write $Z=(Z_0,\ldots,Z_N)=(N+x\cdot\nabla U,\partial_1U,\ldots,\partial_NU)$.
The optimized reverse entropy is
\[
 S_*(u)=\inf_T S(G_Tu)=\inf_{\lambda,a}\operatorname{KL}(\mu_{\lambda,a}\|\rho_u).
\]
For $T(x)=\lambda(x-a)$ put
$v=G_{T^{-1}}u-\int G_{T^{-1}}u\,d\mu$.
Both orders of relative entropy admit minimizers over similarities.
By Lemmas~\ref{lem:global-orbit-minimizers} and
\ref{lem:global-balanced-representative}, the first variations give
\[
 \begin{aligned}
 T\ \text{minimizes }\operatorname{KL}(\mu_{\lambda,a}\|\rho_u)
   &\quad\Longrightarrow\quad \int vZ\,d\mu=0,\\
 T\ \text{minimizes }\operatorname{KL}(\rho_u\|\mu_{\lambda,a})
   &\quad\Longrightarrow\quad \int Z\rho_v\,dx=0 .
 \end{aligned}
\]
The first condition removes the translation and dilation modes.
We call $v$ balanced if $\int v\,d\mu=0$ and $\int Z\rho_v\,dx=0$.
On $\mathbb S^N=\mathbb R^N\cup\{\infty\}$ the vector $Z$ extends
continuously by $Z(\infty)=(-q,0,\ldots,0)$. Since $Z$ never vanishes,
a balanced probability cannot concentrate at a single point.

\begin{theorem}[Global nonlinear stability]\label{thm:global}
Let $N\geq3$. There are $c_N,C_N>0$ such that
\begin{equation}\label{eq:intro-global-stability}
 c_Nr(u)\leq\mathcal D_N(u)\leq C_Nr(u)
 \qquad(u\in X).
\end{equation}
In particular, $\mathcal D_N(u)\geq c_Nd_N(u)^N$ for every $u\in X$.
\end{theorem}

The sharp local coefficient for the gradient distance comes from
the pointwise convexity estimate of Frank and Seiringer
\cite{FrankSeiringer2008}. For $d_N(u)>0$ and $\delta>0$ write
\begin{equation}\label{eq:intro-gradient-quotients}
 Q(u)=\frac{\mathcal D_N(u)}{d_N(u)^N},\qquad
 C_{\mathrm{glob}}^{\nabla}=\inf_{d_N(u)>0}Q(u),\qquad
 \mathcal C_N(\delta)=\inf_{\substack{d_N(u)>0\\r(u)\leq\delta}}Q(u),
\end{equation}
where the infima are taken over $X$. Let $\sigma_N\in(0,1/2)$ solve
$(1-\sigma_N)^{N-1}=\sigma_N^{N-2}(N-1-\sigma_N)$, and put
$\chi_N=(N-1)\sigma_N^{N-2}$ and $c_*=\chi_N/(NM)$.
In particular, $\chi_3=2-\sqrt2$ and $\chi_4=1/3$.

\begin{theorem}[Gradient coefficients at zero and infinity]\label{thm:intro-sharp-constant}
For $N\geq3$ we have $0<C_{\mathrm{glob}}^\nabla\leq \mathcal C_N(\delta)<c_*$
for every $\delta>0$ and
\[
 \lim_{\delta\downarrow0}\mathcal C_N(\delta)
 =\lim_{\delta\downarrow0}\inf_{0<d_N(u)\leq\delta}Q(u)
 =\lim_{L\to\infty}\inf_{d_N(u)\geq L}Q(u)=c_* .
\]
If $Q(u_j)\to C_{\mathrm{glob}}^\nabla$, then
\[
 0<\liminf_j d_N(u_j)\leq\limsup_j d_N(u_j)<\infty,\qquad
 \liminf_j S_*(u_j)>0 .
\]
After balancing, a subsequence converges weakly in $X$ to a
nonextremal, with strong convergence in $L^2(\mu)$.
\end{theorem}

Proposition~\ref{prop:topology-separation} separates the neighborhoods
defined by $r$ and $d_N$. We first compute the coefficient as $r\to0$.
For bounded quotients, Theorem~\ref{thm:global-unconditional} then gives
$r(u)=O(d_N(u)^N)$. At large distances we use
\[
 c_*d_N(u)^N\leq\inf_T F(G_Tu)=\mathcal D_N(u)+S_*(u)
\]
and the logarithmic estimate below. Theorem~\ref{thm:escape} gives
a quantitative bound at infinity. These estimates exclude both
endpoints for minimizing sequences. They leave attainment of
$C_{\mathrm{glob}}^\nabla$ open. In fact $Q$ fails to be weakly
lower semicontinuous by Proposition~\ref{prop:oscillations}.

K\"onig \cite{Konig2023} obtained a strict comparison for the
Bianchi--Egnell quotient. For the Onofri quotient, an annular
perturbation realizes equality in the pointwise convexity bound.
Its entropy gives the negative first correction in
Theorem~\ref{thm:strict-gradient}.

\begin{corollary}[Optimal gradient exponent]\label{thm:optimal-exponent}
If $0\ne\psi\in C_c^\infty(B_1)$ and $u_\varepsilon(x)=\varepsilon\psi(x/\varepsilon)$,
then $u_\varepsilon\to0$ in $X$,
$d_N(u_\varepsilon)\sim\varepsilon\|\nabla\psi\|_{L^N}$ and
$\mathcal D_N(u_\varepsilon)\sim\varepsilon^N P(\psi)/(NM)$.
Thus $N$ is optimal even in arbitrarily small $L^\infty$ neighborhoods of zero.
\end{corollary}

\begin{theorem}[Energy structure]\label{thm:intro-near-optimal}
Let $N\geq3$ and let $u_n\in X$ satisfy
\[
 0<d_N(u_n)\longrightarrow0,\qquad
 \frac{\mathcal D_N(u_n)}{d_N(u_n)^N}\to\frac{\chi_N}{NM}.
\]
There are similarities $T_n$ and constants $c_n$ such that
$v_n=G_{T_n}u_n-c_n$ has zero $\mu$-mean,
$B(v_n)+P(v_n)\to0$, and
\[
 \frac{P(v_n)}{d_N(v_n)^N}\to1,\qquad
 \frac{B(v_n)}{P(v_n)}\to\chi_N,\qquad
 \frac{S(v_n)}{P(v_n)}\to0.
\]
For every $\eta>0$,
\[
 \frac1{P(v_n)}
 \int_{\{|\nabla U+\sigma_N\nabla v_n|
               \geq\eta|\nabla v_n|\}}
 |\nabla v_n|^N\,dx\longrightarrow0.
\]
\end{theorem}

\begin{corollary}[Optimized reverse entropy]\label{thm:intro-global}
For every $u\in X$,
\[
 S_*(u)\leq\log\bigl(1+C_N\mathcal D_N(u)\bigr).
\]
For some radial $v_L$ with $\mathcal D_N(v_L)\to\infty$,
$S_*(v_L)=\log\mathcal D_N(v_L)+O_N(1)$.
The infima defining $S_*(u)$, $r(u)$ and $d_N(u)$ are attained.
\end{corollary}

Aubin \cite{Aubin1979} and Chang and Hang \cite{ChangHang2022}
studied moment constraints on the sphere. At order $N/2$,
Zhou and Zou \cite{ZhouZou2026} prove sharp inequalities for
polynomial moments of the round measure.
Here the moments are the infinitesimal generators of translations
and dilations, and $d\mu=M^{-1}e^Udx$. The energy is relative to $U$.

Weighted Poincar\'e estimates and the bounded Jacobi fields are known
\cite{DelPinoDolbeault2013,BorgiaCingolaniFinanaMancini2026,Takahashi2024,CiraoloEspositoLi2026}.
Zhang \cite{Zhang2026Spectrum} computed the Sobolev spectrum for $1<p<N$.
At $p=N$ we identify the closed form and its first transverse mode.
Let $\nu_*$ be the first eigenvalue after the constant,
translation and dilation modes in Corollary~\ref{cor:spectrum-transverse}.
Define
\[
 A_N^{\mathrm{opt}}=\sup_{v\in X\ \mathrm{balanced}}\bigl(2S(v)-F(v)\bigr).
\]

\begin{theorem}[Endpoint inequality and two-bubble remainder]\label{thm:intro-endpoint}
There are $A_N,C_N>0$ such that every balanced $v\in X$ satisfies
\[
 2S(v)\le F(v)+A_N,\qquad
 \inf_{h_1,h_2\in\mathcal M}P(v-h_1-h_2)
 \le C_N\bigl[F(v)-2S(v)+A_N\bigr].
\]
For every $\gamma<1/2$ the supremum of $S(v)-\gamma F(v)$ over the
balanced class is infinite.
At zero energy,
\[
 \lim_{\delta\downarrow0}
 \sup_{\substack{v\in X\ \mathrm{balanced}\\ 0<F(v)\leq\delta}}
 \frac{S(v)}{F(v)}=\frac1{\nu_*}.
\]
For $N\ge5$, $\nu_*<2$. For $N=3,4$, $\nu_*>2$ and
$2S(v)\le(1-\varepsilon_N)F(v)$ for all balanced $v$ of sufficiently
small energy, with $\varepsilon_N>0$. Moreover,
\[
 0<A_N^{\mathrm{opt}}<\infty\quad(N\ge4),\qquad A_4^{\mathrm{opt}}>19/1500.
\]
\end{theorem}

The low-energy slope is determined by the $(0,2)$ eigenspace.
In dimension four the strict low-energy gap coexists with
$2S(v)>F(v)$ at arbitrarily large energies.
Proposition~\ref{prop:four-positive} proves this by taking the maximum
of two translated profiles and adjusting their separation.
Whether $A_3^{\mathrm{opt}}=0$ remains open here.

The gradient remainder uses the constant $A_N$ from
Proposition~\ref{prop:global-balanced-improvement}.
In each of two disjoint spherical annuli we choose a sphere on
which the trace of $v$ is bounded above by $T_i$. Extend
$w_i=(v-T_i)_+$ from the enclosed ball by zero and set $h=v-w_1-w_2$.
At almost every point at most one of $\nabla h,\nabla w_1,\nabla w_2$
is nonzero, so both $F$ and $P$ split exactly.
Averaging Morrey's inequality over the spheres in each annulus gives
$T_i-\int h\,d\mu\le1+C_NP(h)^{1/N}$.
Corollary~\ref{cor:separated-bubbles} treats $k$ separated regions.

Hang \cite[Theorem~2.1]{Hang2022} related exponential mass to energy
atoms on compact manifolds. Here we determine the two limiting
measures and realize every admissible pair.
For balanced $v$ with $F(v)>0$ write
\[
 d\nu_v=\rho_v\,dx,\qquad
 d\omega_v=\frac{R_N(\nabla U,\nabla v)}{NM F(v)}\,dx .
\]

\begin{theorem}[Balanced sequences at high energy]\label{thm:intro-balanced}
Along balanced sequences $v_j$ with $F_j=F(v_j)\to\infty$, the largest
possible limiting value of $S(v_j)/F_j$ is $1/2$.
If $S(v_j)/F_j\to1/2$, every joint weak subsequential limit of
$(\nu_{v_j},\omega_{v_j})$ has the form
\[
 \left(m\delta_{p_1}+(1-m)\delta_{p_2},\,
       \tfrac12\delta_{p_1}+\tfrac12\delta_{p_2}\right),
 \qquad mZ(p_1)+(1-m)Z(p_2)=0,
\]
where $p_1,p_2\in\mathbb S^N$ are distinct and $0<m<1$. Every pair satisfying
this condition occurs. For every such near-sharp sequence there are
$h_{i,j}=U_{\lambda_{i,j},a_{i,j}}-U$, $i=1,2$, such that
\[
 \frac{\|\nabla(v_j-h_{1,j}-h_{2,j})\|_{L^N}}
      {\|\nabla v_j\|_{L^N}}\longrightarrow0.
\]
On each subsequence with a joint limit as above, the same profiles
can be relabeled so that, for each finite $p_i$,
\[
 a_{i,j}\longrightarrow p_i,\qquad
 \frac{\log\lambda_{i,j}}{F_j}\longrightarrow\frac1{2q}.
\]
Set $D_{i,j}=1+|a_{i,j}|+\lambda_{i,j}^{-1}$ for $i=1,2$.
The same choice satisfies
\[
 \frac{N\log D_{i,j}+q\log(\lambda_{i,j}D_{i,j})}{F_j}
 \longrightarrow \tfrac12 .
\]
If $p_i=\infty$, then $D_{i,j}\to\infty$. Moreover,
\[
 \frac q2\le\liminf_j\frac{P(v_j)}{NM F_j}
 \le\limsup_j\frac{P(v_j)}{NM F_j}\le1 .
\]
Both bounds are sharp. Two finite points give the limit one.

For the fixed pair
\[
 \nu=N^{-1}\delta_0+(1-N^{-1})\delta_\infty,\qquad
 \omega=\tfrac12(\delta_0+\delta_\infty),
\]
every $\xi\in[q/2,1]$ occurs as a limit of $P(v_j)/(NM F_j)$,
even with $F_j-2S(v_j)=O_N(1)$. The ratio need not converge.
\end{theorem}

For balanced $v$ with $F_0=F(v)\ge1$ set
\[
 E=1+F_0-2S(v)+A_N,\qquad \theta=(E/F_0)^{1/N}.
\]
Choose the profiles by minimizing the mixed energy for the two
truncations in Corollary~\ref{cor:two-bubble-gradient}.
Write $D_i=1+|a_i|+\lambda_i^{-1}$, $H_i=\log D_i$ and $L_i=\log(\lambda_iD_i)$.
Theorem~\ref{thm:quantitative-scales} gives
\[
 \begin{aligned}
 NH_i+qL_i&=F_0/2+O_N(F_0\theta),\\
 \frac{P(v)}{NM F_0}
 &=1-(N-q)\frac{H_1+H_2}{F_0}+O_N(\theta^2),\\
 \frac q2-C_N\theta&\le\frac{P(v)}{NM F_0}\le 1+C_NE/F_0 .
 \end{aligned}
\]
At each finite limiting atom in Theorem~\ref{thm:intro-balanced},
\[
 \frac{\log\lambda_{i,j}}{F_j}
 =\frac1{2q}+O_N\left((E_j/F_j)^{1/2}\right)
\]
for all sufficiently large $j$. The starting index may depend on
the atom and the subsequence.

For instance, let $N=3$ and $r^{3/2}=5/34$. The points $re$ and $-16re$,
$|e|=1$, admit exponential masses $26/85$ and $59/85$, respectively.
Each carries half of the energy. Indeed, the ratio of the translation
score magnitudes at $-16re$ and $re$ is
$4(1+5/34)/(1+64\cdot5/34)=26/59$, and
$r^{-1/2}+(16r)^{-1/2}=17r/2$ gives dilation balance.

Sections~\ref{sec:preliminaries}--\ref{sec:nonlinear} give the
energy identities, spectrum and local estimate.
Sections~\ref{sec:sobolev-obstruction} and~\ref{sec:sharp-gradient}
treat the gradient quotient. Section~\ref{sec:global} proves the endpoint
inequality, global stability and the two-bubble estimate.
Section~\ref{sec:concentration} gives the limiting measures, the scales
and the sharp gradient bounds. Section~\ref{sec:escape} treats reverse
entropy and the quotient at infinity. Appendix~\ref{sec:dilation-tests}
treats dilation tests and the fixed weight.

\section{Relative energy and the similarity action}
\label{sec:preliminaries}

All integrals without a domain are over $\mathbb R^N$.
The radial and tangential eigenvalues of $A_U$ are
$(N-1)|\nabla U|^{N-2}$ and $|\nabla U|^{N-2}$. Hence
\begin{equation}\label{eq:prelim-form-comparison}
 \int|\nabla U|^{N-2}|\nabla u|^2\,dx
 \leq B(u)\leq(N-1)\int|\nabla U|^{N-2}|\nabla u|^2\,dx.
\end{equation}
Thus the two gradient conditions in $X$ are
\[
 \nabla u\in L^N(dx),\qquad
 |\nabla U|^{(N-2)/2}\nabla u\in L^2(dx).
\]
Together with $u\in L^1(\mu)$ these give the space of
\cite{BorgiaCingolaniMancini2025}.

\begin{lemma}\label{lem:energy-comparison}
There are dimensional constants $c,C>0$ such that
\begin{equation*}
 c(|A|^{N-2}|B|^2+|B|^N)
 \leq R_N(A,B)
 \leq C(|A|^{N-2}|B|^2+|B|^N)
 \quad(A,B\in\mathbb R^N).
\end{equation*}
Thus there are $\alpha_N,\beta_N>0$ such that
\begin{equation}\label{eq:prelim-energy-comparison}
 \alpha_N\mathcal R(u)\leq F(u)\leq\beta_N\mathcal R(u)
 \qquad(u\in X).
\end{equation}
The functional $F$ is continuous on $X$.
\end{lemma}

\begin{proof}
For $f(A)=|A|^N$, Taylor's integral formula gives
\[
 R_N(A,B)=\int_0^1(1-t)D^2f(A+tB)[B,B]\,dt,
\]
where
\[
 D^2f(A)[B,B]
 =N|A|^{N-2}|B|^2+N(N-2)|A|^{N-4}(A\cdot B)^2.
\]
At $A=0$, the expression is defined by continuity.
The upper bound follows from
$|A+tB|^{N-2}\leq C(|A|^{N-2}+|B|^{N-2})$.
For the lower bound take $|A|+|B|=1$ by homogeneity. If $|B|\leq1/4$, then
$|A+tB|\geq1/2$ on $[0,1]$, so $R_N(A,B)\geq c_N|B|^2$.
For $|B|\geq1/4$, strict convexity makes the continuous quotient
$R_N(A,B)/(|A|^{N-2}|B|^2+|B|^N)$ positive on a compact set.
Equation~\eqref{eq:prelim-form-comparison} proves
\eqref{eq:prelim-energy-comparison}.

For continuity, write
\[
 \partial_b R_N(A,b)=Df(A+b)-Df(A),\qquad
 |\partial_b R_N(A,b)|\leq C_N(|A|^{N-2}|b|+|b|^{N-1}).
\]
The second estimate follows by integrating $D^2 f$ along $A+tb$.
Set $A=\nabla U$ and $b=(1-t)\nabla u+t\nabla v$.
Integration in $t$, Cauchy--Schwarz and H\"older's inequality give
\begin{equation}\label{eq:energy-continuity}
\begin{aligned}
 |F(u)-F(v)|\leq C\bigl[&
 (B(u)^{1/2}+B(v)^{1/2})B(u-v)^{1/2}\\
 &+(P(u)^{(N-1)/N}+P(v)^{(N-1)/N})P(u-v)^{1/N}\bigr].
\end{aligned}
\end{equation}
\end{proof}

We use the Euclidean Onofri inequality
\begin{equation}\label{eq:prelim-onofri}
 S(u)\leq F(u)\qquad(u\in X).
\end{equation}
For $C_c^\infty$ functions see \cite{DelPinoDolbeault2013}.
Borgia, Cingolani and Mancini \cite{BorgiaCingolaniMancini2025}
extended the inequality to $X$.

\begin{lemma}\label{lem:prelim-exponential-continuity}
For every $L,t>0$,
\[
 \sup_{\|u\|_X\leq L}\int e^{t|u|}\,d\mu<\infty.
\]
The functionals $S$ and $\mathcal D_N$ are continuous on $X$.
\end{lemma}

\begin{proof}
For $t>0$, apply \eqref{eq:prelim-onofri} to $tu$ and $-tu$.
Lemma~\ref{lem:energy-comparison} gives
\[
 \int e^{t|u|}\,d\mu
 \leq 2\operatorname{exp}\left(
 t\left|\int u\,d\mu\right|+C_N(t^2B(u)+t^NP(u))\right).
\]
If $u_n\to u$ in $X$, then $u_n\to u$ in $\mu$-measure and
$\sup_n\int e^{2|u_n|}\,d\mu<\infty$.
Vitali's theorem gives $e^{u_n}\to e^u$ in $L^1(\mu)$. Hence
$S(u_n)\to S(u)$. Lemma~\ref{lem:energy-comparison} gives the
continuity of $\mathcal D_N$.
\end{proof}

\begin{proposition}[Equality cases]\label{thm:equality}
For $u\in X$, $\mathcal D_N(u)=0$ if and only if $u\in\mathcal M$.
\end{proposition}

\begin{proof}
This is the nonsingular case of \cite{BorgiaCingolaniFinanaMancini2026}.
We give the argument in our normalization. Suppose $\mathcal D_N(u)=0$.
Put $J(A)=|A|^{N-2}A$ and $W=U+u-\log\int e^u\,d\mu$.
For $\psi\in C_c^\infty(\mathbb R^N)$ the first variation gives
\[
 \frac1M\int [J(\nabla W)-J(\nabla U)]\cdot\nabla\psi\,dx
 =\int\psi\rho_u\,dx-\int\psi\,d\mu .
\]
Since $e^W=M\rho_u$ and $-\Delta_NU=e^U$,
\[
 \int J(\nabla W)\cdot\nabla\psi\,dx=\int e^W\psi\,dx,
 \qquad \int e^W\,dx=M.
\]
By Lemma~\ref{lem:prelim-exponential-continuity}, $W\in W^{1,N}_{\rm loc}$
and $e^W\in L^p_{\rm loc}$ for all finite $p\ge1$.
By density the weak equation holds for every
$\psi\in W^{1,N}_0(B)$ on every ball $B$.
The finite-mass classification \cite[Theorem~1.1]{Esposito2018}
gives $W=U_{\lambda,a}$.

Conversely, put $h=U_{\lambda,a}-U$. For $r=|x|$,
\[
 h+q\log\lambda=N\log\frac{1+r^q}{\lambda^{-q}+|x-a|^q},\qquad
 \nabla U_{\lambda,a}
 =-Nq\frac{x-a}{|x-a|^2}
 \frac{|x-a|^q}{\lambda^{-q}+|x-a|^q}.
\]
Thus $h+q\log\lambda=O(r^{-1})$ and $\nabla h=O(r^{-2})$
at infinity, locally uniformly in $(\lambda,a)$. Both $h$ and
$\nabla h$ are locally bounded. Hence $h\in X$ and a change of
variables gives $\int e^h\,d\mu=1$.
The difference $|\nabla U_{\lambda,a}|^N-|\nabla U|^N$ is
$O(r^{-N-1})$ at infinity. Replacing $B_R$ by $B_R(a)$ in the
first integral costs $O_{\lambda,a}(R^{-1})$. Radial integration yields
\[
 \frac1{NM}\int\bigl(|\nabla U_{\lambda,a}|^N-|\nabla U|^N\bigr)\,dx
 =q\lim_{R\to\infty}\int_R^{\lambda R}
       \left(\frac{t^q}{1+t^q}\right)^N\frac{dt}{t}
 =q\log\lambda .
\]
Test the equation for $U$ on $B_R$ against $h+q\log\lambda$.
The boundary term is $O_{\lambda,a}(R^{-1})$. Therefore
\[
 F(h)=q\log\lambda-\int(h+q\log\lambda)\,d\mu
      =-\int h\,d\mu=S(h).
\]
Both functionals are invariant under addition of constants.
\end{proof}

\begin{lemma}\label{lem:bubble-relative-energy}
For any fixed similarity $T$, $h_T\in X$, $\int e^{h_T}\,d\mu=1$
and $\mathcal D_N(h_T)=0$. Uniformly on compact parameter sets $K$,
\[
 h_T(x)=-q\log\lambda+O_K(|x|^{-1}),\qquad
 \nabla h_T(x)=O_K(|x|^{-2})\qquad (|x|\to\infty).
\]
\end{lemma}
\begin{proof}
The formulas for $h$ and $\nabla U_{\lambda,a}$ in the proof of
Proposition~\ref{thm:equality} apply uniformly on $K$ since $|a|$
and $\lambda^{-1}$ are bounded.
\end{proof}

\begin{lemma}\label{lem:invariance}
For a similarity $T(x)=\lambda(x-a)$, write
$U_T=U\circ T+N\log\lambda=U+h_T$.
The map $G_T$ is an affine homeomorphism of $X$, and
\begin{equation*}
 \mathcal D_N(G_Tu)=\mathcal D_N(u),\qquad
 r(G_Tu)=r(u),\qquad d_N(G_Tu)=d_N(u).
\end{equation*}
Formula~\eqref{eq:intro-moving-distance} holds. Addition of constants
leaves all these quantities unchanged.
\end{lemma}

\begin{proof}
By Lemma~\ref{lem:bubble-relative-energy},
\[
 \lambda^{-N}\mu(T^{-1}y)/\mu(y)=e^{h_{T^{-1}}(y)}\asymp_K1
\]
for $T$ in each compact parameter set $K$. Hence
$\|u\circ T\|_{L^1(\mu)}\le C_K\|u\|_{L^1(\mu)}$.
Critical scaling gives $P(u\circ T)=P(u)$. For $y=Tx$,
$\nabla U_{T^{-1}}(y)=\lambda^{-1}\nabla U(x)$.
Homogeneity of the Hessian yields
\[
 \begin{aligned}
 B(u\circ T)
 &=\lambda^{2-N}\int A_U(T^{-1}y)\nabla u(y)\cdot\nabla u(y)\,dy\\
 &=\int A_{U_{T^{-1}}}\nabla u\cdot\nabla u\,dy\\
 &\leq C_N\bigl[B(u)+P(h_{T^{-1}})^{(N-2)/N}P(u)^{2/N}\bigr].
 \end{aligned}
\]
The last line uses $\nabla U_{T^{-1}}=\nabla U+\nabla h_{T^{-1}}$,
\eqref{eq:prelim-form-comparison} and H\"older's inequality.
Lemma~\ref{lem:bubble-relative-energy} and $G_T^{-1}=G_{T^{-1}}$
prove the homeomorphism assertion.

First take $u\in C_c^\infty$ and put $h=h_T$, $v=u\circ T$.
The exact Bregman identity gives
\begin{align*}
 R_N(\nabla U,\nabla h+\nabla v)
 ={}&R_N(\nabla U,\nabla h)+R_N(\nabla U_T,\nabla v)\\
 &+N\bigl(|\nabla U_T|^{N-2}\nabla U_T
             -|\nabla U|^{N-2}\nabla U\bigr)\cdot\nabla v.
\end{align*}
Since $v$ is compactly supported, integration by parts in the last
term gives
\[
 \frac1M\int
 \bigl(|\nabla U_T|^{N-2}\nabla U_T
             -|\nabla U|^{N-2}\nabla U\bigr)\cdot\nabla v\,dx
 =\int v\,d\mu_T-\int v\,d\mu,
\]
where $d\mu_T=e^{U_T}dx/M$.
Using $\mathcal D_N(h)=0$ and $\int e^h d\mu=1$, we obtain
\[
 \mathcal D_N(h+v)
 =\frac1{NM}\int R_N(\nabla U_T,\nabla v)\,dx
 +\int v\,d\mu_T-\log\int e^v\,d\mu_T.
\]
Changing variables $y=Tx$ gives
$d\mu_T(x)=d\mu(y)$ and $R_N(\nabla U_T,\nabla v)(x)
=\lambda^NR_N(\nabla U,\nabla u)(y)$. Thus
$\mathcal D_N(G_Tu)=\mathcal D_N(u)$.
For general $u\in X$, approximate by smooth compactly supported functions
and use Lemma~\ref{lem:prelim-exponential-continuity}.
The density argument in Proposition~\ref{prop:spectrum-space-compatibility}
uses only cutoffs and the two gradient norms.

The law $G_TG_S=G_{S\circ T}$ gives invariance of $r$.
Since $G_Tu=(u-h_{T^{-1}})\circ T$, we have
\[
 \begin{aligned}
 B(G_Tu)&=\int A_{U_{T^{-1}}}\nabla(u-h_{T^{-1}})
                       \cdot\nabla(u-h_{T^{-1}})\,dx,\\
 P(G_Tu)&=P(u-h_{T^{-1}}).
 \end{aligned}
\]
Minimization over $T$ proves \eqref{eq:intro-moving-distance} and
$d_N(u)^N=\inf_T P(G_Tu)$. The latter expression is invariant.
Additive constants leave all the functionals unchanged.
\end{proof}

\begin{remark}
For invariance of the deficit see also
\cite[Proposition~3.10]{BorgiaCingolaniFinanaMancini2026}.
Rotations preserve $U$ and introduce no further parameters.
\end{remark}

\begin{corollary}\label{cor:prelim-upper-bound}
For every $u\in X$, $\mathcal D_N(u)\leq\beta_Nr(u)$.
Moreover, $r(u)=0$ if and only if $u\in\mathcal M$.
\end{corollary}
\begin{proof}
By invariance, $S\ge0$ and \eqref{eq:prelim-energy-comparison},
\[
 0\le\mathcal D_N(u)=\mathcal D_N(G_Tu)\le F(G_Tu)\le\beta_N\mathcal R(G_Tu).
\]
Take the infimum over $T$. If $r(u)=0$, Proposition~\ref{thm:equality} gives $u\in\mathcal M$. Conversely, $G_{T^{-1}}(h_T+c)=c$ gives $r(h_T+c)=0$.
\end{proof}

\section{The weighted linearized operator}
\label{sec:spectrum}

Throughout this section $N\ge2$. Put $w=|\nabla U|^{N-2}$ for $N>2$,
and $w=1$, $A_U=I$ for $N=2$.

Let $\mathcal H$ be the completion of $C_c^\infty(\mathbb R^N)$ for the
norm
\begin{equation*}
 \|\phi\|_{\mathcal H}^2
 =\int_{\mathbb R^N}\phi^2\,d\mu+\frac{B(\phi)}M.
\end{equation*}
To prove closability in $L^2(\mu)$, suppose that
$\phi_n\to0$ in $L^2(\mu)$ and
$A_U^{1/2}\nabla\phi_n\to G$ in $L^2(dx)$.
On every compact annulus the density of $\mu$ and the eigenvalues of
$A_U$ are bounded above and below by positive constants. Thus
$\nabla\phi_n\to A_U^{-1/2}G$ in $L^2$ there, whereas the
distributional limit on its interior is zero. Exhausting
$\mathbb R^N\setminus\{0\}$ by annuli gives $G=0$ almost everywhere.
We identify $\mathcal H$ with its image in $L^2(\mu)$.
The closed form $M^{-1}B$ defines a nonnegative
self-adjoint operator $T_U$. Its eigenvalue equation is
\begin{equation*}
 B(\phi,\psi)=\nu\int_{\mathbb R^N}e^U\phi\psi\,dx
 \quad\text{for all }\psi\in\mathcal H.
\end{equation*}

\begin{lemma}
\label{lem:spectrum-annular-core}
The space $C_c^\infty(\mathbb R^N\setminus\{0\})$ is a form core for
$\mathcal H$, and the constant function $1$ belongs to $\mathcal H$.
\end{lemma}

\begin{proof}
Direct differentiation gives
\begin{equation}
 \begin{aligned}
 |\nabla U|&=Nq\frac{r^{q-1}}{1+r^q},\\
 w&\asymp r^{(N-2)/(N-1)}\quad(r\downarrow0),\qquad
 w\asymp r^{-(N-2)}\quad(r\to\infty).
 \end{aligned}
 \label{eq:spectrum-weight-asymptotics}
\end{equation}

First take a smooth function supported in a fixed ball.
For $N>2$, use a radial cutoff from zero to one on
$\{\delta<r<2\delta\}$ with derivative bounded by $C/\delta$.
Its weighted Dirichlet energy is at most
$C\delta^{N-2+(N-2)/(N-1)}$. For $N=2$, use instead a logarithmic
cutoff on $\{\delta^2<r<\delta\}$. Its energy is at most
$C/|\log\delta|$. Multiplication by these cutoffs converges in
$\mathcal H$ as $\delta\downarrow0$. This proves the core assertion.

At infinity, take a smooth radial cutoff $\chi_R$ equal to one on $B_R$
and zero outside $B_{R^2}$, with $0\le \chi_R\le1$ and
$|\nabla\chi_R|\leq C/(r\log R)$.
Then
\[
 B(\chi_R)\leq\frac{C}{(\log R)^2}
 \int_R^{R^2}\frac{dr}{r}\leq\frac C{\log R}.
\]
Also, $\chi_R\to1$ in $L^2(\mu)$ because $\mu$ is a probability
measure. Thus $1\in\mathcal H$.
\end{proof}

For $k\geq0$, let
\[
 \lambda_k=k(k+N-2),\qquad
 \kappa_k=\frac{N-1}{N^2}\lambda_k,
\]
and define
\begin{equation}
 a_k=\frac{\sqrt{(N-2)^2+4\kappa_k}-(N-2)}2,
 \qquad b_k=\sqrt{\kappa_k},\qquad s_k=a_k+b_k.
 \label{eq:spectrum-indicial-roots}
\end{equation}
Thus $a_k(a_k+N-2)=b_k^2=\kappa_k$ and $a_k,b_k\geq0$.

\begin{theorem}[Complete weighted spectrum]
\label{thm:spectrum-complete}
The operator $T_U$ has compact resolvent. Its eigenvalues, with the
angular multiplicities, are
\begin{equation}
 \nu_{j,k}=\frac{(j+s_k)(j+s_k+N-1)}N,
 \qquad j,k\in\{0,1,2,\ldots\}.
 \label{eq:spectrum-eigenvalues}
\end{equation}
More precisely, put $t=r^q/(1+r^q)$ and let $Y_{k,\ell}$ range over an
orthonormal basis of spherical harmonics of degree $k$. An
orthogonal eigenbasis is given, up to normalization, by
\begin{equation}
 t^{a_k}(1-t)^{b_k}
 P_{j,k}(t)Y_{k,\ell}(x/|x|),
 \label{eq:spectrum-eigenfunctions}
\end{equation}
where $P_{j,k}$ is the monic polynomial of degree $j$ orthogonal to all
lower-degree polynomials for the measure
\begin{equation*}
 \rho_k(t)\,dt=t^{N-2+2a_k}(1-t)^{2b_k}\,dt,
 \qquad 0<t<1.
\end{equation*}
In particular, the embedding $\mathcal H\hookrightarrow L^2(\mu)$
is compact.
\end{theorem}

\begin{proof}
Let $d\omega$ be the probability surface measure on $\mathbb S^{N-1}$.
For the harmonic coefficients $f_{k,\ell}(r)$ of
$\phi\in C_c^\infty(\mathbb R^N\setminus\{0\})$, Parseval's identity gives
\[
 \int_{\mathbb S^{N-1}}|\partial_r\phi|^2d\omega
   =\sum_{k,\ell}|f'_{k,\ell}(r)|^2,\qquad
 \int_{\mathbb S^{N-1}}|\nabla_\omega\phi|^2d\omega
   =\sum_{k,\ell}\lambda_k|f_{k,\ell}(r)|^2 .
\]
Integration over the supporting annulus gives convergence of the
partial sums in $\mathcal H$. Each angular projection is contractive
in the form norm. Lemma~\ref{lem:spectrum-annular-core} therefore
identifies each sector with the closure of its compactly supported
smooth radial coefficients on $(0,\infty)$.

Fix a normalized harmonic $Y$ of degree $k$. Put
$\phi(x)=f(t)Y(x/r)$ and $t=r^q/(1+r^q)$. Then
\[
 r|U'(r)|=Nqt,\qquad r\,dt/dr=qt(1-t),\qquad
 d\mu=(N-1)t^{N-2}dt\,d\omega .
\]
Integrating the radial and tangential terms separately gives
\begin{align*}
 \int_{\mathbb R^N}\phi^2\,d\mu
 &=(N-1)\int_0^1 t^{N-2}f(t)^2\,dt,
 \\
 \frac{B(\phi)}M
 &=\frac{N-1}{N}\int_0^1
 \left[t^{N-1}(1-t)|f'|^2
 +\frac{\kappa_k t^{N-3}}{1-t}|f|^2\right]dt.
\end{align*}
The second term is absent for $k=0$. Dividing the resulting
Sturm--Liouville equation by $t^{N-2}$ gives
\begin{equation*}
 -t(1-t)f''-[(N-1)-Nt]f'
 +\frac{\kappa_k}{t(1-t)}f=N\nu f.
\end{equation*}

Write $\mathcal L_k$ for the operator on the left. Set
$h_k=t^{a_k}(1-t)^{b_k}$. Since $h_k'/h_k=a_k/t-b_k/(1-t)$,
\[
 \frac{\mathcal L_k h_k}{h_k}
 =s_k(s_k+N-1)
 +\frac{\kappa_k-a_k(a_k+N-2)}t
 +\frac{\kappa_k-b_k^2}{1-t}
 =s_k(s_k+N-1).
\]
For $f=h_kg$, $g\in C_c^\infty(0,1)$, integration by parts gives
\begin{align}
 &\int_0^1\left[t^{N-1}(1-t)|(h_kg)'|^2
 +\frac{\kappa_k t^{N-3}}{1-t}|h_kg|^2\right]dt
 \nonumber\\
 &\hspace{12mm}=
 \int_0^1 t(1-t)\rho_k|g'|^2\,dt
 +s_k(s_k+N-1)\int_0^1\rho_k|g|^2\,dt.
 \label{eq:spectrum-ground-state-identity}
\end{align}
Multiplication by $h_k$ is unitary from $L^2(\rho_k\,dt)$ onto
$L^2(t^{N-2}\,dt)$ and maps $C_c^\infty(0,1)$ onto itself.
Thus \eqref{eq:spectrum-ground-state-identity} identifies the two
form closures.

Let $\rho=t^\alpha(1-t)^\beta$ with $\alpha,\beta\geq0$.
We verify that the Jacobi polynomials of \cite{Szego1975} belong to
the domain of the closure of
\[
 g\longmapsto\int_0^1t(1-t)\rho|g'|^2\,dt,
 \qquad g\in C_c^\infty(0,1),
\]
with the $L^2(\rho\,dt)$ term included in the form norm.
At zero take $\chi_\varepsilon$ increasing from zero to one, linear on
$(\varepsilon,2\varepsilon)$ if $\alpha>0$ and affine in $\log t$
on $(\varepsilon^2,\varepsilon)$ if $\alpha=0$. Then
\[
 \int_0^1 t(1-t)\rho|\chi_\varepsilon'|^2\,dt
 \le C
 \begin{cases}
 \varepsilon^{-2}\int_\varepsilon^{2\varepsilon}t^{1+\alpha}dt
       =O(\varepsilon^\alpha),&\alpha>0,\\
 |\log\varepsilon|^{-2}\int_{\varepsilon^2}^\varepsilon dt/t
       =O(|\log\varepsilon|^{-1}),&\alpha=0 .
 \end{cases}
\]
Use the reflected cutoff with exponent $\beta$ at one.
For each polynomial $P$, boundedness of $P$ and $P'$ gives form
convergence of the cutoff products to $P$. Mollification on the interior
gives the required smooth approximations.

The differential expression on polynomials is
\[
 Jg=-\rho^{-1}\big(t(1-t)\rho g'\big)'
 =-t(1-t)g''-
 [\alpha+1-(\alpha+\beta+2)t]g'.
\]
Let $P_j$ be monic and orthogonal to the polynomials of degree $<j$.
The leading term of $JP_j$ is $j(j+\alpha+\beta+1)t^j$ for $j\ge1$,
and $JP_0=0$. If $\deg Q<j$, then $\deg JQ<j$ (or $JQ=0$).
Since $t(1-t)\rho$ vanishes at both ends,
\[
 \int_0^1 (JP_j)Q\rho\,dt=\int_0^1 P_j(JQ)\rho\,dt=0.
\]
Thus $JP_j=j(j+\alpha+\beta+1)P_j$.
Integration by parts against $C_c^\infty(0,1)$ and density extend
the eigenvalue identity to every form test. Each $P_j$ therefore
belongs to the operator domain. Density of the polynomials in
$L^2(\rho\,dt)$ proves completeness.

Take $\alpha=N-2+2a_k$ and $\beta=2b_k$. By
\eqref{eq:spectrum-ground-state-identity}, the eigenvalues in the
$k$th channel, multiplied by $N$, are
\[
 j(j+N-1+2s_k)+s_k(s_k+N-1)
 =(j+s_k)(j+s_k+N-1).
\]
This proves \eqref{eq:spectrum-eigenvalues} and \eqref{eq:spectrum-eigenfunctions}.
Let $\Pi_L$ project onto the modes $\nu_{j,k}\le L$.
Its rank is finite since $s_k\to\infty$ and each angular degree has
finite multiplicity. For the normalized eigenfunctions $E_{j,k,\ell}$
put $c_{j,k,\ell}=\int fE_{j,k,\ell}\,d\mu$. The spectral theorem for
the closed form gives
\[
 \|f\|_{\mathcal H}^2
   =\sum_{j,k,\ell}(1+\nu_{j,k})|c_{j,k,\ell}|^2 .
\]
In particular,
\[
 \|(I-\Pi_L)f\|_{L^2(\mu)}^2\leq(1+L)^{-1}\|f\|_{\mathcal H}^2 .
\]
Thus $\mathcal H\hookrightarrow L^2(\mu)$ is compact. The eigenvalues
of $(I+T_U)^{-1}$ are $(1+\nu_{j,k})^{-1}$, so the resolvent is compact.
\end{proof}

\begin{remark}[Relation to the subcritical spectrum]
\label{rem:spectrum-subcritical}
Fix $k,j$ and take $p<N$ close to $N$. Put
\[
 q_p=\frac{p}{p-1},\qquad p^*=\frac{Np}{N-p},\qquad
 v_p(r)=(1+r^{q_p})^{-(N-p)/p}.
\]
For comparison with \cite[Theorem~1.1]{Zhang2026Spectrum}, use the
linearized $p$-Dirichlet form at $v_p$ with weight $v_p^{p^*-2}$
in the denominator. In $t=r^{q_p}/(1+r^{q_p})$ the radial measure
$v_p^{p^*-2}r^{N-1}dr$ is proportional to $t^{A_p}(1-t)^{B_p}dt$,
where
\[
 A_p=N/q_p-1,\qquad B_p=1-N/p,\qquad
 c_{k,p}=(p-1)\lambda_k/p^2.
\]
For $k>0$, let $a_{k,p},b_{k,p}$ be the positive roots of
\[
 a_{k,p}(a_{k,p}+A_p)=b_{k,p}(b_{k,p}+B_p)=c_{k,p}.
\]
For $k=0$ use $a_{0,p}=0$, $b_{0,p}=-B_p$, since
$v_p=(1-t)^{-B_p}$ is the ground state. Write $s_{k,p}=a_{k,p}+b_{k,p}$,
$D_p=A_p+B_p+1$. Since
$r|v_p'(r)|=(N-p)t v_p/(p-1)$ and $r\,dt/dr=q_pt(1-t)$,
the factor multiplying the transformed operator is
$(p-1)q_p^2((N-p)/(p-1))^{p-2}$. The substitution
$f=t^{a_{k,p}}(1-t)^{b_{k,p}}g$ shifts the Jacobi eigenvalue by
$s_{k,p}(s_{k,p}+D_p)$. Thus
\[
 \frac{\mu^Z_{k,j}(p)}{\kappa_{N,p}(p^*-1)}
 =\frac{p^2(j+s_{k,p})(j+s_{k,p}+D_p)}{N(Np-N+p)},\qquad
 \kappa_{N,p}=N\left(\frac{N-p}{p-1}\right)^{p-1}.
\]
As $p\uparrow N$,
\[
 (A_p,B_p,c_{k,p})\to(N-2,0,\kappa_k),\qquad
 (a_{k,p},b_{k,p},D_p)\to(a_k,b_k,N-1).
\]
Thus for fixed $(j,k)$ the normalized eigenvalue tends to $\nu_{j,k}$.
The Jacobi exponents tend to $N-2+2a_k$ and $2b_k$. The endpoint form
domain follows directly from the cutoff estimates.
\end{remark}

Define the symmetry modes
\begin{equation}
 Z_0=N+x\cdot\nabla U,\qquad
 Z_i=\partial_iU\quad(1\leq i\leq N).
 \label{eq:spectrum-symmetry-modes}
\end{equation}
\begin{corollary}[The first transverse eigenvalue]
\label{cor:spectrum-transverse}
The zero eigenspace of $T_U$ consists of the constants. Its next
eigenvalue is $1$. The corresponding eigenspace is
\[
 \operatorname{span}\{Z_0,Z_1,\ldots,Z_N\}.
\]
In particular,
\begin{equation}
 \int_{\mathbb R^N}\left|\phi-\int\phi\,d\mu\right|^2d\mu
 \leq\frac{B(\phi)}M
 \quad(\phi\in\mathcal H).
 \label{eq:spectrum-poincare}
\end{equation}
Put
\begin{equation*}
 \begin{aligned}
 s_2&=\sqrt{\frac{2(N-1)}N}
 +\frac{\sqrt{(N-2)^2+8(N-1)/N}-(N-2)}2,\\
 \nu_*&=\frac{s_2(s_2+N-1)}N.
 \end{aligned}
\end{equation*}
If $\phi\in\mathcal H$ is $L^2(\mu)$-orthogonal to
$1,Z_0,\ldots,Z_N$, then
\begin{equation}
 \frac{B(\phi)}M-\int\phi^2\,d\mu
 \geq\left(1-\frac1{\nu_*}\right)\frac{B(\phi)}M.
 \label{eq:spectrum-sharp-transverse-gap}
\end{equation}
The constant is sharp. For $N>2$, the equality space in
\eqref{eq:spectrum-sharp-transverse-gap} is precisely the channel
$j=0$, $k=2$. It has dimension $(N-1)(N+2)/2$ and contains no
nonzero radial function. For $N=2$, $\nu_*=3$, and the equality
space is the sum of the channels $(j,k)=(2,0),(1,1),(0,2)$.
\end{corollary}

\begin{proof}
Since $s_0=0$, $a_1=1/N$ and $b_1=(N-1)/N$, one has $s_1=1$.
The numbers $s_k$ increase strictly. Hence $j+s_k=1$ occurs only
for $(j,k)=(1,0),(0,1)$. In the variable $t$,
the corresponding nonconstant eigenfunctions are proportional to
\[
 (N-1)-Nt,\qquad
 t^{1/N}(1-t)^{(N-1)/N}Y_{1,\ell}.
\]
Indeed, $Z_0=q((N-1)-Nt)$ and
$Z_i=-Nqt^{1/N}(1-t)^{(N-1)/N}x_i/r$.
The Poincar\'e inequality follows
from the spectral expansion.

After removing these eigenspaces, the possible lowest eigenvalues
are $\nu_{2,0}=\nu_{1,1}=2(N+1)/N$ and $\nu_{0,2}$.
Since $s_1=1$, strict monotonicity gives $s_2>1$. Set $b=\sqrt{2(N-1)/N}$. Since
$a_2(a_2+N-2)=b^2$ and $2-b>0$, the inequality $s_2<2$ is equivalent
to
\[
 (2-b)(N-b)>b^2,
 \quad\text{or equivalently}\quad 2N>(N+2)b.
\]
For $N>2$, this follows by squaring, because
\[
 4N^2-(N+2)^2b^2
 =\frac2N(N-2)^2(N+1)>0.
\]
For $N=2$, equality holds and $s_2=2$. The spectral expansion gives
the claimed inequality and its equality spaces. The degree-two
harmonics correspond to symmetric trace-free matrices, of dimension
$N(N+1)/2-1$.
\end{proof}

\begin{remark}
\label{rem:spectrum-nonradial}
For $N>2$ the first transverse radial eigenvalue $2(N+1)/N$
exceeds $\nu_*$. As $N\to\infty$, both $s_2$ and $\nu_*$ tend to $\sqrt2$.
\end{remark}

For earlier versions of \eqref{eq:spectrum-poincare}, see
\cite[Corollary~2.1]{DelPinoDolbeault2013} and
\cite[Proposition~1.6]{BorgiaCingolaniFinanaMancini2026}.

\begin{proposition}[Compatibility of the two energy spaces]
\label{prop:spectrum-space-compatibility}
The space $X$ is reflexive. Its norm is equivalent to
$\|u\|_{\mathcal H}+\|\nabla u\|_{L^N}$. In particular,
\begin{equation}
 \|u\|_{\mathcal H}^2
 \leq\left(\int|u|\,d\mu\right)^2+\frac{2B(u)}M
 \quad(u\in X).
 \label{eq:spectrum-nonlinear-embedding}
\end{equation}
The space $C_c^\infty(\mathbb R^N\setminus\{0\})$ is dense in
$X$. Each eigenfunction in
\eqref{eq:spectrum-eigenfunctions} belongs to $X$.
\end{proposition}

\begin{proof}
Let $(u_n)$ be Cauchy in $X$. We have
\[
 u_n\to u\text{ in }L^1(\mu),\qquad
 \nabla u_n\to g\text{ in }L^N,\qquad
 A_U^{1/2}\nabla u_n\to H\text{ in }L^2.
\]
The first limit also holds in local $L^1$, so $g=\nabla u$
distributionally. Since $A_U$ is locally bounded
and $N\geq2$, the second convergence implies
$A_U^{1/2}\nabla u_n\to A_U^{1/2}g$ in local $L^2$.
Thus $H=A_U^{1/2}g$ almost everywhere and $u_n\to u$ in $X$.

For $u\in X$ the local Poincar\'e inequality gives
$u\in W^{1,N}_{\rm loc}$ since $u\in L^1_{\rm loc}$ and
$\nabla u\in L^N$. For $u_m=\max(-m,\min(m,u))$,
$\nabla u_m=\mathbf1_{\{|u|<m\}}\nabla u$ almost everywhere.
Dominated convergence gives $u_m\to u$ in $X$.
For bounded $u$, take a logarithmic cutoff $\chi$ on
$(\delta^2,\delta)$ and $(R,R^2)$, equal to one on $[\delta,R]$.
Then
\[
 \int|\nabla\chi|^N\le C\bigl(|\log\delta|^{1-N}+(\log R)^{1-N}\bigr),\qquad
 B(\chi)\longrightarrow0
\]
by \eqref{eq:spectrum-weight-asymptotics}. Since $u$ is bounded,
$u\nabla\chi\to0$ in $L^N$ and in $L^2(A_Udx)$.
Dominated convergence gives $\chi u\to u$ in $L^1(\mu)$
and $\chi\nabla u\to\nabla u$ in both gradient norms.
Mollification on compact annuli gives density in $X$.

Choose $u_n\in C_c^\infty(\mathbb R^N\setminus\{0\})$ with
$u_n\to u$ in $X$. By \eqref{eq:spectrum-poincare}, each core function $f$ satisfies
\[
 \|f\|_{\mathcal H}^2\leq\left(\int|f|\,d\mu\right)^2+2B(f)/M.
\]
Apply this to $u_n-u_j$. Then $(u_n)$ converges in $\mathcal H$.
Its $L^2(\mu)$ limit equals its $L^1(\mu)$ limit $u$.
Passing to the limit gives \eqref{eq:spectrum-nonlinear-embedding}.
Conversely, $\|u\|_{L^1(\mu)}\le\|u\|_{L^2(\mu)}$.
Thus the graph map
\[
 u\longmapsto(u,\nabla u)\in\mathcal H\times L^N(\mathbb R^N;\mathbb R^N)
\]
induces an equivalent norm. Its image is closed by completeness.
Both factors are reflexive, hence so is $X$.

For an eigenfunction in \eqref{eq:spectrum-eigenfunctions}, the radial
factor and the polynomial in $t$ give
\[
 |\nabla\phi|\le C
 \begin{cases}
 r^{qa_k-1}, & r\le1,\ k>0,\\
 r^{-qb_k-1},& r\ge1,\ k>0,\\
 r^{q-1},    & r\le1,\ k=0,\\
 r^{-q-1},   & r\ge1,\ k=0 .
 \end{cases}
\]
Each eigenfunction is bounded. Integration by parts off $B_\delta$
produces a boundary term of order $O(\delta^{N-1})$ against a fixed
smooth compactly supported test. Thus the displayed gradient is
distributional on $\mathbb R^N$. Its $N$th power is integrable since
$a_k,b_k>0$ for $k>0$. As $\phi\in\mathcal H$, we conclude $\phi\in X$.
\end{proof}

\begin{remark}
\label{rem:spectrum-scope}
For $N>2$ fix $x_0\ne0$, $0\ne\eta\in C_c^\infty(B_1)$ and
$0<\tau<(N-2)/2$. On a neighborhood of $x_0$, $A_U$ is bounded.
The functions $u_\varepsilon(x)=\varepsilon^{-\tau}
\eta((x-x_0)/\varepsilon)$ satisfy
\[
 \|u_\varepsilon\|_{\mathcal H}^2=O(\varepsilon^{N-2-2\tau})\to0,
 \qquad P(u_\varepsilon)=\varepsilon^{-N\tau}P(\eta)\to\infty .
\]
Thus $P$ is unbounded on every form ball about zero.
\end{remark}

\section{Nonlinear stability in the natural space}
\label{sec:nonlinear}

Assume $N\geq3$ from now on. By \eqref{eq:spectrum-poincare} and
Proposition~\ref{prop:spectrum-space-compatibility},
\begin{equation}\label{eq:nl-poincare}
 M\int u^2\,d\mu\leq B(u)
 \qquad\left(u\in X,\ \int u\,d\mu=0\right).
\end{equation}

The linear conditions for a centered representative are
\[
 \int v\,d\mu=0,\qquad \int vZ_j\,d\mu=0\quad(0\le j\le N).
\]
They arise from minimizing the reverse relative entropy.

For $T(x)=\lambda(x-a)$, write $\mu_T=\mu_{\lambda,a}$.
Since $\rho_{G_Tu}(x)=\lambda^N\rho_u(Tx)$ and
$\lambda^{-N}\mu(T^{-1}y)=\mu_{T^{-1}}(y)$, we obtain
\[
 S(G_Tu)=\int\mu\log\frac{\mu}{\rho_{G_Tu}}\,dx
        =\operatorname{KL}(\mu_{T^{-1}}\|\rho_u).
\]
It follows that
\begin{equation}\label{eq:global-reverse-entropy}
 S_*(u)=\inf_{\lambda>0,\ a\in\mathbb R^N}
   \operatorname{KL}(\mu_{\lambda,a}\|\rho_u).
\end{equation}
\begin{lemma}[Attainment on similarity orbits]
\label{lem:global-orbit-minimizers}
Let $u\in X$. Both infima $S_*(u)$ and $r(u)$ are attained.
There are a similarity $T$ and a constant $c$ such that the
representative $v=G_Tu-c$ is centered and
\begin{equation*}
 \begin{gathered}
 S(v)=S_*(u),\qquad
 F(v)=\min_H F(G_Hu)=\mathcal D_N(u)+S_*(u),\\
 r(u)\leq\mathcal R(v)\leq\frac{\beta_N}{\alpha_N}r(u).
 \end{gathered}
\end{equation*}
Here $\alpha_N,\beta_N$ are the constants in
\eqref{eq:prelim-energy-comparison}.
\end{lemma}

\begin{proof}
Put
\[
 J_u(\lambda,a)
 =\operatorname{KL}(\mu_{\lambda,a}\|\rho_u)
 =\int(h_{\lambda,a}-u)\,d\mu_{\lambda,a}
   +\log\int e^u\,d\mu.
\]
On compact parameter sets $h_{\lambda,a}$ and
$\mu_{\lambda,a}/\mu$ are uniformly bounded. Thus $J_u$ is finite
and continuous by dominated convergence.

For probability measures $\nu,\rho$ with $\nu$ absolutely continuous
with respect to $\rho$, put
$p=\nu(E)$, $q_E=\rho(E)\in(0,1)$. Jensen's inequality on $E$ and $E^c$ gives
\[
 \operatorname{KL}(\nu\|\rho)\ge
 p\log\frac{p}{q_E}+(1-p)\log\frac{1-p}{1-q_E}
 \ge p\log\frac1{q_E}-\log 2 .
\]
Write $\nu_n=\mu_{\lambda_n,a_n}\,dx$, $d\rho=\rho_u\,dx$.
If $J_u(\lambda_n,a_n)\le L$, then
\[
 \sup_n\nu_n(E)\le\frac{L+\log2}{\log(1/\rho(E))}\qquad(0<\rho(E)<1).
\]
Hence $\rho(E_n)\to0$ implies $\nu_n(E_n)\to0$. Moreover,
$\sup_n\nu_n(B_R^c)\to0$ as $R\to\infty$.

If $\lambda_n\to\infty$, take $E_n=B_{1/\lambda_n}(a_n)$.
Then $\rho(E_n)\to0$ by absolute continuity, whereas
$\nu_n(E_n)=\mu(B_1)>0$. If $\lambda_n\to0$, then
$\nu_n(B_R)\leq C_N\lambda_n^N|B_R|\to0$ for each $R$, contradicting
tightness. If $0<c\le\lambda_n\le C$ and $|a_n|\to\infty$, then
\[
 \nu_n(B_R)\leq C'|B_R|(1+c^q(|a_n|-R)^q)^{-N}\to0
 \qquad (|a_n|>R).
\]
Thus the sublevels of $J_u$ are compact, and $S_*(u)$ is attained.

For $T$ in a compact parameter set $K$,
Lemma~\ref{lem:invariance} and its proof give
$\|u\circ T\|_X\leq C_K\|u\|_X$.
If $u\in C_c^\infty$, then $u\circ T$ and its gradient vary
uniformly on a common compact support. The density in
Proposition~\ref{prop:spectrum-space-compatibility} gives continuity
of $T\mapsto u\circ T$ in $X$ for every $u\in X$.
Local uniform continuity and the uniform decay estimates in
Lemma~\ref{lem:bubble-relative-energy} yield continuity of
$T\mapsto h_T$ in $X$ by dominated convergence.

By invariance,
\[
 J_u(T^{-1})=F(G_Tu)-\mathcal D_N(u)
 \leq\beta_N\mathcal R(G_Tu)-\mathcal D_N(u).
\]
Thus $T\mapsto\mathcal R(G_Tu)$ has compact sublevels
and attains its minimum. Now choose $T$ with
$J_u(T^{-1})=S_*(u)$ and set
\[
 v=G_Tu-\int G_Tu\,d\mu .
\]
Invariance under additive constants and
\eqref{eq:prelim-energy-comparison} give
\[
 F(v)=\mathcal D_N(u)+S_*(u)=\min_H F(G_Hu),\qquad
 \alpha_N\mathcal R(v)\leq F(v)\leq\beta_Nr(u).
\]
For every similarity $H$,
$J_v(H^{-1})=S(G_Hv)=S(G_{T\circ H}u)\geq S(v)$.
Thus $J_v$ has a minimum at $(1,0)$.
Write $H_{s,b}(x)=e^s(x-b)$. At $(s,b)=(0,0)$,
\[
 \partial_s\log\mu_{H_{s,b}}=Z_0,
 \qquad \partial_{b_i}\log\mu_{H_{s,b}}=-Z_i.
\]
At general $(s,b)$ these derivatives are $Z_0(H_{s,b}x)$ and
$-e^s Z_i(H_{s,b}x)$, respectively. These derivatives and the density ratios
are uniformly bounded on compact parameter sets. Thus
$C(1+|v|)\mu$ dominates the differentiated integrands.
For $\tau\in\{s,b_1,\ldots,b_N\}$ put
$\mu_H=\mu_{H_{s,b}}$. Since the mass is constant,
\[
 \int \partial_\tau\mu_H\,dx=0,\qquad
 \partial_\tau J_v(H)
 =\int\log(\mu_H/\rho_v)\,\partial_\tau\mu_H\,dx .
\]
At the identity $\log(\mu/\rho_v)=\log\int e^v\,d\mu-v$.
Stationarity gives
\[
 0=\left.\partial_sJ_v(H_{s,b})\right|_{(0,0)}
   =-\int vZ_0\,d\mu,\qquad
 0=\left.\partial_{b_i}J_v(H_{s,b})\right|_{(0,0)}
   =\int vZ_i\,d\mu.
\]
\end{proof}

\begin{remark}[The minimizing slice]
For $\int v\,d\mu=0$ one has
\[
 J_v(\lambda,a)-J_v(1,0)
 =\operatorname{KL}(\mu_{\lambda,a}\|\mu)
   -\int v\,d\mu_{\lambda,a}.
\]
Hence $S(v)=S_*(v)$ if and only if
\[
 \int v\,d\mu_{\lambda,a}
 \leq\operatorname{KL}(\mu_{\lambda,a}\|\mu)
 \quad\text{for every }\lambda>0,\ a\in\mathbb R^N.
\]
Each functional $v\mapsto\int v\,d\mu_{\lambda,a}$ is continuous on
$X$. Intersecting these closed half-spaces with the mean-zero
subspace gives a closed convex set.
\end{remark}

\begin{lemma}[Quantitative entropy expansion]\label{lem:nl-entropy}
Let $u\in X$, $\int u\,d\mu=0$ and $R=B(u)+P(u)$.
For $0<R\leq R_0(N)<1$ we have
\begin{equation}\label{eq:nl-entropy-remainder}
 \int |u|^3e^{|u|}\,d\mu
 \leq C_NR^{1+1/N}|\log R|,
\end{equation}
and
\begin{equation}\label{eq:nl-entropy-quantitative}
 \left|S(u)-\frac12\int u^2\,d\mu\right|
 \leq C_NR^{1+1/N}|\log R|.
\end{equation}
If $R=0$, then $u=0$ and both left-hand sides vanish.
\end{lemma}

\begin{proof}
The case $R=0$ follows from \eqref{eq:nl-poincare}. For $R>0$,
apply \eqref{eq:prelim-onofri} and \eqref{eq:prelim-energy-comparison}
to $tu$, $t\in\mathbb R$, to obtain
\begin{equation}\label{eq:nl-mgf}
 \log\int e^{tu}\,d\mu
 \leq C_N\bigl(t^2B(u)+|t|^NP(u)\bigr).
\end{equation}
Set
\[
 T=R^{-1/N},\qquad \eta=4R^{1/N}|\log R|.
\]
Take $R_0$ small enough that $T\geq4$ and $0<\eta<1$.
Since $T^2B(u)+T^NP(u)\leq R^{1-2/N}+1\leq2$,
\eqref{eq:nl-mgf} with $t=\pm T$ yields
\begin{equation}\label{eq:nl-cosh}
 \int e^{T|u|}\,d\mu\leq\int(e^{Tu}+e^{-Tu})\,d\mu\leq C_N .
\end{equation}
For $z\ge\eta$ and $T\ge4$,
\[
 z^3e^z=(z^3e^{-(T/2-1)z})e^{-Tz/2}e^{Tz}
 \le C R^2e^{Tz},\qquad e^{-T\eta/2}=R^2.
\]
Using
\eqref{eq:nl-poincare} on $|u|\leq\eta$ and \eqref{eq:nl-cosh}
on its complement, we obtain
\[
 \int |u|^3e^{|u|}\,d\mu
 \leq \eta e^\eta\int u^2\,d\mu+C_N e^{-T\eta/2}
 \leq C_N(\eta R+R^2).
\]
This proves \eqref{eq:nl-entropy-remainder}.

Let $a=\int e^u\,d\mu-1\geq0$. Since $\int u\,d\mu=0$,
Taylor's inequality $|e^s-1-s-s^2/2|\leq |s|^3e^{|s|}/6$ gives
\[
 \left|a-\tfrac12\int u^2\,d\mu\right|
 \leq C_NR^{1+1/N}|\log R|,\qquad a\leq C_NR .
\]
Now $0\leq a-\log(1+a)\leq a^2/2$ gives
\eqref{eq:nl-entropy-quantitative}.
\end{proof}

\begin{remark}
Let $0<t_n^2=B(u_n)+P(u_n)\to0$ and $\int u_n\,d\mu=0$.
If $v_n=u_n/t_n\rightharpoonup v$ in $\mathcal H$, then
\[
 \frac{S(u_n)}{t_n^2}\to\frac12\int v^2\,d\mu,\qquad
 B(v_n-v)+t_n^{-2}P(u_n)=1-B(v)+o(1).
\]
The first limit follows from \eqref{eq:nl-entropy-quantitative}
and compactness in $L^2(\mu)$. The second uses $B(v_n,v)\to B(v)$.
\end{remark}

\begin{lemma}[Expansion about a fixed test function]\label{lem:nl-energy-defect}
Let $N\geq3$, $t_n>0$, $t_n\to0$ and $u_n\in X$. Assume that
$P(u_n)=O(t_n^2)$ and $v_n=u_n/t_n\rightharpoonup v$ in $\mathcal H$.
For $z\in C_c^\infty(\mathbb R^N\setminus\{0\})$, write
\[
 I_n(z)=\int R_N(\nabla U+t_n\nabla z,\nabla u_n-t_n\nabla z)\,dx .
\]
Then
\begin{equation}\label{eq:nl-three-point-expansion}
 \begin{aligned}
 t_n^{-2}[I_n(0)-I_n(z)]&\longrightarrow NB(z,v)-\tfrac N2B(z),\\
 t_n^{-2}[P(u_n-t_nz)-P(u_n)]&\longrightarrow0 .
 \end{aligned}
\end{equation}
If $t_n^2=B(u_n)+P(u_n)$, then for a dimensional $c_N>0$,
\[
 \liminf_{n\to\infty}\frac{I_n(0)}{t_n^2}
 \geq\tfrac N2B(v)+c_N(1-B(v)).
\]
\end{lemma}

\begin{proof}
Put $A=\nabla U$, $b_n=\nabla u_n$, $D=\nabla z$ and $f(A)=|A|^N$.
Direct subtraction gives
\[
 \begin{aligned}
 R_N(A,b_n)-R_N(A+t_nD,b_n-t_nD)
 ={}&R_N(A,t_nD)\\
 &+[Df(A+t_nD)-Df(A)]\cdot(b_n-t_nD).
 \end{aligned}
\]
Fix a compact annulus containing $\operatorname{supp}D$.
On it, $\inf |A|>0$ and $D^2f(A)=NA_U$. Uniformly there,
\[
 t_n^{-2}R_N(A,t_nD)\to\tfrac N2 A_UD\cdot D,\qquad
 t_n^{-1}[Df(A+t_nD)-Df(A)]\to NA_UD .
\]
Both left-hand sides vanish off the annulus. Uniform ellipticity there
gives $\nabla v_n\rightharpoonup\nabla v$ in $L^2$ on the annulus.
Pair the second limit with $\nabla v_n-D$. Its contribution is
$NB(z,v-z)$, proving the first limit in
\eqref{eq:nl-three-point-expansion}. For the second, H\"older gives
\[
 \begin{aligned}
 t_n^{-2}|P(u_n-t_nz)-P(u_n)|
 &\leq C_N\bigl(t_n^{-1}P(u_n)^{1-1/N}\|D\|_N
              +t_n^{N-2}\|D\|_N^N\bigr)\\
 &=O_z(t_n^{1-2/N}+t_n^{N-2})=o(1).
 \end{aligned}
\]

Suppose $t_n^2=B(u_n)+P(u_n)$. For fixed $z$ and all large $n$,
$|A+t_nD|\geq|A|/2$ on the annulus and $D=0$ outside it.
Lemma~\ref{lem:energy-comparison} and \eqref{eq:prelim-form-comparison} give
\[
 t_n^{-2}I_n(z)\geq c_N\bigl[B(v_n-z)+t_n^{-2}P(u_n-t_nz)\bigr].
\]
Only the threshold on $n$ depends on $z$. The constant $c_N$ is
uniform since $|A+t_nD|^{N-2}\ge 2^{2-N}|A|^{N-2}$.
By \eqref{eq:nl-three-point-expansion} the bracket equals
\[
 B(v_n)+t_n^{-2}P(u_n)-2B(z,v_n)+B(z)+o(1)
 \longrightarrow 1-2B(z,v)+B(z).
\]
It follows that
\[
 \liminf_n t_n^{-2}\int R_N(A,b_n)\,dx\geq
 NB(z,v)-\tfrac N2 B(z)+c_N[1-2B(z,v)+B(z)].
\]
The right-hand side is
\[
 \tfrac N2 B(v)+c_N(1-B(v))+(c_N-\tfrac N2)B(v-z).
\]
Now take $z\to v$ in $\mathcal H$ along the core of
Lemma~\ref{lem:spectrum-annular-core}.
\end{proof}

By Corollary~\ref{cor:spectrum-transverse}, $\gamma_N=1-\nu_*^{-1}>0$.

\begin{theorem}[Stability under the linear moment conditions]\label{thm:nl-normalized}
There are $\delta_N,c_N>0$ such that every centered $u\in X$ with
$B(u)+P(u)\leq\delta_N$ satisfies
\[
 \mathcal D_N(u)\geq c_N\bigl(B(u)+P(u)\bigr).
\]
\end{theorem}

\begin{proof}
Otherwise there would be centered $u_n\in X$ such that
\[
 0<r_n^2=B(u_n)+P(u_n)\longrightarrow0,
 \qquad \frac{\mathcal D_N(u_n)}{r_n^2}\longrightarrow0.
\]
Set $v_n=u_n/r_n$. Since $B(v_n)\leq1$, \eqref{eq:nl-poincare} gives
$\|v_n\|_{\mathcal H}^2\leq2/M$. By
Theorem~\ref{thm:spectrum-complete}, a subsequence satisfies
\[
 v_n\rightharpoonup v\quad\text{in }\mathcal H,\qquad
 v_n\to v\quad\text{in }L^2(\mu).
\]
The limit $v$ is orthogonal in $L^2(\mu)$ to $1,Z_0,\ldots,Z_N$.
Corollary~\ref{cor:spectrum-transverse} gives
\begin{equation*}
 B(v)-M\int v^2\,d\mu
 \geq\gamma_NB(v).
\end{equation*}
Since $P(u_n)\leq r_n^2$, Lemma~\ref{lem:nl-energy-defect}
applies with $t_n=r_n$. Subtracting the entropy expansion from
Lemma~\ref{lem:nl-entropy} yields
\begin{align*}
 0
 &=\lim_{n\to\infty}\frac{\mathcal D_N(u_n)}{r_n^2}\\
 &\geq\frac1{2M}
       \left(B(v)-M\int v^2\,d\mu\right)
       +\frac{c_N}{NM}\left(1-B(v)\right)\\
 &\geq\frac{\gamma_N}{2M}B(v)
       +\frac{c_N}{NM}\left(1-B(v)\right).
\end{align*}
Weak lower semicontinuity gives $0\leq B(v)\leq1$. Hence
\[
 0\geq \min\{\gamma_N/(2M),c_N/(NM)\}>0,
\]
a contradiction.
\end{proof}

\begin{theorem}[Natural local stability]\label{thm:local}
Let $N\geq3$. There are $\delta_N,c_N>0$ such that
\begin{equation*}
 r(u)\leq\delta_N
 \quad\Longrightarrow\quad
 \mathcal D_N(u)\geq c_Nr(u)\geq c_Nd_N(u)^N
 \qquad(u\in X).
\end{equation*}
\end{theorem}

\begin{proof}
Let $\delta_0$ be the threshold in Theorem~\ref{thm:nl-normalized}
and set $\delta_N=\alpha_N\delta_0/\beta_N$.
For $r(u)\leq\delta_N$, Lemma~\ref{lem:global-orbit-minimizers}
gives a centered $v=G_Tu-c$ with
\[
 \mathcal R(v)\leq\frac{\beta_N}{\alpha_N}r(u)\leq\delta_0.
\]
By Theorem~\ref{thm:nl-normalized} and \eqref{eq:intro-moving-distance},
\[
 \mathcal D_N(u)=\mathcal D_N(v)
 \geq c_N\mathcal R(v)\geq c_Nr(u)\geq c_N d_N(u)^N .
\]
\end{proof}

\section{Gradient distance and the natural topology}
\label{sec:sobolev-obstruction}

\begin{lemma}[Gradient projection onto the orbit]\label{lem:bubble-orbit-sobolev}
The map
\[
\Phi:\mathbb R\times\mathbb R^N\longrightarrow L^N(\mathbb R^N;\mathbb R^N),
\qquad \Phi(s,a)=\nabla h_{e^s,a},
\]
is $C^1$, with injective differential at $(0,0)$. It satisfies
\[
 \begin{aligned}
 |s_j|+|a_j|\to\infty &\quad\Longrightarrow\quad
       \|\Phi(s_j,a_j)\|_{L^N}\to\infty,\\
 \|\Phi(s_j,a_j)\|_{L^N}\to0 &\quad\Longrightarrow\quad
       (s_j,a_j)\to(0,0).
 \end{aligned}
\]
Its range is closed. For each $u\in X$,
\[
 d_N(u)=\min_{s\in\mathbb R,\,a\in\mathbb R^N}
              \|\nabla u-\Phi(s,a)\|_{L^N}
\]
and $d_N(u)=0$ precisely for $u\in\mathcal M$.
\end{lemma}

\begin{proof}
For the modes $Z_i$ in \eqref{eq:spectrum-symmetry-modes},
differentiation of the profile gives
\[
|D^2U(x)|\leq C
\begin{cases}
|x|^{q-2},&0<|x|\leq1,\\
|x|^{-2},&|x|\geq1,
\end{cases}
\qquad
|\nabla Z_0(x)|\leq C
\begin{cases}
|x|^{q-1},&|x|\leq1,\\
|x|^{-q-1},&|x|\geq1.
\end{cases}
\]
Thus $D^2U,\nabla Z_0\in L^N$. These are weak derivatives across
the origin as well, since $\nabla U$ and $Z_0$ are bounded there.
Integrating the distributional derivatives in the parameters gives
\begin{align*}
 \Phi(s,0)(x)&=\int_0^s e^t\nabla Z_0(e^tx)\,dt,\\
 \Phi(s,a)(x)-\Phi(s,0)(x)
 &=-\int_0^1e^{2s}D^2U(e^s(x-ta))a\,dt .
\end{align*}
The integrals converge in $L^N$ by strong continuity of translations
and dilations on $L^N$. Applying the same identities to increments at
$(s,a)$ gives, with $y=e^s(x-a)$,
\[
\partial_s\Phi(s,a)(x)=e^s\nabla Z_0(y),\qquad
\partial_{a_i}\Phi(s,a)(x)=-e^{2s}D^2U(y)e_i.
\]
Both derivatives are continuous into $L^N$. Thus $\Phi$ is $C^1$.
If $\sum_{i=0}^N b_i\nabla Z_i=0$, then $\sum_{i=0}^Nb_iZ_i$ is
constant. Its values at $0$ and $\infty$ give $Nb_0=-qb_0$, so $b_0=0$.
Evaluation on the $i$th coordinate axis gives $b_iU'(1)=0$.
Thus $D\Phi(0,0)$ is injective. Its norm on unit vectors has a
positive minimum. Differentiability at zero gives $c,\delta>0$ with
\[
\|\Phi(s,a)\|_{L^N}\geq c(|s|+|a|)
\quad\text{if }|s|+|a|\leq\delta.
\]

Suppose $|s_j|+|a_j|\to\infty$ while $\|\Phi(s_j,a_j)\|_N$ remains
bounded along a subsequence. Write $\lambda_j=e^{s_j}$.
The explicit profile gives
\[
 |\nabla U_{\lambda_j,a_j}(x)|
 \leq\min\{C\lambda_j,Nq/|x-a_j|\}\qquad(x\ne a_j).
\]
After extraction, the pointwise limits away from a possible finite center are
\[
 \Phi(s_j,a_j)(x)\longrightarrow
 \begin{cases}
 -\nabla U(x), & |a_j|\to\infty\ \text{or}\ \lambda_j\to0,\\[2mm]
 -Nq\dfrac{x-a_*}{|x-a_*|^2}-\nabla U(x),
      &a_j\to a_*,\ \lambda_j\to\infty .
 \end{cases}
\]
The first limit fails to lie in $L^N$ at infinity since
$r|U'(r)|\to Nq$. The second fails near $a_*$ since $\nabla U$
is bounded. Both contradict Fatou's lemma.

For any $g\in L^N(\mathbb R^N;\mathbb R^N)$ the continuous function
$(s,a)\mapsto\|g-\Phi(s,a)\|_{L^N}$ therefore has compact sublevels
and attains its minimum. This proves closedness of the range. Taking
$g=\nabla u$ gives attainment of $d_N(u)$, with value zero precisely
when $u-h_{e^s,a}$ is constant for some $(s,a)$.

If $\|\Phi(s_j,a_j)\|_N\to0$, the parameters stay in a compact
set. At any cluster point $(s_*,a_*)$ one has $U_{e^{s_*},a_*}=U+c$.
Equality of the exponential masses gives $c=0$. Comparison of the
maximum points gives $a_*=0$, and comparison of the maxima gives
$s_*=0$. Hence $(s_j,a_j)\to(0,0)$.
\end{proof}

\begin{lemma}\label{lem:concentrating-gradient-distance}
Fix $x_0\in\mathbb R^N$ and a nonconstant function
$\psi\in C_c^\infty(\mathbb R^N)$. For
\[
 u_\varepsilon(x)=\varepsilon
 \psi\left(\frac{x-x_0}{\varepsilon}\right),
\]
one has, as $\varepsilon\downarrow0$,
\begin{equation}\label{eq:sharp-localized-energy}
 \mathcal D_N(u_\varepsilon)
 =\frac{\varepsilon^N}{NM}
  \int R_N(\nabla U(x_0),\nabla\psi)\,dy+o(\varepsilon^N),
\end{equation}
and
\begin{equation}\label{eq:sharp-localized-distance}
 d_N(u_\varepsilon)=\varepsilon\|\nabla\psi\|_{L^N}(1+o(1)),
 \qquad r(u_\varepsilon)=O(\varepsilon^N).
\end{equation}
\end{lemma}

\begin{proof}
Take $R$ with $\operatorname{supp}\psi\subset B_R$. With $x=x_0+\varepsilon y$,
\[
 \varepsilon^{-N} NM F(u_\varepsilon)
 =\int_{B_R}R_N(\nabla U(x_0+\varepsilon y),\nabla\psi(y))\,dy
 \longrightarrow\int_{B_R}R_N(\nabla U(x_0),\nabla\psi(y))\,dy .
\]
The convergence follows from uniform continuity on compact sets.
Since $|u_\varepsilon|\leq\varepsilon\|\psi\|_\infty$ and $\mu$
has bounded density,
\[
 0\leq S(u_\varepsilon)\leq
 \int(e^{u_\varepsilon}-1-u_\varepsilon)\,d\mu
 \leq C\int u_\varepsilon^2\,d\mu=O(\varepsilon^{N+2}).
\]
This proves \eqref{eq:sharp-localized-energy}. The bound on $r$ follows from
$r(u_\varepsilon)\leq B(u_\varepsilon)+P(u_\varepsilon)=O(\varepsilon^N)$.

Set $K=\|\nabla\psi\|_{L^N}$ and $E_\varepsilon=B_{R\varepsilon}(x_0)$.
Choose a minimizing parameter $\xi_\varepsilon=(s_\varepsilon,a_\varepsilon)$.
By comparison with $(0,0)$,
\[
 d_N(u_\varepsilon)\le\varepsilon K,\qquad
 \|\Phi(\xi_\varepsilon)\|_{L^N}\le2\varepsilon K.
\]
Lemma~\ref{lem:bubble-orbit-sobolev} gives $\xi_\varepsilon\to0$
and then $|\xi_\varepsilon|=O(\varepsilon)$. Differentiability gives
\[
 \|\Phi(\xi_\varepsilon)\|_{L^N(E_\varepsilon)}
 \le C\varepsilon\sum_{i=0}^N
       \|\nabla Z_i\|_{L^N(E_\varepsilon)}+o(\varepsilon)
 =o(\varepsilon).
\]
Here each $\nabla Z_i$ belongs to $L^N$ and $|E_\varepsilon|\to0$.
Since $\nabla u_\varepsilon$ vanishes off $E_\varepsilon$,
\[
 d_N(u_\varepsilon)
 \ge \|\nabla u_\varepsilon-\Phi(\xi_\varepsilon)\|_{L^N(E_\varepsilon)}
 \ge \varepsilon K-o(\varepsilon).
\]
\end{proof}

\begin{proof}[Proof of Corollary~\ref{thm:optimal-exponent}]
At $x_0=0$, $R_N(\nabla U(0),\nabla\psi)=|\nabla\psi|^N$.
Equations \eqref{eq:sharp-localized-energy}--\eqref{eq:sharp-localized-distance}
give the two asymptotic formulas. Moreover, $\|\nabla u_\varepsilon\|_{L^N}
=\varepsilon\|\nabla\psi\|_{L^N}$ and
\[
\int|\nabla U|^{N-2}|\nabla u_\varepsilon|^2\,dx
=O\bigl(\varepsilon^{N+(N-2)/(N-1)}\bigr),\qquad
\int|u_\varepsilon|\,d\mu=O(\varepsilon^{N+1}).
\]
Hence $u_\varepsilon\to0$ in $X$, while
$\mathcal D_N(u_\varepsilon)/d_N(u_\varepsilon)^p\to0$
for $p<N$.
\end{proof}

\begin{remark}\label{rem:obstruction-normalization}
Adding a constant preserves both expansions. Thus one may impose
$\int e^{u_\varepsilon}\,d\mu=1$ or $\int u_\varepsilon\,d\mu=0$.
\end{remark}

\begin{proposition}[Separation of the two topologies]
\label{prop:topology-separation}
Let $N\geq3$ and $L>1$. Define
\[
 u_L(x)=\frac1{\sqrt L}
 \min\{\log\max(1,|x|),L\},
 \qquad
 b_N=(N-1)|\mathbb S^{N-1}|(Nq)^{N-2}.
\]
Then $u_L\in X$, and, as $L\to\infty$,
\begin{align*}
 P(u_L)&=|\mathbb S^{N-1}|L^{1-N/2}\longrightarrow0,\\
 B(u_L)&=b_N+O(L^{-1}),\qquad S(u_L)\longrightarrow0,\\
 \mathcal D_N(u_L)&\longrightarrow
 \frac{b_N}{2M}=\frac{(N-1)^2}{2N^2}>0.
\end{align*}
Consequently,
\[
 d_N(u_L)\longrightarrow0,
 \qquad
 \liminf_{L\to\infty}r(u_L)
 \geq\frac{(N-1)^2}{2N^2\beta_N}>0,
\]
where $\beta_N$ is the constant in
Lemma~\ref{lem:energy-comparison}.
\end{proposition}

\begin{proof}
The function $u_L$ is bounded and Lipschitz, with
\[
 \nabla u_L(x)=\frac{x}{\sqrt L\,|x|^2}
 \boldsymbol{1}_{\{1<|x|<e^L\}}.
\]
Thus $u_L\in X$. Polar coordinates give
\[
 P(u_L)=|\mathbb S^{N-1}|L^{-N/2}
 \int_1^{e^L}\frac{dr}{r}
 =|\mathbb S^{N-1}|L^{1-N/2}.
\]
Put $t(r)=r^q/(1+r^q)$. Since $U'(r)=-Nq\,t(r)/r$ and the
radial eigenvalue of $A_U$ is $(N-1)|U'(r)|^{N-2}$,
\[
 B(u_L)=\frac{b_N}{L}\int_1^{e^L}t(r)^{N-2}\frac{dr}{r}.
\]
The bound $|t(r)^{N-2}-1|\leq C_Nr^{-q}$ for $r\geq1$ gives
$B(u_L)=b_N+O(L^{-1})$.

On the annulus $1<|x|<e^L$,
\[
 \frac{|\nabla u_L|}{|\nabla U|}=\frac1{Nq\sqrt L\,t(|x|)}
 \leq\frac{2}{Nq\sqrt L}.
\]
For large $L$ the third derivative of $|\xi|^N$ is bounded by
$C_N|\nabla U|^{N-3}$ on the segment from $\nabla U$ to
$\nabla U+\nabla u_L$. Taylor's formula, integrated over the annulus, gives
\[
 \left|F(u_L)-\frac{B(u_L)}{2M}\right|
 \leq C_N L^{-1/2} B(u_L)=O(L^{-1/2}).
\]

We have $u_L(x)\to0$ pointwise and
\[
 0\leq u_L(x)\leq\log\max(1,|x|),
 \qquad
 e^{u_L(x)}\leq\max\{1,|x|^{q/2}\}
\]
for large $L$. The radial density is $O(r^{-1-q})$ at infinity,
so both majorants are integrable. Dominated convergence gives
$S(u_L)\to0$ and thus $\mathcal D_N(u_L)\to b_N/(2M)=(N-1)^2/(2N^2)$.
By Corollary~\ref{cor:prelim-upper-bound},
\[
 d_N(u_L)\leq P(u_L)^{1/N}\longrightarrow0,
 \qquad
 r(u_L)\geq\beta_N^{-1}\mathcal D_N(u_L).
\]
\end{proof}

\begin{remark}
The separation can be made unbounded. For $1/N<\alpha<1/2$,
put $v_L=L^{1/2-\alpha}u_L$. The same radial integration gives
\[
 P(v_L)=|\mathbb S^{N-1}|L^{1-N\alpha}\to0,\qquad
 B(v_L)=b_N L^{1-2\alpha}(1+O(L^{-1})).
\]
On the annulus the derivative ratio is $O(L^{-\alpha})$.
Thus $F(v_L)=B(v_L)(1+O(L^{-\alpha}))/(2M)$. Dominated
convergence with the same two majorants gives
$\|v_L\|_{L^1(\mu)}+S(v_L)\to0$. Consequently
\[
 d_N(v_L)+S_*(v_L)\to0,\qquad
 \mathcal D_N(v_L)\sim\frac{b_N}{2M}L^{1-2\alpha}\to\infty,
 \qquad r(v_L)\to\infty .
\]
\end{remark}

\section{The sharp local gradient constant}
\label{sec:sharp-gradient}

Proposition~\ref{prop:topology-separation} shows that $d_N(u_n)\to0$
alone does not imply $r(u_n)\to0$. We first restrict to
$r(u)\leq\delta$. For bounded $Q(u_n)$, the global bound in
Section~\ref{sec:global} will give
$r(u_n)\le C_N Q(u_n)d_N(u_n)^N$.

Recall that $\sigma_N\in(0,1/2)$ solves
\begin{equation}\label{eq:sharp-sigma}
 (1-\sigma_N)^{N-1}=\sigma_N^{N-2}(N-1-\sigma_N),
\end{equation}
and put $\chi_N=(N-1)\sigma_N^{N-2}$.

\begin{lemma}\label{lem:sharp-convexity}
For $A,B\in\mathbb R^N$, the convexity inequality of
Frank and Seiringer \cite[(2.13)]{FrankSeiringer2008} reads
\begin{equation}\label{eq:sharp-convexity}
 R_N(A,B)\geq\chi_N|B|^N.
\end{equation}
The constant is optimal. If $B\neq0$, equality holds precisely when
$A=-\sigma_NB$.
\end{lemma}

\begin{proof}
For $B\ne0$ take $B=e_1$ by homogeneity and rotation.
Write $A=ae_1+z$, $z\perp e_1$ and $\tau=|z|^2$.
For $\tau>0$,
\[
 \frac{d}{d\tau}R_N(ae_1+z,e_1)
 =\frac N2\left[
 |A+e_1|^{N-2}-|A|^{N-2}
 -(N-2)|A|^{N-4}A\cdot e_1\right]\geq0.
\]
This is convexity of $X\mapsto|X|^{N-2}$. The inequality is strict
for $N>3$ and for $N=3$ because $\tau>0$ makes $A$ and $A+e_1$
noncollinear. Continuity at $\tau=0$ reduces the minimum to $z=0$.

For $a\geq0$, convexity of $t^{N-1}$ on $[0,\infty)$ gives
$(a+1)^{N-1}-a^{N-1}\geq(N-1)a^{N-2}$. Thus $R_N(ae_1,e_1)$
is increasing from $1$. For $a=-s$, $s\geq1$, use
$s^{N-1}-(s-1)^{N-1}\leq(N-1)s^{N-2}$ to see that
$R_N(-se_1,e_1)$ is increasing from $N-1$. On $0\leq s\leq1$ put
\[
 f(s)=(1-s)^N-s^N+Ns^{N-1}.
\]
Its derivative is
\[
 f'(s)=N\left[s^{N-2}(N-1-s)-(1-s)^{N-1}\right].
\]
The ratio
\[
 \frac{(1-s)^{N-1}}{s^{N-2}(N-1-s)}
\]
is strictly decreasing from $+\infty$ to $0$. Indeed, its logarithmic
derivative equals
\[
 -\frac{N-1}{1-s}-\frac{N-2}{s}+\frac1{N-1-s}<0.
\]
Hence $f'$ vanishes only at $\sigma_N\in(0,1/2)$, since $f'(1/2)>0$.
Equation \eqref{eq:sharp-sigma} gives
\[
 f(\sigma_N)
 =\sigma_N^{N-2}
 \left[(1-\sigma_N)(N-1-\sigma_N)
       -\sigma_N^2+N\sigma_N\right]
 =(N-1)\sigma_N^{N-2}.
\]
\end{proof}

\begin{lemma}\label{lem:sharp-gradient-recovery}
Fix $A\neq0$. Then
\begin{equation*}
 \inf_{\substack{\psi\in C_c^\infty(\mathbb R^N)\\
                         \nabla\psi\not\equiv0}}
 \frac{\displaystyle\int R_N(A,\nabla\psi)\,dx}
      {\displaystyle\int|\nabla\psi|^N\,dx}
 =\chi_N.
\end{equation*}
\end{lemma}

\begin{proof}
Lemma~\ref{lem:sharp-convexity} gives the lower bound.
For the upper bound we approximate the equality direction by
compactly supported gradients. Put
\[
 B=-\frac A{\sigma_N},\qquad e=\frac B{|B|}.
\]
Fix $0<\theta<1/2$. Choose a continuous, piecewise affine, one-periodic
function $f_\theta$ whose derivative is
\[
 f_\theta'(t)=
 \begin{cases}
 |B|,&0<t<\theta,\\
 -\dfrac{\theta}{1-\theta}|B|,&\theta<t<1.
 \end{cases}
\]
Normalize $f_\theta$ to have mean zero, and let $f_{\theta,h}$ be
its periodic mollification. Then $|f'_{\theta,h}|\leq|B|$ and
$f'_{\theta,h}\to f'_\theta$ a.e. as $h\downarrow0$.

Use coordinates with first axis $e$. For integers $L\ge1$ set
$Q_L=[-L,L]^N$. Take $\eta_L\in C_c^\infty(Q_{L+1}^{\circ})$
equal to one on $Q_L$, with $0\le\eta_L\le1$ and
$|\nabla\eta_L|\le C_N$. For $\psi=\eta_L f_{\theta,h}(x\cdot e)$,
\[
 \nabla\psi=f'_{\theta,h}(x\cdot e)e\ \text{on }Q_L,\qquad
 \|\nabla\psi\|_\infty\le C_N|B| .
\]
For either $G(b)=R_N(A,b)$ or $G(b)=|b|^N$, periodicity gives
\[
 |Q_L|^{-1}\int G(\nabla\psi)\,dx
 =\int_0^1G(f'_{\theta,h}(t)e)\,dt+O_A(L^{-1}).
\]
The error comes from $Q_{L+1}\setminus Q_L$.
Let $L\to\infty$ and then $h\downarrow0$. Dominated convergence
gives the limiting quotient
\[
 \frac{\theta R_N(A,B)+(1-\theta)R_N(A,-\theta B/(1-\theta))}
      {\theta |B|^N+(1-\theta)|\theta B/(1-\theta)|^N}.
\]
By Taylor's formula at $A\ne0$, the quotient is
\[
 \frac{\theta\chi_N|B|^N+O_A(\theta^2)}
      {\theta|B|^N+O_A(\theta^N)}\longrightarrow\chi_N
 \quad(\theta\downarrow0).
\]
\end{proof}

\begin{theorem}[Sharp local gradient coefficient]\label{thm:sharp-local-gradient}
Let $\mathcal C_N(\delta)$ be given by \eqref{eq:intro-gradient-quotients}. Then
\begin{equation*}
 \lim_{\delta\downarrow0}\mathcal C_N(\delta)=\frac{\chi_N}{NM}.
\end{equation*}
In particular, for every $\varepsilon>0$, there is $\delta>0$ such that
\[
 \mathcal D_N(u)\geq
 \left(\frac{\chi_N}{NM}-\varepsilon\right)
 d_N(u)^N
 \qquad\hbox{whenever }r(u)\leq\delta.
\]
\end{theorem}

\begin{proof}
Suppose $r(u_n)\to0$ and $d_N(u_n)>0$. Pass to a subsequence on
which $Q(u_n)$ tends to its lower limit. We may assume this limit is
finite. The centered representatives $v_n$ of
Lemma~\ref{lem:global-orbit-minimizers} satisfy
$\mathcal R(v_n)\leq(\beta_N/\alpha_N)r(u_n)\to0$.
Invariance of $Q$ and Theorem~\ref{thm:nl-normalized} give
\begin{equation}\label{eq:sharp-bounded-ratio}
 B(v_n)+P(v_n)
 \leq C_N\mathcal D_N(v_n)
 \leq C\,d_N(v_n)^N
 \leq C P(v_n).
\end{equation}
Put $t_n=P(v_n)^{1/2}>0$ and $w_n=v_n/t_n$.
By \eqref{eq:sharp-bounded-ratio} and \eqref{eq:nl-poincare},
$\|w_n\|_{\mathcal H}^2\le 2B(v_n)/(Mt_n^2)\le C$.
After extraction,
\[
 w_n\rightharpoonup w\quad\hbox{in }\mathcal H,
 \qquad w_n\longrightarrow w\quad\hbox{in }L^2(\mu).
\]
The limit is orthogonal to $1,Z_0,\ldots,Z_N$. Since
$\mathcal R(v_n)=O(t_n^2)$ by \eqref{eq:sharp-bounded-ratio},
Lemma~\ref{lem:nl-entropy} gives
\begin{equation}\label{eq:sharp-entropy}
 \frac1{t_n^2}\log\int e^{v_n}\,d\mu
 =\frac12\int w_n^2\,d\mu+o(1)
 \longrightarrow\frac12\int w^2\,d\mu.
\end{equation}

Fix $z\in C_c^\infty(\mathbb R^N\setminus\{0\})$ and set
$A=\nabla U$, $b_n=\nabla v_n$, $D=\nabla z$.
By \eqref{eq:sharp-convexity},
\[
 \frac1{t_n^2}\int R_N(A+t_nD,b_n-t_nD)\,dx
 \geq \chi_N\frac{P(v_n-t_nz)}{t_n^2}.
\]
Since $P(v_n)=t_n^2$, the second limit in
\eqref{eq:nl-three-point-expansion} gives $P(v_n-t_nz)/t_n^2\to1$.
The first limit yields
\[
 \liminf_n t_n^{-2}\int R_N(A,b_n)\,dx
 \geq NB(z,w)-\tfrac N2B(z)+\chi_N .
\]
The right-hand side equals
$\chi_N+\tfrac N2[B(w)-B(w-z)]$.
Take the supremum over the annular core of
Lemma~\ref{lem:spectrum-annular-core} and use \eqref{eq:sharp-entropy}.
Then
\begin{align*}
 \liminf_{n\to\infty}\frac{\mathcal D_N(v_n)}{P(v_n)}
 &\geq\frac{\chi_N}{NM}
 +\frac1{2M}\left(B(w)-M\int w^2\,d\mu\right)\\
 &\geq\frac{\chi_N}{NM}.
\end{align*}
The last step uses \eqref{eq:spectrum-sharp-transverse-gap}.
Since $d_N(v_n)^N\leq P(v_n)$ and $\mathcal D_N(v_n)\geq0$,
$\liminf_n Q(u_n)\geq\chi_N/(NM)$.

For the upper bound, fix $x_0\neq0$ and put $A_0=\nabla U(x_0)$.
For any nonconstant $\psi\in C_c^\infty$, the tests of
Lemma~\ref{lem:concentrating-gradient-distance} satisfy $r(u_\varepsilon)\to0$.
By \eqref{eq:sharp-localized-energy}--\eqref{eq:sharp-localized-distance},
for every $\delta>0$,
\[
 \mathcal C_N(\delta)\leq\lim_{\varepsilon\downarrow0}
 \frac{\mathcal D_N(u_\varepsilon)}{d_N(u_\varepsilon)^N}
 =\frac1{NM}
   \frac{\int R_N(A_0,\nabla\psi)}{\int |\nabla\psi|^N}.
\]
By Lemma~\ref{lem:sharp-gradient-recovery},
$\mathcal C_N(\delta)\leq\chi_N/(NM)$ for every $\delta>0$.
The lower bound along sequences proves the limit.
\end{proof}

\begin{remark}
At $x_0=0$, Corollary~\ref{thm:optimal-exponent} proves optimality of
the power $N$ with limiting quotient $1/(NM)$.
At every prescribed $x_0\ne0$ the smaller coefficient $\chi_N/(NM)$
is realized in the limit by tests supported in $B_{1/j}(x_0)$.
Indeed choose $\psi_j$ with quotient at most $\chi_N+1/j$
in Lemma~\ref{lem:sharp-gradient-recovery}. For each fixed $j$ choose
$\varepsilon_j$ small enough that the rescaled test $u_j$ satisfies
\[
 \operatorname{supp}u_j\subset B_{1/j}(x_0),\quad
 r(u_j)<1/j,\quad Q(u_j)\le(\chi_N+2/j)/(NM).
\]
Theorem~\ref{thm:sharp-local-gradient} then gives $Q(u_j)\to c_*$.
\end{remark}

\begin{proposition}[Quantitative energy structure]
\label{prop:quantitative-energy-structure}
Let $N\geq3$ and let $v\in X$ satisfy $P(v)>0$. Put
\[
 \begin{gathered}
 \mathcal O=\{x:\nabla v(x)\neq0\},\qquad
 d\nu=\frac{|\nabla v|^N}{P(v)}\,dx,\\
 E(v)=\frac1{P(v)}\int_{\mathbb R^N}
 \bigl[R_N(\nabla U,\nabla v)-\chi_N|\nabla v|^N\bigr]dx.
 \end{gathered}
\]
Then $\nu$ is a probability measure, $\nu(\mathbb R^N\setminus
\mathcal O)=0$, and $0\leq E(v)<\infty$. There is a constant $C_N$ such that
\begin{equation}\label{eq:quantitative-structure-alignment}
 \int_{\mathcal O}
 \min\left\{
 \frac{|\nabla U+\sigma_N\nabla v|^2}{|\nabla v|^2},1
 \right\}d\nu\leq C_NE(v)
\end{equation}
and
\begin{equation}\label{eq:quantitative-structure-ratio}
 \left|\frac{B(v)}{P(v)}-\chi_N\right|
 \leq C_N\bigl(E(v)^{1/2}+E(v)\bigr).
\end{equation}
\end{proposition}

\begin{proof}
For $a\in\mathbb R^N$ and $|e|=1$, define
\[
 H(a,e)=R_N(a,e)-\chi_N,\qquad
 Q_e(a)=|a|^{N-2}+(N-2)|a|^{N-4}(a\cdot e)^2,
\]
with $Q_e(0)=0$. Both functions are continuous.
Lemma~\ref{lem:sharp-convexity} gives $H(a,e)\geq0$ and
\[
 H(a,e)=0\ \text{if and only if}\ a=-\sigma_Ne,\qquad
 Q_e(-\sigma_Ne)=\chi_N.
\]
We prove the pointwise bounds
\begin{equation}\label{eq:quantitative-structure-pointwise}
 \begin{split}
 \min\{|a+\sigma_Ne|^2,1\}&\leq C_NH(a,e),\\
 |Q_e(a)-\chi_N|&\leq C_N\bigl(H(a,e)^{1/2}+H(a,e)\bigr).
 \end{split}
\end{equation}

Write $\sigma=\sigma_N$. At the unique minimum $-\sigma e$,
$D_aH=0$ and
\[
 \begin{split}
 D_a^2H(-\sigma e,e)&=\lambda_\perp(I+(N-2)e\otimes e),\\
 \lambda_\perp&=N\big[(1-\sigma)^{N-2}-\sigma^{N-2}
                       +(N-2)\sigma^{N-3}\big]>0 .
 \end{split}
\]
Choose $0<\delta_N<\sigma/2$ so that $D_a^2H\geq\lambda_\perp I/2$
on $|a+\sigma e|\leq\delta_N$, uniformly in $e$ by rotation.
Taylor's formula gives $H\geq\lambda_\perp |a+\sigma e|^2/4$ there.
Since $|a|\geq\sigma/2$, $D_aQ_e$ is bounded on this neighborhood,
and $|Q_e(a)-\chi_N|\leq C_N H^{1/2}$.

For $|a|\geq2$, Taylor's formula for $a\mapsto|a|^N$ gives
\[
 R_N(a,e)=\frac N2Q_e(a)+O_N(|a|^{N-3}),
 \qquad
 |a|^{N-2}\leq Q_e(a)\leq(N-1)|a|^{N-2}.
\]
For $|e|=1$ and $0\leq t\leq1$, we have
$|a+te|\geq|a|/2$ and the third derivative is bounded by
$C_N|a|^{N-3}$. Hence there is $L_N\geq2$ such that
\[
 H(a,e)\geq c_N|a|^{N-2},\qquad
 |Q_e(a)-\chi_N|\leq C_NH(a,e)
 \qquad\text{if }|a|\geq L_N.
\]
On the compact set
\[
 \{(a,e):|e|=1,\ |a|\leq L_N,
                   \ |a+\sigma e|\geq\delta_N\},
\]
$H$ has a positive minimum and $Q_e$ is bounded. In fact, the three
estimates and the local upper Taylor bound give
\[
 H(a,e)\asymp_N (1+|a|)^{N-4}|a+\sigma e|^2 .
\]
The right-hand side controls $\min\{|a+\sigma e|^2,1\}$ also when
$N=3$. These bounds prove \eqref{eq:quantitative-structure-pointwise}.

On $\mathcal O$, put
\[
 a(x)=\frac{\nabla U(x)}{|\nabla v(x)|},\qquad
 e(x)=\frac{\nabla v(x)}{|\nabla v(x)|}.
\]
Homogeneity gives
\[
 \int_{\mathcal O}H(a,e)\,d\nu=E(v),\qquad
 \int_{\mathcal O}Q_e(a)\,d\nu=\frac{B(v)}{P(v)}.
\]
Here $0\leq E(v)=NM F(v)/P(v)-\chi_N<\infty$.
Integrate \eqref{eq:quantitative-structure-pointwise} against $\nu$ and
use $\int H^{1/2}\,d\nu\leq E(v)^{1/2}$.
\end{proof}

\begin{remark}
Here $E(v)=NM(\mathcal D_N(v)+S(v))/P(v)-\chi_N$.
To deduce alignment from $Q(v)\to c_*$, we still need to estimate
$S(v)/P(v)$ and $P(v)/d_N(v)^N$.
\end{remark}

\begin{theorem}[Energy structure of near-optimal sequences]\label{cor:sharp-near-optimal-structure}
Let $u_n\in X$ satisfy
\[
 r(u_n)\longrightarrow0,\qquad d_N(u_n)>0,\qquad
 \frac{\mathcal D_N(u_n)}{d_N(u_n)^N}
 \longrightarrow\frac{\chi_N}{NM}.
\]
Choose the centered representatives $v_n=G_{T_n}u_n-c_n$ from
Lemma~\ref{lem:global-orbit-minimizers}. Then
$B(v_n)+P(v_n)\to0$ and
\[
 \frac{P(v_n)}{d_N(v_n)^N}\longrightarrow1,\qquad
 \frac{B(v_n)}{P(v_n)}\longrightarrow\chi_N,\qquad
 \frac{S(v_n)}{P(v_n)}\longrightarrow0.
\]
Moreover,
\[
 \frac{v_n}{\sqrt{P(v_n)}}\rightharpoonup0
 \quad\text{in }\mathcal H,
 \qquad
 \frac{v_n}{\sqrt{P(v_n)}}\longrightarrow0
 \quad\text{in }L^2(\mu),
\]
but the convergence in $\mathcal H$ is not strong. The convexity defect satisfies
\begin{equation}\label{eq:sharp-near-optimal-saturation}
 \frac1{P(v_n)}\int_{\mathbb R^N}
 \left[R_N(\nabla U,\nabla v_n)
       -\chi_N|\nabla v_n|^N\right]dx
 \longrightarrow0.
\end{equation}
For every $\eta>0$,
\begin{equation}\label{eq:sharp-near-optimal-alignment}
 \frac1{P(v_n)}
 \int_{\{|\nabla U+\sigma_N\nabla v_n|
                  \geq\eta|\nabla v_n|\}}
       |\nabla v_n|^N\,dx\longrightarrow0.
\end{equation}
\end{theorem}

\begin{proof}
Put $p_n=P(v_n)$ and $d_n=d_N(v_n)^N$.
The bound \eqref{eq:sharp-bounded-ratio} gives
\[
 1\leq p_n/d_n\leq C,\qquad B(v_n)/p_n\leq C .
\]
From any subsequence extract one with $p_n/d_n\to\ell$,
$w_n=v_n/\sqrt{p_n}\rightharpoonup w$ in $\mathcal H$ and
$w_n\to w$ in $L^2(\mu)$. The lower bound in the proof of
Theorem~\ref{thm:sharp-local-gradient} gives
\[
 \frac{c_*}{\ell}=\lim_n\frac{\mathcal D_N(v_n)}{p_n}
 \geq c_*+\frac{B(w)-M\int w^2\,d\mu}{2M}\geq c_* .
\]
Since $\ell\ge1$ and $c_*>0$, equality holds throughout.
Thus $\ell=1$ and \eqref{eq:spectrum-sharp-transverse-gap}
gives $B(w)=0$. The mean of $w$ is zero, so $w=0$.
Every subsequence admits this extraction. Hence the limits hold
for the full sequence and $\mathcal D_N(v_n)/p_n\to c_*$.

By \eqref{eq:sharp-entropy}, $S(v_n)/p_n\to0$. Thus
\[
 E(v_n)=NM\frac{\mathcal D_N(v_n)+S(v_n)}{p_n}-\chi_N\longrightarrow0 .
\]
This proves \eqref{eq:sharp-near-optimal-saturation}. By
\eqref{eq:quantitative-structure-ratio}, $B(v_n)/p_n\to\chi_N$.
In particular $B(w_n)\to\chi_N>0$, excluding strong convergence
to zero in $\mathcal H$. For the set $A_{\eta,n}$ in \eqref{eq:sharp-near-optimal-alignment},
\eqref{eq:quantitative-structure-alignment} gives
\[
 \frac1{p_n}\int_{A_{\eta,n}}|\nabla v_n|^N\,dx
 \leq\frac{C_NE(v_n)}{\min\{\eta^2,1\}}\longrightarrow0 .
\]
\end{proof}

\begin{remark}
Equation~\eqref{eq:sharp-near-optimal-alignment} controls directions
in the probability measure $|\nabla v_n|^Ndx/P(v_n)$.
It specifies neither the location nor the number of concentration
points. The two-point conclusion in Section~\ref{sec:concentration}
concerns balanced sequences with $F\to\infty$ and $S/F\to1/2$.
\end{remark}

\begin{theorem}[Strict comparison with the local gradient coefficient]
\label{thm:strict-gradient}
Let $N\geq3$, $b>1$, $K=Nq/\sigma_N$ and $c_*=\chi_N/(NM)$.
For $R>1$ define the radial function
\[
 u_R(r)=\frac{U(R)-U(\min\{\max\{r,R\},bR\})}{\sigma_N}.
\]
Set
\[
 p_b=|\mathbb S^{N-1}|K^N\log b,\qquad
 s_b=N\int_1^\infty
 \frac{\min\{y,b\}^{K}-1-K\log\min\{y,b\}}{y^{1+q}}\,dy.
\]
Then $p_b,s_b>0$ and, for each fixed $b>1$ as $R\to\infty$,
\[
 \frac{\mathcal D_N(u_R)}{d_N(u_R)^N}
 =c_*-\frac{s_b}{p_b}R^{-q}+O_{N,b}(R^{-q^2}).
\]
Consequently
\[
 \inf_{u\in X,\ d_N(u)>0}\frac{\mathcal D_N(u)}{d_N(u)^N}
 \leq \mathcal C_N(\delta)<c_*\qquad(\delta>0),
\]
with $\mathcal C_N(\delta)$ as in \eqref{eq:intro-gradient-quotients}.
\end{theorem}

\begin{proof}
Fix $b>1$. The function $u_R$ is bounded and its gradient vanishes
almost everywhere outside $A_R=\{R<|x|<bR\}$.
On $A_R$ one has $\nabla u_R=-\nabla U/\sigma_N$. Thus $u_R\in X$,
and equality in Lemma~\ref{lem:sharp-convexity} gives, with
$P_R=P(u_R)$,
\[
 \begin{aligned}
 F(u_R)&=c_*P_R,\qquad B(u_R)=\chi_NP_R,\\
 P_R&=|\mathbb S^{N-1}|K^N\int_R^{bR}
 \left(\frac{r^q}{1+r^q}\right)^N\frac{dr}{r}
 =p_b+O_{N,b}(R^{-q}).
 \end{aligned}
\]
To compute the entropy, put $m(y)=\min\{y,b\}$ for $y\geq1$.
Uniformly for such $y$,
\[
 u_R(Ry)=K\log m(y)+\frac N{\sigma_N}
 \log\frac{1+(Rm(y))^{-q}}{1+R^{-q}}
 =K\log m(y)+O_{N,b}(R^{-q}).
\]
The radial measure at $r=Ry$ is
\[
 N R^{-q}y^{-1-q}\bigl(1+(Ry)^{-q}\bigr)^{-N}\,dy.
\]
Since $u_R=0$ on $B_R$, one has $\int(e^{u_R}-1)\,d\mu=O_{N,b}(R^{-q})$.
Expanding the logarithm gives
\[
 S(u_R)=\int(e^{u_R}-1-u_R)\,d\mu+O_{N,b}(R^{-2q})
       =s_bR^{-q}+O_{N,b}(R^{-2q}).
\]
The integral for $s_b$ is finite and has positive integrand for $y>1$.

Let $h=h_{e^s,a}$ attain $d_N(u_R)$ as in
Lemma~\ref{lem:bubble-orbit-sobolev}. The identity competitor gives
\[
 \|\nabla h\|_N\leq 2P_R^{1/N}\leq 2p_b^{1/N}.
\]
The parameters thus lie in a compact set depending only on $N,b$.
Near $(0,0)$ the injective differential $D\Phi(0,0)$ gives
$\|\nabla h\|_N\geq c(|s|+|a|)$. On the remaining compact set
$\Phi$ never vanishes. Thus the same bound holds throughout with
a constant $c_{N,b}>0$.
Apply \eqref{eq:sharp-convexity} at $(\nabla u_R,-\nabla h)$ to obtain
\[
 \|\nabla u_R-\nabla h\|_N^N
 \geq P_R-N\int_{A_R}|\nabla u_R|^{N-2}\nabla u_R\cdot\nabla h
       +\chi_N\|\nabla h\|_N^N .
\]
Write $U_s=U_{e^s,0}$. On $A_R$, for bounded $s,a$ and $R$ large,
\[
 \begin{aligned}
 |\nabla U_s(x)-\nabla U(x)|&\leq C_{N,b}|s|R^{-1-q},\\
 \nabla U_s(x-a)-\nabla U_s(x)
   &=-D^2U_s(x)a+O_{N,b}(|a|^2 R^{-3}).
 \end{aligned}
\]
For the first bound integrate $\partial_s\nabla U_s(x)=e^s\nabla Z_0(e^s x)$.
For the second, all points $z=x-\theta a$, $0\leq\theta\leq1$, satisfy
$R/2\leq |z|\leq 2bR$ once $R$ is large enough in terms of $N,b$.
The explicit profile gives $|D^3U_s(z)|\leq C_{N,b}R^{-3}$ uniformly
on these segments.
On the symmetric annulus $A_R$, the vector field
$|\nabla u_R|^{N-2}\nabla u_R$ is odd and $D^2U_s(x)a$ is even.
Their pairing integrates to zero. Since $|\nabla u_R|\leq K/R$,
\[
 \left|\int_{A_R}|\nabla u_R|^{N-2}\nabla u_R\cdot\nabla h\,dx\right|
 \leq C_{N,b}\bigl(|s|R^{-q}+|a|^2R^{-2}\bigr).
\]
Apply Young's inequality with the conjugate pairs
$(N,q)$ and $(N/2,N/(N-2))$. For every $\varepsilon>0$,
\[
 |s|R^{-q}+|a|^2R^{-2}
 \leq \varepsilon(|s|^N+|a|^N)
 +C_{N,\varepsilon}(R^{-q^2}+R^{-2N/(N-2)}).
\]
Use $\|\nabla h\|_N\ge c_{N,b}(|s|+|a|)$ to absorb the parameter
terms into $\chi_N\|\nabla h\|_N^N/2$.
Since $d_N(u_R)^N\le P_R$ and
$2N/(N-2)-q^2=N((N-1)^2+1)/((N-2)(N-1)^2)>0$,
\[
 0\leq P_R-d_N(u_R)^N+\tfrac12\chi_N\|\nabla h\|_N^N
 \leq C_{N,b}R^{-q^2}.
\]
Thus every minimizing pair satisfies $|s|+|a|=O_{N,b}(R^{-q^2/N})$.
In particular,
\[
 d_N(u_R)^N=P_R+O_{N,b}(R^{-q^2})=p_b+O_{N,b}(R^{-q}).
\]
Since $F(u_R)=c_*P_R$, we have
\[
 Q(u_R)-c_*
 =\frac{c_*(P_R-d_N(u_R)^N)-S(u_R)}{d_N(u_R)^N}
 =-\frac{s_b}{p_b}R^{-q}+O_{N,b}(R^{-q^2}),
\]
where $q<q^2<2q$. Given $\delta>0$, choose $b>1$ with
$(1+\chi_N)p_b<\delta$. Keep $b$ fixed. For sufficiently large $R$,
\[
 r(u_R)\le(1+\chi_N)P_R<\delta,\qquad
 \mathcal C_N(\delta)\le Q(u_R)\le c_*-\frac{s_b}{2p_b}R^{-q}<c_* .
\]
\end{proof}

\section{The balanced inequality and global stability}
\label{sec:global}

\noindent\textbf{Compactness and moment conditions.}
We first prove stability on bounded sets of the mixed energy.
We then minimize the forward entropy to separate two regions of
positive exponential mass.

\begin{lemma}[Compactness at bounded energy]\label{lem:global-compactness}
Let $u_n\in X$ satisfy
\[
 \int_{\mathbb R^N}u_n\,d\mu=0,
 \qquad \sup_n\mathcal R(u_n)<\infty,
 \qquad \mathcal D_N(u_n)\longrightarrow0.
\]
Then a subsequence converges strongly in $X$ to a member of
$\mathcal M$ with zero $\mu$-mean.
\end{lemma}

\begin{proof}
The weighted Poincar\'e inequality gives
\[
 \int_{\mathbb R^N}|u_n|^2\,d\mu\leq M^{-1}B(u_n).
\]
Thus $(u_n)$ is bounded in $X$. By reflexivity
(Proposition~\ref{prop:spectrum-space-compatibility}) and the compact
embedding in Theorem~\ref{thm:spectrum-complete}, a subsequence satisfies
\begin{equation}\label{eq:global-weak-convergence}
 \begin{split}
 u_n&\rightharpoonup u\quad\text{in }X,\\
 u_n&\to u\quad\text{in }L^2(\mu)\text{ and almost everywhere},\\
 \nabla u_n&\rightharpoonup\nabla u\quad\text{in }L^N,\\
 A_U^{1/2}\nabla u_n&\rightharpoonup A_U^{1/2}\nabla u\quad\text{in }L^2 .
 \end{split}
\end{equation}
In particular $u\in X$ and $\int u\,d\mu=0$.

Lemma~\ref{lem:prelim-exponential-continuity} gives
$\sup_n\int e^{2|u_n|}\,d\mu<\infty$. Vitali's theorem gives
\begin{equation}\label{eq:global-entropy-convergence}
 \int e^{u_n}\,d\mu\longrightarrow\int e^u\,d\mu,
 \qquad S(u_n)\longrightarrow S(u).
\end{equation}

By Lemma~\ref{lem:energy-comparison}, $F$ is continuous and convex,
hence weakly lower semicontinuous. Thus
\[
 S(u)\leq F(u)\leq\liminf_n F(u_n)
 =\lim_n\bigl(\mathcal D_N(u_n)+S(u_n)\bigr)=S(u)
\]
by \eqref{eq:global-entropy-convergence}. The equality classification
gives $u\in\mathcal M$.

Set $z_n=(u_n+u)/2$, $A_n=\nabla U+\nabla z_n$ and
$d_n=\nabla u_n-\nabla u$. Since $z_n\rightharpoonup u$ in $X$,
\[
 F(u)\leq\liminf_n F(z_n)\leq\limsup_n F(z_n)
 \leq\lim_n\tfrac12\bigl(F(u_n)+F(u)\bigr)=F(u).
\]
The linear terms cancel in the identity
\[
 NM\bigl(F(u_n)+F(u)-2F(z_n)\bigr)
 =\int\bigl[R_N(A_n,d_n/2)+R_N(A_n,-d_n/2)\bigr]\,dx.
\]
Lemma~\ref{lem:energy-comparison} and
$\nabla U+\nabla u=A_n-d_n/2$ give
\begin{equation}\label{eq:global-moving-weight}
 \int\bigl(|d_n|^N+|\nabla U+\nabla u|^{N-2}|d_n|^2\bigr)\,dx
 \leq C_N\int\bigl(|d_n|^N+|A_n|^{N-2}|d_n|^2\bigr)\,dx\to0 .
\end{equation}
For the fixed weight, use
\[
 |\nabla U|^{N-2}
 \leq C_N\bigl(|\nabla U+\nabla u|^{N-2}
                 +|\nabla u|^{N-2}\bigr).
\]
H\"older's inequality gives
\[
 \int |\nabla u|^{N-2}|d_n|^2\,dx
 \leq\|\nabla u\|_{L^N}^{N-2}\|d_n\|_{L^N}^2
 \longrightarrow0.
\]
It follows from \eqref{eq:global-moving-weight} that
$B(u_n-u)+P(u_n-u)\to0$.
The $L^2(\mu)$ convergence also gives convergence in $L^1(\mu)$.
\end{proof}

\begin{lemma}[Stability on bounded relative-energy sets]
\label{thm:global-sublevels}
Let $N\geq3$. For every $K>0$, there is $c_{N,K}>0$ such that
\begin{equation}\label{eq:global-quotient-sublevel}
 \mathcal D_N(u)\geq c_{N,K}r(u)
 \qquad(u\in X,\ r(u)\leq K).
\end{equation}
\end{lemma}

\begin{proof}
Suppose that \eqref{eq:global-quotient-sublevel} is false.
There are $u_n\in X$ such that
\[
 0<r(u_n)\leq K,
 \qquad \frac{\mathcal D_N(u_n)}{r(u_n)}\longrightarrow0.
\]
Choose similarities $T_n$ such that
\[
 \mathcal R(G_{T_n}u_n)\leq K+1.
\]
Set $v_n=G_{T_n}u_n-\int G_{T_n}u_n\,d\mu$.
The invariance identities give
\[
 r(v_n)=r(u_n),\qquad
 \mathcal D_N(v_n)=\mathcal D_N(u_n)\longrightarrow0.
\]
After extraction, Lemma~\ref{lem:global-compactness} gives
\[
 v_n\longrightarrow v\quad\hbox{strongly in }X,
 \qquad v\in\mathcal M.
\]
Write $v=h_T+c$. Since $G_{T^{-1}}$ is a homeomorphism,
$G_{T^{-1}}v_n-c\to0$ in $X$. Hence $r(v_n)\to0$, and
Theorem~\ref{thm:local} gives
\[
 \mathcal D_N(v_n)\geq c_Nr(v_n)
\]
for large $n$, a contradiction.
\end{proof}

\begin{lemma}[Finite-exponent weighted embedding]
\label{lem:global-finite-exponent}
For every $1\leq p<\infty$, there is $C_{N,p}>0$ such that
\begin{equation}\label{eq:global-finite-exponent}
 \left\|u-\int u\,d\mu\right\|_{L^p(\mu)}
 \leq C_{N,p}P(u)^{1/N}
 \qquad(u\in X).
\end{equation}
\end{lemma}

\begin{proof}
Identify $\mathbb R^N$ with the round sphere $\mathbb S^N$ minus its
north pole by stereographic projection. Let $d\sigma$ be the normalized
round measure. In Euclidean coordinates it has density
$c_N(1+|x|^2)^{-N}$. Hence
\[
 d\mu=h\,d\sigma,\qquad
 h(x)=C_N\frac{(1+|x|^2)^N}{(1+|x|^q)^N}.
\]
Near the north pole, let $s$ be the spherical distance to that pole.
Then $|x|\asymp s^{-1}$ and
\[
 h(x)\leq C_Ns^{-N(N-2)/(N-1)}.
\]
Integration against $s^{N-1}\,ds$ gives
\[
 h\in L^t(d\sigma)
 \qquad\left(1<t<\frac{N-1}{N-2}\right).
\]
Fix such a $t=t(N)$ and put $t'=t/(t-1)$.

First let $u\in C_c^\infty(\mathbb R^N)$, and write $\widehat u$ for
the corresponding smooth function on $\mathbb S^N$. Set
$m_\sigma=\int\widehat u\,d\sigma$.
H\"older's inequality and the Sobolev--Poincar\'e inequality on the
compact sphere give
\[
 \begin{split}
 \|u-m_\sigma\|_{L^p(\mu)}
 &\leq\|h\|_{L^t(d\sigma)}^{1/p}
       \|\widehat u-m_\sigma\|_{L^{pt'}(d\sigma)}\\
 &\leq C_{N,p}
       \|\nabla_{\mathbb S^N}\widehat u\|_{L^N(d\sigma)}
 \leq C_{N,p}P(u)^{1/N}.
 \end{split}
\]
The $N$-Dirichlet integral is conformally invariant. The Sobolev
estimate follows from Trudinger's embedding \cite{Trudinger1967} in a
finite atlas and the Poincar\'e inequality for $\widehat u-m_\sigma$.
Since $\mu$ is a probability measure,
\[
 \left|\int u\,d\mu-m_\sigma\right|
 \leq\|u-m_\sigma\|_{L^1(\mu)}
 \leq C_NP(u)^{1/N}.
\]
This proves \eqref{eq:global-finite-exponent} on $C_c^\infty$.

For general $u\in X$, Proposition~\ref{prop:spectrum-space-compatibility}
gives $u_k\in C_c^\infty(\mathbb R^N\setminus\{0\})$ with $u_k\to u$
in $X$. Apply the estimate to $u_k-u_l$.
The mean-zero functions are Cauchy in $L^p(\mu)$ and converge
in $L^1(\mu)$ to $u-\int u\,d\mu$. Passing to the limit proves
\eqref{eq:global-finite-exponent}.
\end{proof}

\begin{lemma}[Relative-energy localization]
\label{lem:global-bregman-localization}
For every $\varepsilon>0$, there is $C_{N,\varepsilon}>0$ such that
\begin{equation}\label{eq:global-bregman-localization}
 R_N(A,b+c)\leq(1+\varepsilon)R_N(A,b)
 +C_{N,\varepsilon}
       \bigl(|A|^{N-2}|c|^2+|c|^N\bigr)
\end{equation}
for all $A,b,c\in\mathbb R^N$. Moreover,
\begin{equation}\label{eq:global-bregman-contraction}
 R_N(A,\theta b)\leq\theta R_N(A,b)
 \qquad(0\leq\theta\leq1).
\end{equation}
\end{lemma}

\begin{proof}
For fixed $A$, the function $g_A(b)=R_N(A,b)$ is convex and
$g_A(0)=0$. This proves \eqref{eq:global-bregman-contraction}.
The vector estimate in the proof of Lemma~\ref{lem:energy-comparison} gives,
for $1\leq s\leq2$,
\[
 \begin{split}
 \left|\frac{d}{ds}g_A(sb)\right|
 &=N\left|\bigl(|A+sb|^{N-2}(A+sb)-|A|^{N-2}A\bigr)\cdot b\right|\\
 &\leq C_N\bigl(|A|^{N-2}|b|^2+|b|^N\bigr)
 \leq C_Ng_A(b).
 \end{split}
\]
The last inequality follows from Lemma~\ref{lem:energy-comparison}.
Integration gives
\[
 g_A(sb)\leq\bigl(1+C_N(s-1)\bigr)g_A(b)
 \qquad(1\leq s\leq2).
\]
For $0<\tau\leq1/2$, convexity gives
\[
 \begin{split}
 g_A(b+c)
 &\leq(1-\tau)g_A\left(\frac b{1-\tau}\right)
       +\tau g_A\left(\frac c\tau\right)\\
 &\leq(1+C_N\tau)g_A(b)
       +C_N\bigl(\tau^{-1}|A|^{N-2}|c|^2
                         +\tau^{1-N}|c|^N\bigr).
 \end{split}
\]
Choose $\tau$ so that $C_N\tau\leq\varepsilon$.
This proves \eqref{eq:global-bregman-localization}.
\end{proof}

\begin{lemma}[A globally balanced representative]
\label{lem:global-balanced-representative}
For every $u\in X$, there are a similarity $T$ and a constant $c$ such
that $v=G_{T^{-1}}u-c$ satisfies
\begin{equation}\label{eq:global-balanced-moments}
 \int v\,d\mu=0,\qquad
 \int_{\mathbb R^N}Z_j(x)\rho_v(x)\,dx=0
 \quad(0\leq j\leq N).
\end{equation}
Here $Z_0=N+x\cdot\nabla U$ and $Z_i=\partial_iU$ for $1\leq i\leq N$.
\end{lemma}

\begin{proof}
Put $\rho=\rho_u$ and $Z_u=\int e^u\,d\mu$.
Since $e^{2u}$ and $\log^2(1+|x|)$ belong to $L^1(\mu)$,
\[
 \begin{split}
 \int\rho(x)\log(1+|x|)\,dx
 &=Z_u^{-1}\int e^u\log(1+|x|)\,d\mu\\
 &\leq Z_u^{-1}
       \left(\int e^{2u}\,d\mu\right)^{1/2}
       \left(\int\log^2(1+|x|)\,d\mu\right)^{1/2}<\infty.
 \end{split}
\]
Since $|s|e^s\leq e^{2s}+1$ for $s\in\mathbb R$, one also has
$\int\rho|u|\,dx<\infty$.
The formula for $U$ then gives $\int\rho|\log\rho|\,dx<\infty$.

For $\lambda>0$ and $a\in\mathbb R^N$, define
\begin{equation}\label{eq:global-forward-normalization}
 J(\lambda,a)=-N\log\lambda+
 N\int\rho(x)\log\bigl(1+\lambda^q|x-a|^q\bigr)\,dx.
\end{equation}
The logarithmic moment makes $J$ finite. It also gives an integrable
majorant on compact parameter sets, so $J$ is continuous. Moreover,
\[
 \operatorname{KL}(\rho\|\mu_{\lambda,a})
 =J(\lambda,a)+\int\rho\log\rho\,dx+\log|B_1|.
\]
Hence $J$ and the forward entropy have the same minimizers.

The bound $J/N\geq-\log\lambda$ excludes $\lambda\downarrow0$ on a sublevel.
Fix $0<\delta<1/N$. Since $\rho\in L^1$, absolute continuity
gives $\varepsilon>0$ such that
\[
 \sup_{a\in\mathbb R^N}\int_{B_\varepsilon(a)}\rho(x)\,dx\leq\delta.
\]
It follows that
\[
 \frac{J(\lambda,a)}N
 \geq-\log\lambda+
 (1-\delta)\log\bigl(1+(\lambda\varepsilon)^q\bigr).
\]
The right-hand side tends to infinity as $\lambda\to\infty$, because
$q(1-\delta)>1$. Hence a sublevel set has
$0<\lambda_-\leq\lambda\leq\lambda_+<\infty$.
Choose $R>0$ such that $m=\int_{B_R}\rho\,dx>0$.
If $|a|>R$, then on this sublevel set
\[
 \frac{J(\lambda,a)}N
 \geq-\log\lambda_+
       +m\log\bigl(1+\lambda_-^q(|a|-R)^q\bigr).
\]
Thus $|a|$ is bounded. The sublevels are closed, hence compact,
and $J$ attains its minimum.

The derivatives of the integrand in \eqref{eq:global-forward-normalization}
are bounded on compact parameter sets, since $r^q/(1+r^q)$ and
$r^{q-1}/(1+r^q)$ are bounded. Differentiation gives
\[
 \partial_{a_i}J(\lambda,a)
 =\lambda\int Z_i(\lambda(x-a))\rho(x)\,dx,\qquad
 \lambda\partial_\lambda J(\lambda,a)
 =-\int Z_0(\lambda(x-a))\rho(x)\,dx.
\]
At a minimum, both expressions vanish.
Let $T(x)=\lambda(x-a)$ be the corresponding similarity and put
$w=G_{T^{-1}}u$. Lemma~\ref{lem:invariance} gives $w\in X$, while
the transformation law for the probability density gives
\[
 \rho_w(y)=\lambda^{-N}\rho(a+y/\lambda).
\]
Changing variables and subtracting the mean gives
\[
 v=w-\int w\,d\mu,\qquad
 \int Z\rho_v\,dy=\int Z(T(x))\rho(x)\,dx=0 .
\]
\end{proof}

\begin{lemma}[Separated mass and uniform cutoffs]
\label{lem:global-two-regions}
Let $v\in X$ satisfy \eqref{eq:global-balanced-moments}.
There are dimensional constants $b_N,C_N>0$, measurable sets
$A_1,A_2\subset\mathbb R^N$ and
smooth functions $0\leq\chi_i\leq1$ such that
\begin{equation}\label{eq:global-two-region-mass}
 \int_{A_i}\rho_v\,dx\geq b_N,\qquad
 \chi_i=1\text{ on }A_i,\qquad
 \chi_1\chi_2=0.
\end{equation}
These functions satisfy
\begin{equation}\label{eq:global-cutoff-weights}
 |\nabla\chi_i(x)|^N+
 |\nabla U(x)|^{N-2}|\nabla\chi_i(x)|^2
 \leq C_N\mu(x)
 \qquad(x\in\mathbb R^N).
\end{equation}
\end{lemma}

\begin{proof}
Use the spherical compactification from
Lemma~\ref{lem:global-finite-exponent}.
The vector $Z=(Z_0,Z_1,\ldots,Z_N)$ extends continuously to the compact
sphere. Its components are
\[
 Z_0(x)=N-Nq\frac{|x|^q}{1+|x|^q},\qquad
 Z_i(x)=-Nq\frac{|x|^{q-2}x_i}{1+|x|^q}.
\]
At the origin and at the point at infinity, respectively,
\[
 Z(0)=(N,0,\ldots,0),\qquad
 Z(\infty)=(-q,0,\ldots,0).
\]
For $0<|x|<\infty$, the last $N$ components do not vanish
simultaneously. Thus $Z$ has no zero on the compact sphere. Set
\[
 m_N=\min_{\mathbb S^N}|Z|>0,\qquad
 M_N=\max_{\mathbb S^N}|Z|<\infty.
\]
Choose $0<\varepsilon_N<1$ so that
\[
 |Z(x)-Z(p)|\leq m_N/4
 \quad\hbox{whenever }d_{\mathbb S^N}(x,p)\leq\varepsilon_N,
\]
and put $\delta_N=m_N/(8M_N)$.
Let $\nu=\rho_v\,dx$ on $\mathbb S^N$, with zero mass at infinity.
If a spherical ball $B_{\mathbb S^N}(p,\varepsilon_N)$ had mass at least
$1-\delta_N$, then
\[
 \left|\int Z\,d\nu-Z(p)\right|
 \leq m_N/4+2M_N\delta_N=m_N/2.
\]
This contradicts $\int Z\,d\nu=0$ and $|Z(p)|\geq m_N$.
Hence
\[
 \nu\bigl(B_{\mathbb S^N}(p,\varepsilon_N)\bigr)
 \leq1-\delta_N\qquad(p\in\mathbb S^N).
\]

Cover $\mathbb S^N$ by $K_N$ balls of radius $\varepsilon_N/16$.
Choose one such ball $D_1$, centered at $p_1$, with
$\nu(D_1)\geq1/K_N$. Its center satisfies
\[
 \nu\bigl(\mathbb S^N\setminus B_{\varepsilon_N}(p_1)\bigr)
 \geq\delta_N .
\]
Some ball $D_2$ in the covering therefore satisfies
\[
 \nu(D_2\setminus B_{\varepsilon_N}(p_1))\geq\delta_N/K_N,
 \qquad d_{\mathbb S^N}(p_1,p_2)\geq 15\varepsilon_N/16,
\]
where $p_2$ is its center. Take $A_i=D_i\setminus\{\infty\}$
in stereographic coordinates. Choose smooth cutoffs equal to one on $D_i$
and supported in $B_{\varepsilon_N/8}(p_i)$, with spherical gradients
bounded by $C/\varepsilon_N$. The supports are disjoint. This gives
\eqref{eq:global-two-region-mass} with $b_N=\delta_N/K_N$.

The pullback cutoffs satisfy
$|\nabla\chi_i(x)|\leq C_N(1+|x|^2)^{-1}$.
Writing $r=|x|$, we obtain
\[
 \frac{|\nabla\chi_i|^N}{\mu(x)}
 \leq C_N\frac{(1+r^q)^N}{(1+r^2)^N}\leq C_N.
\]
Since $|\nabla U|=Nqr^{q-1}/(1+r^q)$, we also have
\[
 \frac{|\nabla U|^{N-2}|\nabla\chi_i|^2}{\mu(x)}
 \leq C_N\frac{r^{(q-1)(N-2)}(1+r^q)^2}{(1+r^2)^2}
 \leq C_N.
\]
The last expression is bounded near zero and is $O(r^{q-2})$ at
infinity. Since $q<2$, this proves \eqref{eq:global-cutoff-weights}.
\end{proof}

\noindent\textbf{Spherical truncations and global stability.}
A trace bound on one sphere in each annulus suffices for an exact
energy decomposition. The estimate for the two heights uses the
energy of the function left after truncation.

\begin{proposition}[Sharp inequality on the balanced class]
\label{prop:global-balanced-improvement}
There is a constant $A_N>0$ such that every $v\in X$ satisfying
\eqref{eq:global-balanced-moments} obeys
\begin{equation}\label{eq:global-balanced-improvement}
 2S(v)\leq F(v)+A_N .
\end{equation}
More precisely, there are $h,w_1,w_2\in X$ with $w_i\geq0$ and
$w_1w_2=0$ almost everywhere such that
\[
 \begin{gathered}
 v=h+w_1+w_2,\qquad
 P(v)=P(h)+P(w_1)+P(w_2),\\
 F(v)=F(h)+F(w_1)+F(w_2),\\
 \tfrac12 F(h)+\mathcal D_N(w_1)+\mathcal D_N(w_2)
 \leq F(v)-2S(v)+A_N .
 \end{gathered}
\]
The coefficient $1/2$ of $F(v)$ in the bound for $S(v)$ is optimal.
In fact,
\[
 \lim_{K\to\infty}
 \sup_{\substack{v\ \mathrm{satisfies}\ \eqref{eq:global-balanced-moments}\\
                   v\in X,\ F(v)\geq K}}
       \frac{S(v)}{F(v)}=\frac12.
\]
\end{proposition}

\begin{proof}
We use geodesic balls on $\mathbb S^N$ with normalized round measure
$\sigma$. The proof of Lemma~\ref{lem:global-two-regions} gives
$r=\varepsilon_N/16$ and two balls $D_i=B_r(p_i)$ such that
\[
 \int_{D_i}\rho_v\,dx\geq b_N,\qquad
 d_{\mathbb S^N}(p_1,p_2)\geq15r .
\]
Thus the balls $B_{2r}(p_i)$ are disjoint. We give the north pole
zero mass under $\rho_v\,dx$.
The pullback of $v$ to the sphere belongs to $W^{1,N}(\mathbb S^N)$.
Indeed, the approximants in Proposition~\ref{prop:spectrum-space-compatibility}
converge in $L^N(\mu)$ by Lemma~\ref{lem:global-finite-exponent}.
Since $d\sigma\leq C_Nd\mu$, they converge in $L^N(\sigma)$.
Their gradients converge in $L^N(\sigma)$ by conformal invariance.

Fix $i$ and set $K_i=B_{2r}(p_i)\setminus\overline D_i$.
Write $S_s=\partial B_s(p_i)$. The metric in geodesic polar
coordinates is uniformly equivalent on $K_i$ to the product metric.
Choose smooth $v_l$ with
$\sum_l\|v_l-v\|_{W^{1,N}(\mathbb S^N)}^N<\infty$. Then
\[
 \int_r^{2r}\sum_l\|v_l-v\|_{W^{1,N}(S_s)}^N\,ds
 \le C_N\sum_l\|v_l-v\|_{W^{1,N}(\mathbb S^N)}^N<\infty .
\]
For almost every $s$ the restrictions converge in $W^{1,N}(S_s)$.
The trace theorem on $B_s(p_i)$ identifies their $L^N(S_s)$ limit
with the interior trace of $v$. Since $S_s$ has dimension $N-1$, the slice
has a continuous representative.
Let $m_i(s)$ be its maximum and set
\[
 T_i=1+\operatorname{ess\,inf}_{r<s<2r}m_i(s).
\]
The maximum is measurable as the essential supremum of the slice.
The spherical average of $v$ belongs to $W^{1,N}(r,2r)$ by integration
in $\theta$. It is bounded and gives a lower bound for $m_i$.
Thus $T_i$ is finite. Choose a radius $s_i\in(r,2r)$ with the stated
trace property and $m_i(s_i)\leq T_i$. Such radii have positive measure.

Let $w_i=(v-T_i)_+$ in $B_{s_i}(p_i)$ and extend it by zero.
The positive part has zero trace on $\partial B_{s_i}(p_i)$, so this
extension lies in $W^{1,N}(\mathbb S^N)$. In Euclidean coordinates,
\[
 |w_i|\leq |v|+|T_i|,\qquad
 \nabla w_i=\mathbf1_{B_{s_i}(p_i)}\mathbf1_{\{v>T_i\}}\nabla v
 \quad\text{almost everywhere}.
\]
Hence $w_i\in X$, including when the ball contains the north pole.
Set $h=v-w_1-w_2$. At almost every point at most one of
$\nabla h,\nabla w_1,\nabla w_2$ is nonzero. Thus
\[
 \begin{aligned}
 |\nabla v|^N&=|\nabla h|^N+\sum_{i=1}^2|\nabla w_i|^N,\\
 R_N(\nabla U,\nabla v)&=R_N(\nabla U,\nabla h)
                      +\sum_{i=1}^2 R_N(\nabla U,\nabla w_i).
 \end{aligned}
\]
Integration gives both energy identities.

For almost every $s\in(r,2r)$ one has $\max_{S_s}h\geq T_i-1$.
Indeed, the maximum equals $\min\{m_i(s),T_i\}$ if $s<s_i$
and $m_i(s)$ if $s>s_i$. Write $d\sigma_s$ for surface measure
on $S_s$ normalized so that $d\sigma=d\sigma_s\,ds$.
Morrey's inequality on the $(N-1)$-sphere gives
\[
 T_i-1\leq
 \frac{1}{\sigma_s(S_s)}\int_{S_s}h\,d\sigma_s
 +C_N\left(\int_{S_s}|\nabla_{S_s}h|^N\,d\sigma_s\right)^{1/N}.
\]
The constant is uniform since $r$ depends only on $N$.
Multiply by $\sigma_s(S_s)$ and integrate in $s$.
H\"older's inequality and conformal invariance yield
\[
 T_i\leq 1+\frac1{\sigma(K_i)}\int_{K_i}h\,d\sigma+C_NP(h)^{1/N}
 \leq 1+\int h\,d\mu+C_N'P(h)^{1/N}.
\]
For the last inequality, apply Lemma~\ref{lem:global-finite-exponent}
to $h$ with $p=1$ and use $d\sigma\leq C_Nd\mu$.

Since $v\leq T_i+w_i$ on $D_i$, we have
$b_N\int e^v\,d\mu\leq e^{T_i}\int e^{w_i}\,d\mu$.
Taking logarithms and using $w_{3-i}\geq0$ gives
\begin{equation}\label{eq:balanced-slice-upper}
 \begin{aligned}
 S(v)&\leq S(w_i)+T_i-\int h\,d\mu-\int w_{3-i}\,d\mu-\log b_N\\
     &\leq S(w_i)+1-\log b_N+C_N'P(h)^{1/N}.
 \end{aligned}
\end{equation}
Sum over $i$ and use the energy identity. Then
\[
 2S(v)\leq F(v)-F(h)-\sum_{i=1}^2\mathcal D_N(w_i)
             +2(1-\log b_N)+2C_N'P(h)^{1/N}.
\]
By \eqref{eq:prelim-energy-comparison}, $F(h)\geq\alpha_NP(h)$.
Fix the finite constant
\[
 A_N=2(1-\log b_N)+\max_{x\geq0}
                  \bigl(2C_N'x-\tfrac12\alpha_N x^N\bigr).
\]
Taking $x=P(h)^{1/N}$ gives
\[
 \tfrac12F(h)+\sum_{i=1}^2\mathcal D_N(w_i)
 \leq F(v)-2S(v)+A_N .
\]
The left-hand side is nonnegative by \eqref{eq:prelim-energy-comparison}
and \eqref{eq:prelim-onofri}.
This proves \eqref{eq:global-balanced-improvement} and yields
$S(v)/F(v)\leq1/2+A_N/(2K)$ for $F(v)\geq K>0$.

To prove sharpness, consider a double cone of slope $k>N$.
Set $a_*=(N-1)^{1/q}$. Fix
$0<a_-<a_*<a_+$ and $0<d<a_-/3$. Let $e_1$ be the first coordinate
vector. For $L>1$ and $a\in[a_-,a_+]$, set
\[
 w_{L,a}(x)=k\sum_{\pm}
 \min\left\{L,\left(\log\frac{d}{|x\mp a e_1|}\right)_+\right\}.
\]
Assign the value $kL$ at each center. The summands have disjoint
supports. For fixed $L$, $w_{L,a}$ is Lipschitz with compact support,
hence belongs to $X$. All error bounds below are uniform in $a$.

The density of $\mu$ is bounded above and below on the two balls.
On each inner ball of radius $d e^{-L}$ the integrand $e^{w_{L,a}}$
equals $e^{kL}$. On the adjoining annulus it equals $(d/r)^k$,
where $r$ is the distance to the corresponding center. Thus
\[
 \int e^{w_{L,a}}\,d\mu\asymp e^{(k-N)L},\qquad
 0\leq\int w_{L,a}\,d\mu\leq C\int_0^d \log(d/r)r^{N-1}\,dr.
\]
Put $\rho_{L,a}=\rho_{w_{L,a}}$.
For every fixed $0<s<d$, outside the two $s$-balls one has
$e^{w_{L,a}}\leq(d/s)^k$. Therefore
\[
 \int_{\mathbb R^N\setminus(B_s(ae_1)\cup B_s(-ae_1))}
         \rho_{L,a}\,dx
 \leq C(d/s)^k e^{-(k-N)L}.
\]
The two $s$-balls have equal mass by evenness. Since $Z_0$ is even,
bounded and uniformly continuous on the supports, this gives
\[
 \sup_{a_-\leq a\leq a_+}
 \left|\int Z_0\rho_{L,a}\,dx-Z_0(ae_1)\right|\longrightarrow0
\]
by first taking $L\to\infty$, then $s\downarrow0$.
Now $Z_0(a_-e_1)>0>Z_0(a_+e_1)$. For fixed $L$ the integral
is continuous in $a$ by dominated convergence, since
$0\leq w_{L,a}\leq kL$. For each sufficiently large $L$ choose
$a_L\in[a_-,a_+]$ at which it vanishes. All translation moments vanish
by oddness of $Z_i$. Hence
$v_L=w_{L,a_L}-\int w_{L,a_L}\,d\mu$ satisfies
\eqref{eq:global-balanced-moments} exactly.

Since $Z_0(a_Le_1)\to0$ and $a_*$ is the unique positive zero of
$r\mapsto Z_0(re_1)$, $a_L\to a_*$. The tail bound and evenness give
\[
 \rho_{v_L}\,dx\rightharpoonup
 \tfrac12(\delta_{a_*e_1}+\delta_{-a_*e_1}).
\]

On each cone annulus $de^{-L}<r<d$, $|\nabla v_L|=k/r$.
The $N$-Dirichlet integral on each ball is $|\mathbb S^{N-1}|k^N L$,
and $\int |\nabla v_L|^{N-1}\,dx=O(1)$.
There $|\nabla U|\leq C$ and
$\bigl|R_N(A,b)-|b|^N\bigr|\leq C'(1+|b|^{N-1})$ for $|A|\leq C$,
by the mean value theorem. Outside the balls $\nabla v_L=0$. Thus
\begin{equation}\label{eq:global-cone-energies}
 S(v_L)=(k-N)L+O(1),\qquad
 F(v_L)=\frac{2|\mathbb S^{N-1}|k^N}{NM}L+O(1).
\end{equation}
For fixed $0<s<d$, the energy outside the two $s$-balls is $O_s(1)$,
since $|\nabla v_L|\leq k/s$ there. The two balls have equal energy
by evenness. Hence $\omega_{v_L}$ has the same weak limit as
$\rho_{v_L}\,dx$.

For $k=Nq$ one has $k-N=q$ and $M=|\mathbb S^{N-1}|k^{N-1}$.
It follows that $S(v_L)/F(v_L)\to1/2$ and
$S(v_L)-bF(v_L)=q(1-2b)L+O(1)\to\infty$ for every $b<1/2$.
\end{proof}

\begin{theorem}[Unconditional global stability]
\label{thm:global-unconditional}
For $N\geq3$ there is $c_N>0$ such that
\begin{equation}\label{eq:global-unconditional}
 c_Nr(u)\leq\mathcal D_N(u)\leq\beta_Nr(u)
 \qquad(u\in X).
\end{equation}
In particular, $\mathcal D_N(u)\geq c_Nd_N(u)^N$ for every $u\in X$.
\end{theorem}

\begin{proof}
Given $u\in X$, choose $v$ as in Lemma~\ref{lem:global-balanced-representative}.
By \eqref{eq:global-balanced-improvement} and \eqref{eq:prelim-energy-comparison},
\[
 2\mathcal D_N(u)=2F(v)-2S(v)
 \geq F(v)-A_N\geq\alpha_Nr(u)-A_N .
\]
Set $K_N=\max\{1,2A_N/\alpha_N\}$.
For $r(u)\geq K_N$ this yields
$\mathcal D_N(u)\geq\alpha_N r(u)/4$.
For $r(u)\leq K_N$ use Lemma~\ref{thm:global-sublevels}.
Take $c_N=\min\{\alpha_N/4,c_{N,K_N}\}$.
Corollary~\ref{cor:prelim-upper-bound} gives the upper bound.
The gradient estimate follows from $d_N(u)^N\leq r(u)$.
This proves Theorem~\ref{thm:global}, including \eqref{eq:intro-global-stability}.
\end{proof}

\begin{theorem}[Quantitative two-bubble approximation]
\label{thm:quantitative-two}
Let $A_N$ be as in Proposition~\ref{prop:global-balanced-improvement}.
There is $C_N>0$ such that for every $v\in X$ satisfying
\eqref{eq:global-balanced-moments} there are $h_1,h_2\in\mathcal M$
with
\[
 P(v-h_1-h_2)\leq C_N\bigl[F(v)-2S(v)+A_N\bigr].
\]
\end{theorem}

\begin{proof}
Take $h,w_1,w_2$ from Proposition~\ref{prop:global-balanced-improvement}.
By Lemma~\ref{lem:global-orbit-minimizers} and
\eqref{eq:intro-moving-distance}, choose
$h_i=U_{\lambda_i,a_i}-U$ realizing $r(w_i)$.
Theorem~\ref{thm:global-unconditional} gives
\[
 P(w_i-h_i)\leq r(w_i)\leq c_N^{-1}\mathcal D_N(w_i).
\]
Since $P(h)\leq\alpha_N^{-1}F(h)$, the triangle inequality yields
\[
 \begin{aligned}
 P(v-h_1-h_2)
 &\leq 3^{N-1}\left(P(h)+\sum_{i=1}^2P(w_i-h_i)\right)\\
 &\leq 3^{N-1}\max\{2/\alpha_N,1/c_N\}
       \left(\tfrac12 F(h)+\sum_{i=1}^2\mathcal D_N(w_i)\right).
 \end{aligned}
\]
The decomposition in Proposition~\ref{prop:global-balanced-improvement}
bounds the last parenthesis by $F(v)-2S(v)+A_N$.
\end{proof}

This proves the remainder in Theorem~\ref{thm:intro-endpoint}
with the constant from the slice estimate.
The proof does not allow us to replace $A_N$ by $A_N^{\mathrm{opt}}$.
Theorem~\ref{thm:low-slope} gives the low-energy slope.
Proposition~\ref{prop:four-positive} completes the positivity assertion.

Suppose $0<d_N(u_j)\to0$ and $\sup_j Q(u_j)<\infty$. By
\eqref{eq:global-unconditional},
\[
 r(u_j)\leq c_N^{-1}Q(u_j)d_N(u_j)^N\to0 .
\]
Theorem~\ref{thm:sharp-local-gradient} gives
$\liminf_j Q(u_j)\geq c_*$. This applies to any subsequence realizing
a finite lower limit. Conversely,
$\{0<d_N(u),\ r(u)\leq\delta^N\}\subset\{0<d_N(u)\leq\delta\}$.
Thus
\[
 c_*\leq \lim_{\delta\downarrow0}\inf_{0<d_N(u)\leq\delta}Q(u)
 \leq \lim_{\delta\downarrow0}\mathcal C_N(\delta^N)=c_* .
\]
By Theorems~\ref{thm:global-unconditional} and~\ref{thm:strict-gradient},
$0<c_N\leq C_{\mathrm{glob}}^\nabla\leq \mathcal C_N(\delta)<c_*$
for every $\delta>0$. These are the local limits and strict
comparison in Theorem~\ref{thm:intro-sharp-constant}.
If $0<d_N(u_j)\to0$ and $Q(u_j)\to c_*$, then $r(u_j)\to0$ as above.
Theorem~\ref{cor:sharp-near-optimal-structure} gives
Theorem~\ref{thm:intro-near-optimal}.

\begin{corollary}[Optimized reverse entropy]
\label{cor:global-reverse-entropy}
There is $C_N>0$ such that
\[
 S_*(u)\leq C_N\mathcal D_N(u)\qquad(u\in X).
\]
Moreover,
\begin{equation}\label{eq:global-quotient-identity}
 \alpha_Nr(u)\leq\mathcal D_N(u)+S_*(u)\leq\beta_Nr(u).
\end{equation}
\end{corollary}

\begin{proof}
Taking the infimum of $F(G_Tu)=\mathcal D_N(u)+S(G_Tu)$ and using
\eqref{eq:prelim-energy-comparison} gives \eqref{eq:global-quotient-identity}.
By \eqref{eq:global-unconditional},
\[
 S_*(u)\leq\beta_Nr(u)\leq\frac{\beta_N}{c_N}\mathcal D_N(u).
\]
\end{proof}

Lemma~\ref{lem:global-orbit-minimizers} gives minimizers for $S_*(u)$ and
$r(u)$. Lemma~\ref{lem:bubble-orbit-sobolev} gives a minimizer for $d_N(u)$.
Theorem~\ref{thm:sharp-log} gives the logarithmic bound and its
sharpness in Corollary~\ref{thm:intro-global}.

\begin{remark}
Carlen~\cite[Theorem~4.3, equation~(50)]{Carlen2025} proved, in the
present normalization, $\mathcal D_2(u)\geq\tfrac12S_*(u)$.
For $N\geq3$, \eqref{eq:global-unconditional} and
\eqref{eq:global-quotient-identity} imply
$\mathcal D_N(u)\geq(c_N/\beta_N) S_*(u)$.
We do not determine the best constants in these linear bounds.
\end{remark}

\begin{corollary}[Several separated regions]
\label{cor:separated-bubbles}
Let $k\geq2$ be an integer and $b,\delta>0$.
Suppose $v\in X$ and there are $k$ measurable sets $E_i$
at pairwise spherical distance at least $\delta$ with
$\int_{E_i}\rho_v\,dx\geq b$.
There are constants $A,C>0$ depending only on $N,k,b,\delta$ such that
\[
 kS(v)\leq F(v)+A,\qquad
 \inf_{h_1,\ldots,h_k\in\mathcal M}
 P\left(v-\sum_{i=1}^k h_i\right)\leq C\bigl[F(v)-kS(v)+A\bigr].
\]
For each $0<b<1/k$ and sufficiently small $\delta>0$ the factor $k$
cannot be increased, even for balanced functions.
\end{corollary}

\begin{proof}
Cover $\mathbb S^N$ by $J=J(N,r)$ balls of radius
$r=\min\{\delta/8,1/8\}$. For each $E_i$ choose a ball $D_i$ whose
intersection with $E_i$ has mass at least $b/J$.
The centers are at least $\delta-2r\geq6r$ apart.
The doubled balls are disjoint. The slice construction in
Proposition~\ref{prop:global-balanced-improvement} on these balls
gives $v=h+\sum_i w_i$ with $w_i\geq0$ and
$F(v)=F(h)+\sum_i F(w_i)$.
On each ball the first line of \eqref{eq:balanced-slice-upper}
gives, with the corresponding bound for $T_i$,
\[
 S(v)\leq S(w_i)+1+\log(J/b)+C_{N,r}P(h)^{1/N}
                -\sum_{l\ne i}\int w_l\,d\mu.
\]
Sum and use $F(h)\geq\alpha_N P(h)$ and Young's inequality to get
\[
 \tfrac12F(h)+\sum_i\mathcal D_N(w_i)\leq F(v)-kS(v)+A.
\]
Apply Theorem~\ref{thm:global-unconditional} to each $w_i$ as in
Theorem~\ref{thm:quantitative-two}. The triangle inequality gives
the claim with $C=(k+1)^{N-1}\max\{2/\alpha_N,1/c_N\}$.

For sharpness take the vertices $e_1',\ldots,e_k'$ of a regular
$k$-gon in the unit circle of a coordinate plane. For $k=2$ take
two antipodal points. Fix $0<a_-<a_*=(N-1)^{1/q}<a_+$ and
$0<2d<a_-\min_{i\ne j}|e_i'-e_j'|$. Set
\[
 w_{L,a}(x)=Nq\sum_{i=1}^k
       \min\{L,(\log(d/|x-ae_i'|))_+\},\qquad a_-\le a\le a_+ .
\]
The cyclic symmetry and reflection in the remaining coordinates
cancel all translation moments. By the cone estimates, uniformly in $a$,
\[
 \int_{B_s(ae_i')}\rho_{w_{L,a}}\,dx=\frac1k+o(1)
 \quad(0<s<d),\qquad
 \int Z_0\rho_{w_{L,a}}\,dx=Z_0(ae_1)+o(1).
\]
The second relation follows by letting $s\downarrow0$ after $L\to\infty$.
Choose $a_L\to a_*$ by the sign change of $Z_0$.
Then $v_L=w_{L,a_L}-\int w_{L,a_L}d\mu$ is balanced.
Disjoint small balls about the limiting vertices satisfy both
hypotheses for fixed $b<1/k$ and sufficiently small $\delta$.
The integrals in \eqref{eq:global-cone-energies} give
\[
 S(v_L)=qL+O(1),\qquad F(v_L)=kqL+O(1).
\]
Thus increasing $k$ in the first inequality makes its deficit
unbounded below.
\end{proof}

\noindent\textbf{The low-energy slope and the additive constant.}
We compute the slope at zero by projecting off the symmetry modes.
In dimension four a separate high-energy test gives strict positivity.

\begin{theorem}[Sharp balanced slope at zero energy]
\label{thm:low-slope}
For $N\geq3$ let $\nu_*$ be as in Corollary~\ref{cor:spectrum-transverse}.
Then
\[
 \lim_{\delta\downarrow0}\ 
 \sup_{\substack{v\in X\ \mathrm{balanced}\\0<F(v)\leq\delta}}
       \frac{S(v)}{F(v)}=\frac1{\nu_*}.
\]
For $N=3,4$ there are $\varepsilon_N,\delta_N>0$ such that
$2S(v)\leq(1-\varepsilon_N)F(v)$ for every balanced $v$ with
$F(v)\leq\delta_N$. For $N\geq5$ there are balanced $v$ of arbitrarily
small positive energy with $2S(v)>F(v)$.
If $0<F(v_j)\to0$ and $S(v_j)/F(v_j)\to1/\nu_*$ for balanced $v_j$,
put $t_j^2=B(v_j)+P(v_j)$. Then $P(v_j)=o(t_j^2)$ and, along a
subsequence, $v_j/t_j$ converges strongly in $\mathcal H$ to a
$(0,2)$ eigenfunction $w$ with $B(w)=1$.
\end{theorem}

\begin{proof}
Let $v_j$ be balanced with $0<F(v_j)\to0$. Take a subsequence
realizing the upper limit of $S(v_j)/F(v_j)$. Set
$t_j^2=B(v_j)+P(v_j)$ and $w_j=v_j/t_j$.
By \eqref{eq:prelim-energy-comparison}, $F(v_j)\asymp t_j^2$.
The mean of $w_j$ vanishes and $B(w_j)\leq1$.
By \eqref{eq:spectrum-poincare} and Theorem~\ref{thm:spectrum-complete},
after extraction $w_j\rightharpoonup w$ in $\mathcal H$ and
$w_j\to w$ in $L^2(\mu)$.
Since $\int Z\,d\mu=\int Ze^{v_j}\,d\mu=0$, we have
\[
 \left|\int Zv_j\,d\mu\right|
 \leq\|Z\|_\infty\int(e^{v_j}-1-v_j)\,d\mu
 =\|Z\|_\infty(e^{S(v_j)}-1)=O(t_j^2).
\]
Here $0\leq S(v_j)\leq F(v_j)$. Thus $w$ is orthogonal to
$1,Z_0,\ldots,Z_N$. Lemmas~\ref{lem:nl-entropy} and
\ref{lem:nl-energy-defect} and Corollary~\ref{cor:spectrum-transverse} give
\[
 \begin{aligned}
 \lim_j\frac{S(v_j)}{t_j^2}
   &=\frac12\int w^2\,d\mu\leq\frac{B(w)}{2M\nu_*},\\
 \liminf_j\frac{F(v_j)}{t_j^2}
   &\geq\frac{B(w)}{2M}+\frac{c_N}{NM}(1-B(w)).
 \end{aligned}
\]
Put $b=B(w)\in[0,1]$. The lower bound for the scaled energy is
strictly positive. Hence
\[
 \limsup_j\frac{S(v_j)}{F(v_j)}
 \leq\frac1{\nu_*}\,\frac{b}{b+(2c_N/N)(1-b)}
 \leq\frac1{\nu_*}.
\]
Equality requires $B(w)=1$ and equality in
\eqref{eq:spectrum-sharp-transverse-gap}. Thus $w$ is a
$(0,2)$ eigenfunction. In this case
$B(w_j)\to1$, so $w_j\to w$ in $\mathcal H$ and
$P(v_j)/t_j^2=1-B(w_j)\to0$. If the original quotients tend to
$1/\nu_*$, this argument applies to every subsequence. Thus the
last limit holds for the whole sequence.

For the reverse bound, take a real eigenfunction $\phi$ in that
eigenspace with $\int\phi^2\,d\mu=1$. By Proposition~\ref{prop:spectrum-space-compatibility} and
\eqref{eq:spectrum-eigenfunctions}, $\phi,Z_0,\ldots,Z_N\in X$ are bounded.

The map $(t,b)\mapsto\int Z e^{t\phi+b\cdot Z}\,d\mu$ is smooth
near $(0,0)\in\mathbb R\times\mathbb R^{N+1}$ and vanishes there.
Its $b$-derivative at zero is the positive definite Gram matrix
$\int Z\otimes Z\,d\mu$. Its $t$-derivative there vanishes.
The implicit function theorem gives $b(t)=O(t^2)$ such that
$v_t=t\phi+b(t)\cdot Z$ satisfies the moment equations.
Orthogonality to constants gives $\int v_t\,d\mu=0$.
Since $\|v_t\|_\infty=O(|t|)$, Taylor's formula yields
\[
 S(v_t)=\tfrac12\int v_t^2\,d\mu+O(|t|^3)
       =\tfrac12 t^2+O(|t|^3).
\]
The integrand $t^{-2}R_N(\nabla U,\nabla v_t)$
converges to $\tfrac N2 A_U\nabla\phi\cdot\nabla\phi$.
Lemma~\ref{lem:energy-comparison} bounds it by
$C(|\nabla U|^{N-2}G^2+G^N)$ with
$G=|\nabla\phi|+\sum_{i=0}^N|\nabla Z_i|$. This bound is integrable.
Since $B(\phi)=M\nu_*$, dominated convergence gives
\[
 F(v_t)=\frac{t^2}{2M}B(\phi)+o(t^2)
       =\tfrac12\nu_*t^2+o(t^2),\qquad
 \lim_{t\to0}\frac{S(v_t)}{F(v_t)}=\frac1{\nu_*}.
\]

For $N=3,4$ the values of $s_2$ are respectively
$2/\sqrt3+(\sqrt{19/3}-1)/2$ and $\sqrt{3/2}+\sqrt{5/2}-1$.
Both exceed $9/5$, so $\nu_*=s_2+s_2(s_2-1)/N>2$.
For $N\geq5$, put $x=N-5$. We have
\[
 \begin{aligned}
 &N[3+\sqrt3(N-2)]^2-2(N-1)(N-2+2\sqrt3)^2\\
 &\quad=x^3+(13-2\sqrt3)x^2+(36-8\sqrt3)x+12-6\sqrt3>0 .
 \end{aligned}
\]
Taking square roots gives
$(\sqrt3-b_2)(\sqrt3-b_2+N-2)>b_2^2=a_2(a_2+N-2)$.
Thus $s_2<\sqrt3$ and $\nu_*<\sqrt3+(3-\sqrt3)/5<2$.
For $N=3,4$, take $\varepsilon_N=(1-2/\nu_*)/2>0$ and use
the low-energy limit. If $F(v)=0$, then $S(v)=0$ as well.
For $N\geq5$ the balanced curve satisfies
$2S(v_t)-F(v_t)=(1-\nu_*/2)t^2+o(t^2)>0$
for small $t\ne0$. Proposition~\ref{prop:global-balanced-improvement}
gives the finite upper bound.
\end{proof}

\begin{lemma}[A symmetric pair of extremals]\label{lem:half-space-pair}
Let $N\geq3$, $a_*=(N-1)^{1/q}$, $H_\pm=\{x:\pm x_1>0\}$ and
\[
 g(x)=N\log(1+|x|^q)-Nq\log|x-a_*e_1|.
\]
For each sufficiently large $\lambda$ one can choose $a_\lambda>0$
with $a_\lambda\to a_*$ so that $v_\lambda$ defined by
\[
 w_\lambda=\max\{h_{\lambda,a_\lambda e_1},h_{\lambda,-a_\lambda e_1}\},
 \qquad v_\lambda=w_\lambda-\int w_\lambda\,d\mu
\]
is balanced.
Let $\theta$ be uniform on
$\mathbb S^{N-1}$ and set $H_{N-1}=\sum_{k=1}^{N-1}1/k$. Then
$F(v_\lambda)=2q\log\lambda+O(1)$ and
\begin{equation}\label{eq:half-space-limit}
 \begin{aligned}
 \lim_{\lambda\to\infty}\bigl(2S(v_\lambda)-F(v_\lambda)\bigr)
   &=2\log2+H_{N-1}+q\bigl(\mathbb E\log|\theta_1|-\log a_*\bigr)\\
   &\quad-2\int_{H_+}g\,d\mu .
 \end{aligned}
\end{equation}
\end{lemma}

\begin{proof}
Fix $0<a_-<a_*<a_+$. For $a\in[a_-,a_+]$ put
$h_\pm=h_{\lambda,\pm ae_1}$ and $w=\max\{h_+,h_-\}$.
On $H_\pm$ we have $w=h_\pm$ by monotonicity of $U$ in the radius.
The traces agree on $x_1=0$.
The weak gradient of $w$ is the corresponding piecewise gradient,
so $w\in X$. Reflection in each coordinate gives all the translation
moments. With $m_\lambda(a)=\int e^w\,d\mu$ we have
\[
 \begin{aligned}
 m_\lambda(a)&=2\int_{y_1>-\lambda a}d\mu(y)=2+o(1),\\
 \int Z_0\rho_w\,dx
 &=\frac{2}{m_\lambda(a)}\int_{y_1>-\lambda a}
          Z_0(ae_1+y/\lambda)\,d\mu(y)=Z_0(ae_1)+o(1).
 \end{aligned}
\]
Both estimates are uniform in $a$. Indeed, first restrict to a fixed
ball in $y$ and then use boundedness of $Z_0$ on its complement.
The second integral depends continuously on $a$ for fixed $\lambda$.
Since
\[
 Z_0(ae_1)=N\frac{1-(q-1)a^q}{1+a^q},
\]
it vanishes in the limit only at $a_*$. There is a zero
$a=a_\lambda$ of the dilation moment, and $a_\lambda\to a_*$.
In the rest of the proof use this $a$ and write $m_\lambda=m_\lambda(a)$.

Set $b_\lambda=w+q\log\lambda$. On $H_+$,
\[
 b_\lambda=N\log(1+|x|^q)-N\log(\lambda^{-q}+|x-ae_1|^q).
\]
For $|x|\geq 2a_++2$ this is $O(|x|^{-1})$, uniformly for $\lambda\geq1$.
Near $ae_1$ its absolute value is bounded by
$C(1+|\log|x-ae_1||)$. The integral over $B_\delta(ae_1)$ is
$O(\delta^N(1+|\log\delta|))$ for small $\delta$.
By reflection and convergence off the two poles,
\begin{equation}\label{eq:pair-mean}
 \int b_\lambda\,d\mu\longrightarrow 2\int_{H_+}g\,d\mu .
\end{equation}

For measurable $E\subset\mathbb R^N$ put
\[
 I_E=\frac1{NM}\int_E
    \bigl(|\nabla U_{\lambda,ae_1}|^N-|\nabla U|^N\bigr)\,dx .
\]
The difference is $O_\lambda(|x|^{-N-1})$ at infinity.
Indeed, both gradients equal $-Nq x/|x|^2+O_\lambda(|x|^{-2})$ there.
For $B=b_\lambda$, integration against
$-\Delta_N U=e^U$ yields
\[
 \frac1M\int |\nabla U|^{N-2}\nabla U\cdot\nabla B\,dx
   =\int B\,d\mu .
\]
On $\partial B_R$ the boundary term is $O_\lambda(R^{-1})$.
The radial identity in the proof of Proposition~\ref{thm:equality}
gives $I_{\mathbb R^N}=q\log\lambda$.
For the pair, reflection and invariance under addition of constants give
\[
 \begin{aligned}
 F(v_\lambda)&=2q\log\lambda-2I_{H_-}-\int b_\lambda\,d\mu,\\
 S(v_\lambda)&=q\log\lambda+\log m_\lambda-\int b_\lambda\,d\mu,\\
 2S(v_\lambda)-F(v_\lambda)&=2\log m_\lambda+2I_{H_-}-\int b_\lambda\,d\mu .
 \end{aligned}
\]

To evaluate $I_{H_-}$, truncate both integrals at radius $R$.
Moving the first truncation ball from $0$ to $ae_1$ costs $O(a/R)$,
by the bound $C R^{-N}$ on the intervening shell.
In polar coordinates about $ae_1$ a ray with $\theta_1<0$
enters $H_-$ at radius $a/|\theta_1|$. Thus, writing
$f_\lambda(r)=(r^q/(\lambda^{-q}+r^q))^N$,
\[
 2I_{H_-}=q\lim_{R\to\infty}
 \left(\mathbb E\int_{\min\{R,a/|\theta_1|\}}^R
            f_\lambda(r)\frac{dr}{r}
       -\int_0^R f_1(r)\frac{dr}{r}\right).
\]
In the first integral, replacing $f_\lambda$ by one costs at most
$N\lambda^{-q}\int_a^\infty r^{-1-q}\,dr$.
For $R\ge1$,
\[
 \int_{\min\{R,a/|\theta_1|\}}^R\frac{dr}{r}-\log R
 =\max\{\log|\theta_1|-\log a,-\log R\}.
\]
The absolute value is bounded by $|\log|\theta_1||+|\log a|$.
Dominated convergence gives the limit $\mathbb E\log|\theta_1|-\log a$
after angular integration.
For $z_R=R^q/(1+R^q)$,
\[
 \int_0^R f_1(r)\frac{dr}{r}
 =\frac1q\int_0^{z_R}\frac{z^{N-1}}{1-z}\,dz
 =\frac1q\left(\log(1+R^q)-\sum_{k=1}^{N-1}\frac{z_R^k}{k}\right).
\]
Consequently
\[
 2I_{H_-}=H_{N-1}+q(\mathbb E\log|\theta_1|-\log a_\lambda)
              +O(\lambda^{-q}).
\]
Substitution and \eqref{eq:pair-mean} prove both assertions.
\end{proof}

\begin{proposition}[Strict positivity in dimension four]\label{prop:four-positive}
In dimension $N=4$ the balanced functions in Lemma~\ref{lem:half-space-pair}
satisfy
\[
 A_4^{\mathrm{opt}}\geq
 \lim_{\lambda\to\infty}\bigl(2S(v_\lambda)-F(v_\lambda)\bigr)>\frac{19}{1500}>\frac1{100}.
\]
Consequently $0<A_N^{\mathrm{opt}}<\infty$ for every $N\geq4$.
\end{proposition}

\begin{proof}
Let $N=4$, $q=4/3$ and $a_*=3^{3/4}$.
Under the probability $2\mu$ restricted to $H_+$ put
\[
 r=|x|,\quad t=\frac{r^q}{1+r^q},\quad
 \operatorname{cos}\alpha=x_1/r,\qquad
 u=\min\{r/a_*,a_*/r\}.
\]
Let $\ell=|\mathbb S^1|/4$ be the length of a quadrant.
The variables $t$ and $\alpha$ are independent, with densities
$3t^2$ on $(0,1)$ and $2\operatorname{sin}^2\alpha/\ell$ on $(0,\ell)$.
Write $\mathbb E_t$ and $\mathbb E_\alpha$ for the two averages.
Then
\[
 \mathbb E\log|\theta_1|=\mathbb E_\alpha\log(\operatorname{cos}\alpha)
 =-\log2-\tfrac12,\qquad
 \mathbb E_t\log(1+r^q)=-\int_0^1 3t^2\log(1-t)\,dt=H_3 .
\]
For the first identity, use $2\operatorname{sin}^2\alpha=1-\operatorname{cos}(2\alpha)$.
The double-angle formula gives
$\int_0^{\ell}\log(\operatorname{cos}\alpha)\,d\alpha=-\ell\log2$.
The integral with the factor $\operatorname{cos}(2\alpha)$ equals
$\int_0^{\ell}\operatorname{sin}^2\alpha\,d\alpha=\ell/2$ by parts.

The equality $r=a_*$ corresponds to $t=3/4$. Integration by parts gives
\[
 \mathbb E_t\log\max\{r,a_*\}
 =\log a_*+\frac34\int_{3/4}^1\frac{1-t^3}{t(1-t)}\,dt
 =\frac34\log4+\frac{45}{128}.
\]
Set
\[
 J(u)=\frac2\ell\int_0^{\ell}
   \log|1-ue^{i\alpha}|\operatorname{sin}^2\alpha\,d\alpha .
\]
Since $|x-a_*e_1|=\max\{r,a_*\}|1-ue^{i\alpha}|$,
\[
 2\int_{H_+}g\,d\mu
 =4H_3-\frac{16}3
 \left(\frac34\log4+\frac{45}{128}+\mathbb E_t J(u)\right).
\]
Equation~\eqref{eq:half-space-limit} becomes
\begin{equation}\label{eq:four-positive-limit}
 \lim_{\lambda\to\infty}(2S(v_\lambda)-F(v_\lambda))
 =\frac{26}3\log2-\log3-\frac{103}{24}+\frac{16}3\mathbb E_t J(u).
\end{equation}

For $0\le u<1$ expand
$\log|1-ue^{i\alpha}|=-\sum_{k\ge1}u^k\operatorname{cos}(k\alpha)/k$.
In the angular average the only even term is $u^2/4$.
For odd $k$ the coefficient is
\[
 -\frac{\operatorname{sin}(k\ell)}{\ell k}
          \left(\frac1k+\frac{k}{k^2-4}\right).
\]
Indeed, integrate the product of $\operatorname{cos}(k\alpha)$
and $1-\operatorname{cos}(2\alpha)$.
The averaged series converges absolutely and uniformly on $[0,1]$.
The integral is continuous at one since
$\operatorname{sin}\alpha\leq|1-ue^{i\alpha}|\leq2$.
From $k=3$ on, the odd terms alternate with decreasing magnitude.
It follows that
\[
 \begin{aligned}
 J(u)&\geq-\frac{2u}{3\ell}+\frac{u^2}4
          +\frac{14u^3}{45\ell}-\frac{46u^5}{525\ell}\\
 &\geq p(u):=\frac{-425u+250u^2+198u^3-56u^5}{1000},
 \end{aligned}
\]
where $1.570<\ell<1.571$. All terminating decimals here and below
denote exact rational numbers. These bounds follow by truncating
the alternating series for $\operatorname{arctan} x$ after four and
five terms in
$\ell/2=\operatorname{arctan}(1/2)+\operatorname{arctan}(1/3)$.

On $[0,1]$ we have $p''(u)=1/2+u(1188-1120u^2)/1000\geq1/2$.
The quadratic lower bound at $11/20$ gives
\[
 p(u)\geq p(11/20)-p'(11/20)^2>-129/1000.
\]
Put $x=t/(3(1-t))$. Then $u^4=\min\{x,x^{-1}\}^3$.
The two branches meet at $t=3/4$. On the indicated intervals,
\[
 \begin{aligned}
 t\in[0,0.30]\cup[0.95,0.98]:\quad
 &u^4\le\max\{1/7,3/19\}^3<(0.251)^4,\\
 t\in[0.70,0.80]:\quad &u^4\ge\min\{7/9,3/4\}^3>(0.80)^4,\\
 t\in[0.72,0.78]:\quad &u^4\ge\min\{6/7,11/13\}^3>(0.88)^4,\\
 t\in[0.98,1]:\quad &u^4\le(3/49)^3<(0.125)^4.
 \end{aligned}
\]
At $0$ and $1$ use the continuous extension.
Since $p'$ is increasing and $p'(0.251)<0<p'(0.80)$, it suffices to use
\[
 \begin{aligned}
 p(0.251)&>-0.088,& p(0.80)&>-0.098,\\
 p(0.88)&>-0.076,& p(0.125)&>-0.050 .
 \end{aligned}
\]
The third interval is contained in the second. Its additional gain
is $(98-76)/1000$. Integrating with density $3t^2$ gives
\[
 \begin{aligned}
 1000\,\mathbb E_t J(u)
 &>-129+41(0.30^3+0.98^3-0.95^3)+31(0.80^3-0.70^3)\\
 &\quad+22(0.78^3-0.72^3)+79(1-0.98^3)\\
 &=-112.342983>-113 .
 \end{aligned}
\]
Finally $\log2>693/1000$ and $\log3<1099/1000$.
For example, for $x=2,3$ put $z=(x-1)/(x+1)$ and use
\[
 0<\log x-2\sum_{j=0}^4\frac{z^{2j+1}}{2j+1}
 \leq\frac{2z^{11}}{11(1-z^2)} .
\]
Thus the right-hand side of \eqref{eq:four-positive-limit} exceeds
\[
 \frac{26}3\frac{693}{1000}-\frac{1099}{1000}
 -\frac{103}{24}-\frac{16}3\frac{113}{1000}
 =\frac{19}{1500}>\frac1{100}.
\]
The upper bound follows from Proposition~\ref{prop:global-balanced-improvement}.
For $N\geq5$ use Theorem~\ref{thm:low-slope}.
\end{proof}

\section{Two-point concentration and bubble scales}\label{sec:concentration}

Fix $v\in X$ with $\int v\,d\mu=0$. Write $P=P(v)$ and
\[
 dE_v=\frac1{NM}R_N(\nabla U,\nabla v)\,dx,\qquad
 E_v(\mathbb R^N)=F(v).
\]
For $L\geq1$ set $a=LP^{1/N}$ and $w=(v-a)_+$.
If $P=0$, then $v=w=0$. Otherwise Lemma~\ref{lem:global-finite-exponent}
gives
\begin{equation}\label{eq:global-truncation-errors}
 \begin{split}
 \int w^N\,d\mu
 &\leq a^{-N}\int|v|^{2N}\,d\mu\leq C_NL^{-N}P,\\
 \int w^2\,d\mu&\leq C_NP^{2/N},\qquad
 \int w\,d\mu\leq C_NP^{1/N}.
 \end{split}
\end{equation}
Let $0\leq\chi\leq1$ be smooth on $\mathbb R^N$ and satisfy
\[
 |\nabla\chi|^N+|\nabla U|^{N-2}|\nabla\chi|^2\leq C_\chi\mu .
\]
This holds for every smooth spherical cutoff by the proof of
Lemma~\ref{lem:global-two-regions}. The product rule and
\eqref{eq:global-truncation-errors} give $\chi w\in X$.
Use $\nabla w=\mathbf1_{\{v>a\}}\nabla v$ and apply
Lemma~\ref{lem:global-bregman-localization} with
$b=\chi\nabla w$ and $c=w\nabla\chi$. For every $\varepsilon>0$,
\begin{equation}\label{eq:global-local-energy}
 F(\chi w)\leq(1+\varepsilon)\int_{\{v>a\}}\chi\,dE_v
       +C_{N,\chi,\varepsilon}\int(w^2+w^N)\,d\mu .
\end{equation}
Here $C_{N,\chi,\varepsilon}$ depends on $\chi$ only through $C_\chi$.
If $\chi=1$ on a set $A$ with $\int_A\rho_v\,dx\geq b>0$, then
$b\int e^v\,d\mu\leq e^a\int e^{\chi w}\,d\mu$.
Apply \eqref{eq:prelim-onofri} to $\chi w$ and use
$\int\chi w\,d\mu\leq\int w\,d\mu$ to obtain
\begin{equation}\label{eq:global-two-region-onofri}
 \begin{split}
 S(v)\leq{}&(1+\varepsilon)\int\chi\,dE_v
    +C_{N,\chi,\varepsilon}\bigl(L^{-N}P+P^{2/N}\bigr)\\
    &+(L+C_N)P^{1/N}-\log b.
 \end{split}
\end{equation}

\begin{theorem}[Concentration at the sharp balanced coefficient]
\label{thm:balanced-rigidity}
Let $v_j\in X$ satisfy \eqref{eq:global-balanced-moments} and
$F_j:=F(v_j)\to\infty$. Assume $F_j\ge1$.
For $i=1,2$ take sets $A_{i,j}$ and smooth cutoffs
$0\leq\chi_{i,j}\leq1$ satisfying \eqref{eq:global-two-region-mass}
and \eqref{eq:global-cutoff-weights}, with $b_N,C_N$ replaced
by fixed $b>0$ and $C<\infty$. Put
\[
 L_j=\log(2+F_j),\qquad a_j=L_jP(v_j)^{1/N},\qquad
 w_{i,j}=\chi_{i,j}(v_j-a_j)_+ .
\]
On $\mathbb S^N=\mathbb R^N\cup\{\infty\}$ set
\[
 d\nu_j=\rho_{v_j}\,dx,\qquad
 d\omega_j=\frac{R_N(\nabla U,\nabla v_j)}{NM F_j}\,dx .
\]
Then $S(v_j)/F_j\to1/2$ if and only if
\[
 \frac{F(w_{1,j})+F(w_{2,j})}{F_j}\to1,\qquad
 \frac{\mathcal D_N(w_{1,j})+\mathcal D_N(w_{2,j})}{F_j}\to0 .
\]
In this case $F(w_{i,j})/F_j\to1/2$ for $i=1,2$.

Assume now that $S(v_j)/F_j\to1/2$.
The pairs $(\nu_j,\omega_j)$ are weakly precompact.
For every joint limit $(\nu,\omega)$ there are distinct $p_1,p_2$
and $0<m<1$ such that
\[
 \nu=m\delta_{p_1}+(1-m)\delta_{p_2},\qquad
 \omega=\tfrac12\delta_{p_1}+\tfrac12\delta_{p_2}.
\]
Up to interchange, either $p_1=0$, $p_2=\infty$, $m=1/N$, or
$p_1=r e$, $p_2=-s e$, where $e\in\mathbb S^{N-1}$, $r,s>0$ and
\[
 r^{1-q}+s^{1-q}=(q-1)(r+s),\qquad
 m=\frac{A(s)}{A(r)+A(s)},\qquad
 A(r)=\frac{Nq r^{q-1}}{1+r^q}.
\]
\end{theorem}
\begin{proof}
Write $S_j=S(v_j)$ and $P_j=P(v_j)\leq F_j/\alpha_N$.
Then $a_j=o(F_j)$ and \eqref{eq:global-truncation-errors} gives
$\int w_{i,j}\,d\mu=O(P_j^{1/N})=o(F_j)$. Since
$0\leq w_{i,j}\leq(v_j)_+$ and $\chi_{i,j}=1$ on $A_{i,j}$,
\[
 b e^{S_j-a_j}\leq\int e^{w_{i,j}}\,d\mu\leq1+e^{S_j}.
\]
Thus $S(w_{i,j})=S_j+o(F_j)$, since $S_j\geq0$. Put
$t_j=\boldsymbol{1}_{\{v_j>a_j\}}(\chi_{1,j}+\chi_{2,j})$.
The cutoffs are disjoint, so $0\leq t_j\leq1$. Apply
\eqref{eq:global-local-energy} to each cutoff.
By \eqref{eq:global-cutoff-weights} and \eqref{eq:global-truncation-errors},
\begin{equation}\label{eq:global-localized-sum}
 \frac{F(w_{1,j})+F(w_{2,j})}{F_j}
 \leq (1+\varepsilon)\int t_j\,d\omega_j+
 C_{N,C,\varepsilon}\bigl(L_j^{-N}+F_j^{2/N-1}\bigr).
\end{equation}
Taking $j\to\infty$, then $\varepsilon\downarrow0$, gives
$\limsup_j\sum_i F(w_{i,j})/F_j\leq1$. Now
\[
 1-\frac{2S_j}{F_j}
 =\left(1-\frac{\sum_i F(w_{i,j})}{F_j}\right)
 +\frac{\sum_i\mathcal D_N(w_{i,j})}{F_j}+o(1).
\]
The first term has nonnegative lower limit, and the second is
nonnegative by Onofri's inequality. The sum tends to zero precisely
when both terms tend to zero. In this case
$F(w_{i,j})/F_j=S_j/F_j+o(1)\to1/2$ for each $i$.

Suppose $S_j/F_j\to1/2$.
Compactness of $\mathbb S^N$ gives a joint weak limit after extraction.
Fix any such limit and let $p\in\operatorname{supp}\nu$.
For a fixed sufficiently small $s_0>0$, take a smooth cutoff
$0\leq\chi\leq1$ equal to one on $B_{s_0}(p)$ and supported in
$B_{2s_0}(p)$, with spherical balls also when $p=\infty$.
Weak convergence gives
$\liminf_j\nu_j(B_{s_0}(p))\geq\nu(B_{s_0}(p))>0$.
Choose $0<b<\nu(B_{s_0}(p))$. Then \eqref{eq:global-two-region-onofri},
with $L=L_j$, divided by $F_j$, gives for fixed $\varepsilon>0$
\[
 \frac{S(v_j)}{F_j}
 \leq (1+\varepsilon)\int\chi\,d\omega_j
      +C_{N,\chi,\varepsilon,b}
       \bigl(L_j^{-N}+F_j^{2/N-1}+L_jF_j^{1/N-1}\bigr).
\]
The error tends to zero since $N>2$ and $L_j=\log(2+F_j)$.
Let $j\to\infty$, then $\varepsilon\downarrow0$. We obtain
\[
 \tfrac12\leq\int\chi\,d\omega\leq\omega(B_{2s_0}(p)).
\]
Letting $s_0\downarrow0$ gives $\omega(\{p\})\geq1/2$ for every
$p\in\operatorname{supp}\nu$. Thus $\nu$ has at most two support points.
Since $Z$ is continuous and nowhere zero on $\mathbb S^N$,
$\int Z\,d\nu=\lim_j\int Z\,d\nu_j=0$ excludes a single point.
Each of the two points carries exactly half the energy.

If one point is $0$ or $\infty$, its last $N$ score components vanish.
The other point must then have the same property. Since
$Z_0(0)=N$ and $Z_0(\infty)=-q$, the mass at zero satisfies
$mN=(1-m)q$, giving $m=1/N$.
Otherwise the translation scores at $x=r e$ equal $-A(r)e$.
Their weighted sum vanishes exactly when the directions are opposite
and $m A(r)=(1-m)A(s)$. The scale balance then gives
\[
 \frac{Z_0(r e)}{A(r)}+\frac{Z_0(-s e)}{A(s)}=0,qquad
 \frac{Z_0(r e)}{A(r)}=q^{-1}\bigl(r^{1-q}-(q-1)r\bigr).
\]
Substitution yields the equation for $r,s$.
\end{proof}

Equal splitting of both measures does not imply sharpness.
The balanced double cones in the proof of
Proposition~\ref{prop:global-balanced-improvement} have, for every $k>N$,
\[
 \nu_L,\ \omega_L\ \rightharpoonup \tfrac12(\delta_{a_*e_1}+\delta_{-a_*e_1}),\qquad a_*=(N-1)^{1/q}.
\]
By \eqref{eq:global-cone-energies},
\[
 \lim_{L\to\infty}\frac{S(v_L)}{F(v_L)}
 =\frac{NM}{2|\mathbb S^{N-1}|}\frac{k-N}{k^N}.
\]
The derivative of $(k-N)/k^N$ is
$k^{-N-1}[N^2-(N-1)k]$. Thus the limit is $1/2$ precisely for
$k=Nq$ and is strictly smaller for every other $k>N$.

For every $k>N$ the first energy limit in
Theorem~\ref{thm:balanced-rigidity} holds for fixed disjoint cutoffs
equal to one near the two atoms.
Write $\ell_L=\log(2+F(v_L))P(v_L)^{1/N}$ and
$m_L=\int w_{L,a_L}\,d\mu$. By the cone integrals above,
$m_L=O(1)$ and $\ell_L\asymp L^{1/N}\log L=o(L)$.
For large $L$ the superlevel set $\{v_L>\ell_L\}$ lies where the
corresponding cutoffs equal one. On either cone the active gradient
annulus has radii $de^{-L}$ and $de^{-(\ell_L+m_L)/k}$.
For $w_{i,L}=\chi_i(v_L-\ell_L)_+$ the same radial integral gives
\[
 F(w_{i,L})=\frac{|\mathbb S^{N-1}|k^N}{NM}
 \left(L-\frac{\ell_L+m_L}{k}\right)+O(1).
\]
Thus $\sum_i F(w_{i,L})/F(v_L)\to1$. Since every fixed neighborhood
of either atom whose closure excludes the other has
limiting probability $1/2$, the entropy estimate in the proof of
Theorem~\ref{thm:balanced-rigidity} gives $S(w_{i,L})=S(v_L)+o(F(v_L))$.
Consequently, for $k\ne Nq$,
\[
 \lim_{L\to\infty}\frac{\sum_i\mathcal D_N(w_{i,L})}{F(v_L)}
 =1-\frac{NM}{|\mathbb S^{N-1}|}\frac{k-N}{k^N}>0 .
\]

\begin{proposition}[Realization of the two-point limits]
\label{prop:balanced-realization}
Every pair $(\nu,\omega)$ listed in Theorem~\ref{thm:balanced-rigidity}
is the joint weak limit of a sequence satisfying
\eqref{eq:global-balanced-moments}, $F(v_j)\to\infty$ and
$S(v_j)/F(v_j)\to1/2$.
\end{proposition}
\begin{proof}
First fix $p_1=re$, $p_2=-se$ as in the theorem. Choose a compact interval
$I\subset(0,\infty)$ with $s$ in its interior and
$0<2d<\min\{r,\min I\}$. Write $k=Nq$ and put
\[
 \phi_z(x)=k\min\{L,(\log(d/|x-z|))_+\},\qquad h_z=e^{\phi_z}-1,
\]
with $\phi_z(z)=kL$. For $t\in I\cup\{r\}$ define
\[
 J_L(t)=\int h_{te}\,d\mu,\quad
 H_L(t)=-\int(\nabla U\cdot e)h_{te}\,d\mu,\quad
 T_L(t)=\int Z_0h_{te}\,d\mu .
\]
On $B_d(te)$ we have $\nabla U\cdot e<0$ and $\mu(x)\asymp1$ uniformly
in $t$. Hence $H_L(t)>0$ and, since $k-N=q$,
\[
 J_L(t)\asymp e^{(k-N)L}+\int_{de^{-L}}^d \rho^{N-k-1}\,d\rho
 \asymp e^{qL}\qquad(L\to\infty).
\] Outside any fixed $B_\varepsilon(te)$,
$h_{te}$ is uniformly bounded. By uniform continuity of the scores,
\[
 \frac{H_L(t)}{J_L(t)}\to A(t),\qquad
 \frac{T_L(t)}{H_L(t)}\to g(t):=
 q^{-1}\bigl(t^{1-q}-(q-1)t\bigr)
\]
uniformly. The function $g$ is strictly decreasing and $g(r)+g(s)=0$.
The ratios are continuous in $t$ by dominated convergence for fixed $L$.
Hence for large $L$ there is $s_L\in I$ such that
$T_L(r)/H_L(r)+T_L(s_L)/H_L(s_L)=0$, and $s_L\to s$.

Set $c_L=H_L(r)/H_L(s_L)$, $w_L=\log(1+h_{re}+c_Lh_{-s_Le})$,
and $v_L=w_L-\int w_L\,d\mu$. Since $\int Z\,d\mu=0$, reflection
across $e^\perp$ gives
\[
 \begin{aligned}
 \int (\nabla U\cdot e)e^{w_L}\,d\mu&=-H_L(r)+c_L H_L(s_L)=0,\\
 \int Z_0e^{w_L}\,d\mu&=T_L(r)+c_L T_L(s_L)=0 .
 \end{aligned}
\]
The transverse moments vanish by reflection in the transverse coordinates.
The supports are disjoint and $0<c\leq c_L\leq C$. Thus $w_L$ is
compactly supported and Lipschitz. Integrability of $\log(d/|x|)$ on
$B_d$ gives $\int w_L\,d\mu=O(1)$, while
$\int e^{w_L}\,d\mu=1+J_L(r)+c_LJ_L(s_L)\asymp e^{qL}$.
Hence $S(v_L)=qL+O(1)$. The mass outside any fixed neighborhoods of $re,-se$
tends to zero. The two excess masses have ratio
\[
 \frac{J_L(r)}{c_LJ_L(s_L)}\longrightarrow\frac{A(s)}{A(r)}.
\]
This gives the prescribed limit $\nu$.

On the second ball, with $\phi=\phi_{-s_Le}$,
\[
 \nabla w_L=\frac{c_Le^\phi}{1-c_L+c_Le^\phi}\nabla\phi
            =(1+O(e^{-\phi}))\nabla\phi .
\]
In polar coordinates about its center,
\[
 \int e^{-\phi}|\nabla\phi|^N dx
 =|\mathbb S^{N-1}|k^N\int_{de^{-L}}^d(\rho/d)^k\frac{d\rho}{\rho}
 =O(1).
\]
Thus each ball contributes $|\mathbb S^{N-1}|k^NL+O(1)$ to $P(v_L)$.
On these balls the integral of $1+|\nabla w_L|^{N-1}$ is bounded,
so $\int_{B_d(z)}R_N(\nabla U,\nabla w_L)\,dx
=|\mathbb S^{N-1}|k^N L+O(1)$ for $z=re,-s_Le$. Outside fixed neighborhoods of the two centers
the energy is bounded. Hence $F(v_L)=2qL+O(1)$ and
$\omega_L\rightharpoonup(\delta_{re}+\delta_{-se})/2$.

Finally take $r_j\downarrow0$ and $g(s_j)=-g(r_j)$.
Then $s_j\to\infty$. Taking $r_j$ sufficiently small, the scale balance reads
\[
 m_j=\frac{-Z_0(-s_je)}{Z_0(r_je)-Z_0(-s_je)}
 \longrightarrow\frac{q}{N+q}=\frac1N .
\]
Let $\nu^{(j)},\omega^{(j)}$ be the target measures for $r_j,s_j$
and let $d_0$ metrize weak convergence on the probability measures on
$\mathbb S^N$. For each fixed pair, $P(v_L)=2NMqL+O(1)$ and
$F(v_L)=2qL+O(1)$. Choose $L=L_j$ so that $v_j=v_{L_j}$ satisfies
$F_j=F(v_j)\geq j$ and
\[
 \left|\frac{S(v_j)}{F_j}-\frac12\right|
 +\left|\frac{P(v_j)}{NM F_j}-1\right|
 +d_0(\nu_{v_j},\nu^{(j)})+d_0(\omega_{v_j},\omega^{(j)})<1/j .
\]
Since $(\nu^{(j)},\omega^{(j)})$ converges to the prescribed pair at
$0,\infty$, so does $(\nu_{v_j},\omega_{v_j})$.
\end{proof}

The smooth cutoffs in Theorem~\ref{thm:balanced-rigidity} identify
the atoms. To choose the profiles we return to the spherical truncations
of Proposition~\ref{prop:global-balanced-improvement}. They split both
energies exactly.

\begin{corollary}[Two-bubble gradient approximation]
\label{cor:two-bubble-gradient}
Let $N\geq3$. For a balanced $v$ with $F_0=F(v)\geq1$, put
\[
 E=1+F_0-2S(v)+A_N,\qquad \theta=(E/F_0)^{1/N},
\]
where $A_N$ is the constant in Proposition~\ref{prop:global-balanced-improvement}.
Use the two truncations $w_i$ in the proof of
Proposition~\ref{prop:global-balanced-improvement}. For each $i=1,2$,
choose $h_i=h_{\lambda_i,a_i}$ minimizing the mixed energy
\eqref{eq:intro-moving-distance} for $w_i$. Then
\begin{equation}\label{eq:two-bubble-energy-errors}
 \begin{aligned}
 P(v-h_1-h_2)&\leq C_N(E-1),\\
 \sum_i|F(h_i)-F_0/2|+\left|P(v)-\sum_iP(h_i)\right|&\leq C_NF_0\theta .
 \end{aligned}
\end{equation}
In particular, let $v_j$ be balanced, $F_j=F(v_j)\to\infty$ and
$S(v_j)/F_j\to1/2$. The corresponding profiles satisfy
\[
 \frac{\|\nabla(v_j-h_{1,j}-h_{2,j})\|_{L^N}}
      {\|\nabla v_j\|_{L^N}}\longrightarrow0,\qquad
 \frac{F(h_{i,j})}{F_j}\longrightarrow\frac12,\qquad
 P(v_j)=\sum_iP(h_{i,j})+o(F_j).
\]
\end{corollary}

\begin{proof}
By Jensen's inequality and \eqref{eq:global-balanced-improvement},
\[
 1\leq E\leq1+F_0+A_N,\qquad
 F_0^{-1/N}\leq\theta\leq C_N,\qquad
 E=F_0\theta^N\leq C_NF_0\theta .
\]
Take the slice truncations $v=h+w_1+w_2$ from the proof of
Proposition~\ref{prop:global-balanced-improvement}.
Write $B_s^{\mathbb S}(c)$ for the geodesic ball on $\mathbb S^N$.
For $i=1,2$ there are centers $c_i$ with
\begin{equation}\label{eq:slice-locations}
 \begin{gathered}
 d_{\mathbb S^N}(c_1,c_2)\geq15r_*,\qquad
 \nu_v(B_{r_*}^{\mathbb S}(c_i))\geq b_N,\\
 w_i=0\ \text{off }B_{2r_*}^{\mathbb S}(c_i),\qquad
 |\nabla w_i|\leq|\nabla v|\quad\text{a.e.}
 \end{gathered}
\end{equation}
Here $r_*,b_N>0$ depend only on $N$.
At almost every point at most one of the three gradients is nonzero.
Thus $F$ and $P$ split exactly. The proposition and
\eqref{eq:balanced-slice-upper} give
\[
 \tfrac12F(h)+\sum_i\mathcal D_N(w_i)\leq E-1,\qquad
 S(v)\leq S(w_i)+C_N(1+P(h)^{1/N}).
\]
It follows that $P(h)\leq C_N(E-1)$ and
\[
 F_0/2-C_NE\leq S(v)-C_NE^{1/N}\leq S(w_i)\leq F(w_i).
\]
Since $\sum_i F(w_i)\leq F_0$, $F(w_i)=F_0/2+O_N(E)$ for $i=1,2$.

Lemma~\ref{lem:global-orbit-minimizers} gives the minimizers in the
statement. Put $U_i=U_{\lambda_i,a_i}$, so $h_i=U_i-U$.
Write $e_i=w_i-h_i$ and $B_V(e)=\int A_V\nabla e\cdot\nabla e\,dx$.
By Theorem~\ref{thm:global-unconditional} and \eqref{eq:intro-moving-distance},
\begin{equation}\label{eq:two-bubble-local-errors}
 P(h)+\sum_i\bigl[B_{U_i}(e_i)+P(e_i)\bigr]
 =P(h)+\sum_i r(w_i)\leq C_N(E-1).
\end{equation}
This proves the first bound in \eqref{eq:two-bubble-energy-errors}, since
$v-h_1-h_2=h+e_1+e_2$.
Also $P(h_i)\leq2^{N-1}(P(w_i)+P(e_i))\leq C_NF_0$.
Using $\nabla U=\nabla U_i-\nabla h_i$ and H\"older's inequality, we obtain
\[
 \begin{aligned}
 B(e_i)&\leq C_N\bigl[B_{U_i}(e_i)+P(h_i)^{1-2/N}P(e_i)^{2/N}\bigr]\\
 &\leq C_N F_0(\theta^N+\theta^2)\leq C_N F_0\theta^2 .
 \end{aligned}
\]
Hence $B(h_i)\leq2B(w_i)+2B(e_i)\leq C_NF_0$.
Equation~\eqref{eq:energy-continuity} and H\"older's inequality yield
\[
 \begin{aligned}
 &|F(h_i)-F(w_i)|+|P(h_i)-P(w_i)|\\
 &\qquad\leq C_N\bigl[F_0^{1/2}B(e_i)^{1/2}
             +F_0^{1-1/N}P(e_i)^{1/N}\bigr]\leq C_NF_0\theta .
 \end{aligned}
\]
This proves the second bound in \eqref{eq:two-bubble-energy-errors}.

For the sequence in the statement, $E_j=o(F_j)$ and $\theta_j\to0$.
It remains to bound $P(v_j)/F_j$ from below. On a bounded Euclidean ball $B$,
$\big|R_N(\nabla U,b)-|b|^N\big|\leq C_B(1+|b|^{N-1})$.
By H\"older's inequality and $P(v_j)\leq F_j/\alpha_N$,
\begin{equation}\label{eq:bounded-ball-gradient-mass}
 \left|\frac1{F_j}\int_B|\nabla v_j|^N\,dx-NM\omega_j(B)\right|
 \leq \frac{C_B}{F_j}\bigl(1+P(v_j)^{(N-1)/N}\bigr)\longrightarrow0 .
\end{equation}
Take a subsequence realizing $\liminf_j P(v_j)/F_j$ and then a joint
weak limit as in Theorem~\ref{thm:balanced-rigidity}.
Choose $B$ about a finite atom with the other outside $\overline B$.
Then $\omega_j(B)\to1/2$. Thus $\liminf_jP(v_j)/F_j\geq NM/2$,
and \eqref{eq:two-bubble-energy-errors} gives the relative gradient limit.
\end{proof}

\begin{theorem}[Bubble scales and sharp gradient bounds]
\label{thm:finite-bubble-scales}
Let $v_j$ be balanced, $F_j=F(v_j)\to\infty$ and $S(v_j)/F_j\to1/2$. Then
\[
 \frac{NMq}{2}\leq\liminf_j\frac{P(v_j)}{F_j}
 \leq\limsup_j\frac{P(v_j)}{F_j}\leq NM .
\]
Both bounds are sharp. Fix any subsequence on which $(\nu_j,\omega_j)$
has a joint limit with atoms at $p_1,p_2$. On this subsequence,
label the two profiles constructed in Corollary~\ref{cor:two-bubble-gradient}
by their respective atoms as in the proof below. Put
\[
 D_{i,j}=1+|a_{i,j}|+\lambda_{i,j}^{-1},\qquad
 H_{i,j}=\log D_{i,j},\qquad L_{i,j}=\log(\lambda_{i,j}D_{i,j}).
\]
For this choice,
\[
 \frac{NH_{i,j}+qL_{i,j}}{F_j}\longrightarrow\frac12,\qquad
 \frac{P(v_j)}{NM F_j}
 =1-(N-q)\frac{H_{1,j}+H_{2,j}}{F_j}+o(1).
\]
For each finite $p_i$,
\[
 a_{i,j}\longrightarrow p_i,\qquad
 \frac{\log\lambda_{i,j}}{F_j}\longrightarrow\frac1{2q}.
\]
In particular, $P(v_j)/F_j\to NM$ if both points are finite.
If $p_i=\infty$, then $D_{i,j}\to\infty$.
\end{theorem}

\begin{proof}
We first compute the two energies of a single profile $h=h_{\lambda,a}$.
Write $D=1+|a|+\lambda^{-1}$, $H=\log D$ and $L=\log(\lambda D)$.
Uniformly for $\lambda>0$ and $a\in\mathbb R^N$,
\begin{equation}\label{eq:bubble-uniform-log-energies}
 F(h)=NH+qL+O_N(1),\qquad
 P(h)=NMq(H+L)+O_N(1).
\end{equation}
Indeed, set $A=\nabla U$ and $Y=\nabla U_{\lambda,a}$. We have
\[
 Y(x)=-Nq\frac{x-a}{|x-a|^2}
       \frac{(\lambda|x-a|)^q}{1+(\lambda|x-a|)^q},\qquad
 |A|\leq\frac{C_N}{1+|x|},\qquad
 |Y|\leq\frac{C_N}{\lambda^{-1}+|x-a|}.
\]
The last two denominators sum to at least $D$. Thus
$\min\{|A|,|Y|\}\leq 2C_N/D$ and
\[
 \int_{B_{2D}}\bigl(|A|^{N-1}|Y|+|Y|^{N-1}|A|\bigr)\,dx
 \leq\frac{C_N}{D}\int_{B_{2D}}\bigl(|A|^{N-1}+|Y|^{N-1}\bigr)\,dx
 \leq C_N .
\]
For $\lambda R\geq1$, radial integration gives
\[
 \int_{B_R(a)}|Y|^N\,dx
 =NMq\int_0^{\lambda R}\left(\frac{t^q}{1+t^q}\right)^N\frac{dt}{t}
 =NMq\log(\lambda R)+O_N(1).
\]
The integrand is $O_N(t^{qN-1})$ at zero and
$t^{-1}+O_N(t^{-1-q})$ at infinity. Since
$B_D(a)\subset B_{2D}\subset B_{3D}(a)$ and $\lambda D\geq1$,
the integrals of $|Y|^N$ and $|A|^N$ on $B_{2D}$ equal
$NMqL+O_N(1)$ and $NMqH+O_N(1)$, respectively.

For $r=|x|>2D$, the radial formula and the mean value theorem give
\[
 |Y-A|\leq C_N\bigl(|a|r^{-2}+(1+\lambda^{-q})r^{-1-q}\bigr)
          \leq C_N D r^{-2}.
\]
By Lemma~\ref{lem:energy-comparison},
\[
 \int_{|x|>2D}\bigl(R_N(A,Y-A)+|Y-A|^N\bigr)\,dx
 \leq C_N\int_{2D}^\infty (D^2r^{-3}+D^Nr^{-N-1})\,dr\leq C_N.
\]
On $B_{2D}$ use
\[
 \begin{aligned}
 R_N(A,Y-A)&=|Y|^N+(N-1)|A|^N-N|A|^{N-2}A\cdot Y,\\
 \bigl||Y-A|^N-|Y|^N-|A|^N\bigr|
 &\leq C_N\bigl(|A|^{N-1}|Y|+|Y|^{N-1}|A|\bigr).
 \end{aligned}
\]
As $(N-1)q=N$, these estimates prove \eqref{eq:bubble-uniform-log-energies}.

Take the profiles and centers in the proof of
Corollary~\ref{cor:two-bubble-gradient}. Equations
\eqref{eq:two-bubble-energy-errors} and \eqref{eq:bubble-uniform-log-energies} give
\[
 NH_{i,j}+qL_{i,j}=F_j/2+o(F_j),\qquad
 \frac{P(v_j)}{NM}=\sum_{i=1}^2q(H_{i,j}+L_{i,j})+o(F_j).
\]
Subtracting yields the asserted ratio.

Fix a joint limit on a subsequence. The centers $c_{i,j}$ in
\eqref{eq:slice-locations} satisfy
\[
 \min_{k=1,2} d_{\mathbb S^N}(c_{i,j},p_k)<3r_*/2
 \quad\text{for all sufficiently large }j .
\]
Otherwise, along a further subsequence, $c_{i,j}\to c$ with both
atoms at distance at least $3r_*/2$ from $c$. Then
\[
 b_N\leq\limsup_j\nu_j(B_{r_*}^{\mathbb S}(c_{i,j}))
 \leq\nu(\overline{B_{5r_*/4}^{\mathbb S}(c)})=0 .
\]
Here we used the weak upper bound for a fixed closed ball.
Since the two centers are at least $15r_*$ apart, they select different
atoms. Relabel the profiles and centers accordingly. Then
\[
 d_{\mathbb S^N}(p_1,p_2)\geq12r_*,\qquad
 w_{i,j}=0\quad\text{off } B_{7r_*/2}^{\mathbb S}(p_i).
\]

Suppose $p_i$ is finite. For every sufficiently small Euclidean ball
$B=B_\delta(p_i)$, the other truncation vanishes on $B$ and
$\omega_j(B)\to1/2$. Writing $v_j=h_j+w_{1,j}+w_{2,j}$, we have
\[
 \int_B|\nabla(v_j-h_{i,j})|^N\,dx
 \leq 2^{N-1}\bigl[P(h_j)+P(e_{i,j})\bigr]
 \leq C_N(E_j-1)=o(F_j)
\]
by \eqref{eq:two-bubble-local-errors}.
The reverse triangle inequality and \eqref{eq:bounded-ball-gradient-mass}
give
\begin{equation}\label{eq:finite-bubble-local-mass}
 \frac1{F_j}\int_B|\nabla h_{i,j}|^N\,dx\longrightarrow\frac{NM}{2}.
\end{equation}
With $Y=\nabla U_{\lambda_{i,j},a_{i,j}}$, the bound
$|Y|\leq C_N\lambda_{i,j}$ forces $\lambda_{i,j}\to\infty$.
If $|a_{i,j}-p_i|\geq\varepsilon>0$ along a subsequence, choose
$\delta<\varepsilon/2$. Then $|Y|\leq 2C_N/\varepsilon$ on $B$,
contradicting \eqref{eq:finite-bubble-local-mass}. Thus $a_{i,j}\to p_i$.
Since $H_{i,j}=O(1)$ and $L_{i,j}=\log\lambda_{i,j}+H_{i,j}$,
we obtain $\log\lambda_{i,j}/F_j\to1/(2q)$.

Suppose $p_i=\infty$. For any closed bounded Euclidean ball $K$,
the compact set $K'=\{x\in K:d_{\mathbb S^N}(x,\infty)\leq7r_*/2\}$
contains neither atom. Thus $\omega_j(K')\to0$. By
\eqref{eq:slice-locations} and \eqref{eq:sharp-convexity},
\[
 \int_K|\nabla w_{i,j}|^N\,dx
 \leq\int_{K'}|\nabla v_j|^N\,dx
 \leq (NM/\chi_N)F_j\omega_j(K')=o(F_j).
\]
By \eqref{eq:two-bubble-local-errors} the same holds for $h_{i,j}$.
Set $Y=\nabla U_{\lambda_{i,j},a_{i,j}}$.
If $D_{i,j}$ were bounded on a subsequence, then $a_{i,j}$ would
be bounded and $q\log\lambda_{i,j}=F_j/2+o(F_j)$. Choose a fixed
$K$ containing all the unit balls about these centers. Radial integration gives
\[
 \int_K|Y|^N\,dx\geq NMq\log\lambda_{i,j}+O_N(1)
                 =NM F_j/2+o(F_j),
\]
contrary to $Y=A+\nabla h_{i,j}$ and $\int_K|A|^N\,dx<\infty$.

At least one $H_{i,j}$ is bounded. For the other,
$0\leq H_{i,j}\leq F_j/(2N)+o(F_j)$ since $L_{i,j}\geq0$.
Hence all subsequential limits of $P(v_j)/(NM F_j)$ lie between
$1-(N-q)/(2N)=q/2$ and $1$. Here we used joint weak compactness
to pass to a further subsequence. Two finite atoms give the upper
endpoint, realized by Proposition~\ref{prop:balanced-realization}.

A radial pair attains the lower endpoint in the limit. Let $\ell\to\infty$ and set
\[
 u=h_{e^\ell,0}+h_{e^{-s},0},\qquad Ns=q\ell+\tau,\qquad
 v=u-\int u\,d\mu .
\]
Let $\tau$ vary in $[\log(N-1)-1,\log(N-1)+1]$.
For each $\psi\in C(\mathbb S^N)$, uniformly in $\tau$,
\[
 e^{q\ell}\int\psi e^u\,d\mu
 = e^{-\tau}\psi(0)+\psi(\infty)+o(1).
\]
Indeed, on $|x|\le1$ set $x=e^{-\ell}y$ and on $|x|>1$ set $x=e^s y$.
On the two regions the measure $e^{q\ell+u}d\mu$ becomes, respectively,
\[
 e^{-\tau}\left(\frac{1+|x|^q}{1+e^{-qs}|x|^q}\right)^N d\mu(y),
 \qquad
 \left(\frac{1+|x|^q}{e^{-q\ell}+|x|^q}\right)^N d\mu(y).
\]
Both powers are bounded by $2^N$ and tend to one for every $y\ne0$.
Dominated convergence applies along any choice of $\tau$ in the interval.
The translation moments vanish by symmetry. For $\psi=Z_0$ the scaled
moment is $Ne^{-\tau}-q+o(1)$, with opposite signs at the endpoints.
It is continuous in $\tau$ since $|\partial_s h_{e^{-s},0}|\le N$.
A zero therefore gives a balanced $v$ with $\tau=\log(N-1)+o(1)$.
Taking $\psi=1$ yields $\log\int e^u\,d\mu=-q\ell+O_N(1)$.
After normalization we obtain
$\nu_v\rightharpoonup N^{-1}\delta_0+(1-N^{-1})\delta_\infty$.
By Lemma~\ref{lem:bubble-relative-energy} and \eqref{eq:bubble-uniform-log-energies},
\[
 \int u\,d\mu=-q\ell-Ns+O_N(1),\qquad S(v)=q\ell+O_N(1).
\]

In the variable $t=\log|x|$ put
\[
 f(t)=\frac{e^{qt}}{1+e^{qt}},\qquad b(t)=f(t+\ell)+f(t-s)-2f(t).
\]
Since $\partial_t U=-Nqf$ and $\partial_t v=-Nqb$, radial integration gives
\[
 F(v)=q\int_{\mathbb R}\bigl(|f+b|^N-f^N-Nf^{N-1}b\bigr)\,dt,
 \qquad \frac{P(v)}{NM}=q\int_{\mathbb R}|b|^N\,dt .
\]
Replace $f$ and its translates by $\boldsymbol{1}_{(0,\infty)}$
and its translates. The error is $O_N(1)$ in each integral since
$f-\boldsymbol{1}_{(0,\infty)}\in L^1(\mathbb R)$ and the integrands
are Lipschitz on $[0,1]\times[-2,2]$. The resulting pair $(f,b)$ equals
$(0,1)$ on $(-\ell,0)$ and $(1,-1)$ on $(0,s)$, with $b=0$ elsewhere.
Hence
\[
 F(v)=q\ell+Ns+O_N(1),\qquad
 \frac{P(v)}{NM}=q(\ell+s)+O_N(1).
\]
As $Ns=q\ell+O_N(1)$, we obtain $S(v)/F(v)\to1/2$ and
$P(v)/(NM F(v))\to q/2$.
\end{proof}

\begin{proposition}[Gradient ratios for fixed limiting measures]
\label{prop:fixed-measures}
Let $N\ge3$. For each $\xi\in[q/2,1]$ there is a balanced sequence $v_j$ with
\[
 F_j=F(v_j)\to\infty,\qquad
 F_j-2S(v_j)=O_N(1),\qquad
 \frac{P(v_j)}{NM F_j}\to\xi
\]
and
\begin{equation}\label{eq:fixed-limits}
 \nu_{v_j}\rightharpoonup\frac1N\delta_0+
       \left(1-\frac1N\right)\delta_\infty,\qquad
 \omega_{v_j}\rightharpoonup\tfrac12(\delta_0+\delta_\infty).
\end{equation}
Conversely, let a balanced sequence satisfy \eqref{eq:fixed-limits},
$F_j\to\infty$ and $S(v_j)/F_j\to1/2$. If its gradient ratio tends to
$\xi$, then $\xi\in[q/2,1]$. For the minimizing profile associated
with $\infty$ in Theorem~\ref{thm:finite-bubble-scales},
\[
 \frac{H_{2,j}}{F_j}\to\frac{1-\xi}{N-q},\qquad
 \frac{\log\lambda_{2,j}}{F_j}\to\frac1{2q}-\frac{N(1-\xi)}{N-q}.
\]
\end{proposition}

\begin{proof}
Let $R\to\infty$, $L=L(R)\ge0$ and $e=e_1$. Use two trial profiles with
\[
 \lambda_1=R^{N-1}e^L,\qquad \lambda_2=e^L/R,\qquad
 a_1=ze,\quad a_2=Re .
\]
These scales give both profiles the same leading energy
$N\log R+qL$ by \eqref{eq:bubble-uniform-log-energies}.
Write $\mu_i=\mu_{\lambda_i,a_i}$ and $h_i=\log(\mu_i/\mu)$. Put
\[
 w=\max\{h_1,h_2+\log c\},\qquad v=w-\int w\,d\mu .
\]
The Sobolev chain rule gives $w\in X$ and
\[
 \nabla w=\mathbf1_{\{\mu_1\ge c\mu_2\}}\nabla h_1
          +\mathbf1_{\{\mu_1<c\mu_2\}}\nabla h_2\quad\text{a.e.}
\]
The two gradients agree almost everywhere on the coincidence set. We choose $z,c$ in the rectangle
\[
 |z|\le\delta/2,\qquad (N-1)/2\le c\le 2(N-1).
\]
The following estimates are uniform on this rectangle and in $L\ge0$.

\noindent\textbf{Separation of the densities.}
Since $(N-1)q=N$,
\begin{equation}\label{eq:pair-density-quotient}
 \left(\frac{\mu_1}{\mu_2}\right)^{1/N}
 =\frac{\lambda_1}{\lambda_2}
  \frac{1+\lambda_2^q|x-Re|^q}{1+\lambda_1^q|x-ze|^q}
 =\frac{e^{-qL}+|x/R-e|^q}{\lambda_1^{-q}+|x-ze|^q}.
\end{equation}
On $B_\delta$ the last quotient is at least
$(1-\delta/R)^q/(R^{-N}+(3\delta/2)^q)$.
On $B_K^c$ it is at most $C_N(K^{-q}+R^{-q})$ for $K>2$.
Fix $\delta$ small and $K$ large, depending only on $N$.
For all sufficiently large $R$,
\[
 w=h_1\ \text{on } B_\delta,\qquad
 w=h_2+\log c\ \text{on }B_K^c .
\]
We also require $Z_0(ze)>3N/4$ for $|z|\le\delta/2$.
For each fixed $b>0$ and $R>2b$,
\[
 \begin{aligned}
 \int_{B_\delta^c}\mu_1\,dx
 &\le\int_{|y|>\lambda_1\delta/2}d\mu(y)
 \le C_N R^{-N}e^{-qL},\\
 \int_{B_b}\mu_2\,dx
 &\le\frac{b^N(e^L/R)^N}{(1+(e^L/2)^q)^N}
 \le C_{N,b}R^{-N}e^{-qL}.
 \end{aligned}
\]
Here $N(q-1)=q$. Splitting at $\partial B_\delta$ gives
\[
 \int\min\{\mu_1,c\mu_2\}\,dx=O_N(R^{-N}),\qquad
 \int e^w\,d\mu=1+c+O_N(R^{-N}).
\]
Let $\psi\in C(\mathbb S^N)$. Change variables $y=\lambda_1(x-ze)$.
For $|y|\le b$ the difference $\psi(ze+y/\lambda_1)-\psi(ze)$
tends to zero uniformly. The tail is bounded in integral by
$2\|\psi\|_\infty\mu(B_b^c)$. Thus $\int\psi\mu_1\,dx=\psi(ze)+o(1)$.
The second density escapes every fixed ball. Since
$e^w\mu=\mu_1+c\mu_2-\min\{\mu_1,c\mu_2\}$, we obtain
\begin{equation}\label{eq:two-test-masses}
 \int\psi e^w\,d\mu=\psi(ze)+c\psi(\infty)+o(1).
\end{equation}

\noindent\textbf{Exact moment conditions.}
Put $M_i(z,c)=\int Z_i e^w\,d\mu$. These functions are continuous
for fixed $R,L$, since translations are continuous in $L^1$ and
the maximum is Lipschitz in its two entries. Reflection gives
$M_i=0$ for $i\ge2$. By \eqref{eq:two-test-masses},
\[
 M_0(z,c)=Z_0(ze)-qc+o(1),\qquad
 M_1(z,c)=Z_1(ze)+o(1).
\]
For large $R$, the first expression is positive at $c=(N-1)/2$ and negative at
$c=2(N-1)$. For $c_2>c_1$ set
\[
 g=\frac{\max\{\mu_1,c_2\mu_2\}-\max\{\mu_1,c_1\mu_2\}}{c_2-c_1}.
\]
Then $0\le g\le\mu_2$ everywhere and $g=\mu_2$ on $B_K^c$.
In particular,
\[
 \frac{M_0(z,c_2)-M_0(z,c_1)}{c_2-c_1}
 =\int Z_0\mu_2\,dx+O_N\left(\int_{B_K}\mu_2\,dx\right)
 =-q+o(1)<0 .
\]
Thus $M_0(z,c)=0$ has a unique root $c=c(z)$. Compactness of
the interval and uniqueness give continuity in $z$.
Since
\[
 Z_1(ze)=-Nq\frac{|z|^{q-2}z}{1+|z|^q}\quad (z\ne0),\qquad
 Z_1(-\delta e/2)>0>Z_1(\delta e/2),
\]
$M_1(z,c(z))$ changes sign. Choose any zero.
Then $Z_1(ze)=o(1)$, so $z\to0$ and $c\to N/q=N-1$.
The function $v$ is balanced. Dividing \eqref{eq:two-test-masses}
by $\int e^w\,d\mu$ gives the first limit in \eqref{eq:fixed-limits}.

\noindent\textbf{Energy and entropy.}
Write $T=N\log R+qL$. For the trial profiles let
$D_i=1+|a_i|+\lambda_i^{-1}$, $H_i=\log D_i$ and
$L_i=\log(\lambda_iD_i)$. Then
\[
 \begin{aligned}
 H_1&=O_N(1),& L_1&=(N-1)\log R+L+O_N(1),\\
 H_2&=\log R+O_N(1),& L_2&=L+O_N(1).
 \end{aligned}
\]
By \eqref{eq:bubble-uniform-log-energies},
$F(h_i)=T+O_N(1)$ for both $i$. The function $w-h_2-\log c$
vanishes on $B_K^c$. On $B_K$, \eqref{eq:pair-density-quotient} gives
\[
 0\le w-h_2-\log c
 \le C_N+Nq\bigl(\log(1/|x-ze|)\bigr)_+ .
\]
Since $d\mu\le dx/|B_1|$, translation and polar integration give
\[
 \int\left(\log\frac1{|x-ze|}\right)_+d\mu
 \le\frac1{|B_1|}\int_{B_1}\log\frac1{|y|}\,dy=\frac1N .
\]
Thus
\[
 Nq\int\left(\log\frac1{|x-ze|}\right)_+d\mu\le q,\qquad
 0\le\int(w-h_2-\log c)\,d\mu\le C_N+q .
\]
Using $-\int h_2\,d\mu=F(h_2)$, we obtain
\[
 S(v)=\log(1+c+O_N(R^{-N}))-\log c+F(h_2)+O_N(1)=T+O_N(1).
\]

On $B_\delta^c$ the first profile has bounded gradient on fixed
annuli. For $|x|>2D_1$, the tail estimate in the proof of
\eqref{eq:bubble-uniform-log-energies} gives
$|\nabla h_1|\le C_N|x|^{-2}$. On $B_K$,
$|\nabla U_{\lambda_2,a_2}|\le C_N/(R-K)$.
Thus, writing $G_i=R_N(\nabla U,\nabla h_i)+|\nabla h_i|^N$,
\[
 \int_{B_\delta^c}G_1\,dx+\int_{B_K}G_2\,dx\le C_N .
\]
These integrals bound the energy lost by taking the maximum.
By \eqref{eq:bubble-uniform-log-energies},
\[
 \begin{aligned}
 F(v)&=F(h_1)+F(h_2)+O_N(1)=2T+O_N(1),\\
 \frac{P(v)}{NM}&=q\sum_i(H_i+L_i)+O_N(1)
               =T+q(\log R+L)+O_N(1).
 \end{aligned}
\]
In particular $F(v)-2S(v)=O_N(1)$. Theorem~\ref{thm:balanced-rigidity}
fixes the energy measure for every joint limit. By compactness,
the second limit in \eqref{eq:fixed-limits} holds along the full sequence.

Since $T-q(\log R+L)=(N-q)\log R$, for
$L/\log R\to\tau\in[0,\infty]$ we obtain
\[
 \frac{P(v)}{NM F(v)}
 =1-\frac{(N-q)\log R}{2T}+O_N(T^{-1})
 \longrightarrow 1-\frac{N-q}{2(N+q\tau)} .
\]
For finite $\tau$ take $L=\tau\log R$. For $\tau=\infty$ take
$L=(\log R)^2$. The displayed function increases continuously
from $q/2$ to $1$.

Finally return to the minimizing profiles of
Corollary~\ref{cor:two-bubble-gradient}. We need no identification
with the trial profiles. Label $\infty$ by $2$.
Theorem~\ref{thm:finite-bubble-scales} gives the converse and
$H_{1,j}=O(1)$. Therefore
\[
 (N-q)H_{2,j}/F_j\to 1-\xi,\qquad
 q\log\lambda_{2,j}=F_j/2-(N+q)H_{2,j}+o(F_j).
\]
Use $N+q=Nq$ to obtain the two limits.
\end{proof}

The limiting values of $(\log\lambda_{2,j})/F_j$ at $\xi=q/2$ and
$\xi=1$ are $-1/(2N)$ and $1/(2q)$, respectively. Interleaving the
two sequences preserves \eqref{eq:fixed-limits} and gives a ratio
with lower limit $q/2$ and upper limit $1$.

\begin{theorem}[Quantitative bounds for the scales and the gradient ratio]
\label{thm:quantitative-scales}
Let $N\ge3$ and let $v\in X$ be balanced with $F_0=F(v)\ge1$. Put
\[
 E=1+F_0-2S(v)+A_N,\qquad \theta=(E/F_0)^{1/N}.
\]
Take the same mixed-energy minimizers $h_i=U_{\lambda_i,a_i}-U$
as in \eqref{eq:two-bubble-local-errors}. Set
\[
 D_i=1+|a_i|+\lambda_i^{-1},\quad H_i=\log D_i,\quad
 L_i=\log(\lambda_i D_i),\quad H=H_1+H_2.
\]
Choose the labeling so that the first truncation center $c_1$
in \eqref{eq:slice-locations} satisfies $d_{\mathbb S^N}(c_1,\infty)\ge7r_*$. Then
\[
 \begin{gathered}
 P(v-h_1-h_2)\le C_N(E-1),\qquad
 |NH_i+qL_i-F_0/2|\le C_N F_0\theta\quad(i=1,2),\\
 H_1\le C_N E,\qquad
 \left|\frac{\log\lambda_1}{F_0}-\frac1{2q}\right|
 \le C_N\left(\frac E{F_0}\right)^{1/2}.
 \end{gathered}
\]
The gradient ratio satisfies
\begin{equation}\label{eq:quantitative-gradient-ratio}
 \begin{gathered}
 \left|\frac{P(v)}{NM F_0}-1+(N-q)\frac H{F_0}\right|
 \le C_N\theta^2,\\
 \frac q2-C_N\theta\le\frac{P(v)}{NM F_0}\le 1+C_N\frac E{F_0}.
 \end{gathered}
\end{equation}
Let $v_j$ be balanced with $F_j=F(v_j)\to\infty$ and
$S(v_j)/F_j\to1/2$. On any subsequence with a joint limit,
label the profiles by their atoms as in
Theorem~\ref{thm:finite-bubble-scales}. At every finite atom $p_i$,
$a_{i,j}\to p_i$ and, for all sufficiently large $j$,
\[
 \left|\frac{\log\lambda_{i,j}}{F_j}-\frac1{2q}\right|
 \le C_N\left(\frac{E_j}{F_j}\right)^{1/2},\qquad
 E_j=1+F_j-2S(v_j)+A_N .
\]
The constant depends only on $N$. The starting index may depend
on the subsequence and the finite atom.
\end{theorem}

\begin{proof}
Use $v=h+w_1+w_2$, $U_i=U_{\lambda_i,a_i}$ and $e_i=w_i-h_i$
from Corollary~\ref{cor:two-bubble-gradient}. We have
\[
 \begin{aligned}
 &1\le E\le C_N F_0,\qquad F(w_i)=F_0/2+O_N(E),\\
 &F(h)+P(h)+\sum_i\bigl[B_{U_i}(e_i)+P(e_i)\bigr]\le C_N(E-1).
 \end{aligned}
\]
Equations \eqref{eq:two-bubble-energy-errors} and
\eqref{eq:bubble-uniform-log-energies} give the gradient error
$P(v-h_1-h_2)$ and
\[
 NH_i+qL_i=F_0/2+O_N(F_0\theta),\qquad
 0\le H_i,L_i\le C_N F_0 .
\]
Here $F_0\theta\ge1$ and $\theta\le C_N$.

\noindent\textbf{The first truncation.}
The centers in \eqref{eq:slice-locations} are at least $15r_*$
apart, so the prescribed labeling is possible.
Then $w_1=0$ outside a Euclidean ball $B_R$ with $R\ge1$ depending
only on $N$. Put $A=\nabla U$ and $Y_i=\nabla U_i$.
If $D_1>4R$, then on $\mathcal A=\{R<|x|<D_1/4\}$,
\[
 \lambda_1^{-1}+|x-a_1|\ge D_1-1-|x|\ge D_1/2,\qquad
 |Y_1|\le C_N/D_1,\qquad \nabla e_1=A-Y_1 .
\]
Hence $\int_{\mathcal A}|Y_1|^N\,dx\le C_N$.
Radial integration gives
\[
 P(e_1)\ge 2^{1-N}\int_{\mathcal A}|A|^N\,dx-C_N
 \ge 2^{1-N}NMq H_1-C_N .
\]
Thus $H_1\le C_N E$. This also holds for $D_1\le4R$.

\noindent\textbf{The logarithmic scales.}
For a fixed $i$ write $D=D_i$, $Y=Y_i$, $b=\nabla e_i$
and $J(X)=|X|^{N-2}X$. Subtraction gives the exact identity
\[
 NM\bigl[F(w_i)-F(h_i)\bigr]
 =\int R_N(Y,b)\,dx+N\int (J(Y)-J(A))\cdot b\,dx .
\]
By Lemma~\ref{lem:energy-comparison} the first integral is
at most $C_N[B_{U_i}(e_i)+P(e_i)]\le C_NE$.
On $B_{2D}$ use the two radial integrals in the proof of
\eqref{eq:bubble-uniform-log-energies}. We obtain
\[
 \begin{aligned}
 \int_{B_{2D}}|Y|^{N-1}|b|\,dx
 &\le\left(\int_{B_{2D}}|Y|^N\,dx\right)^{1/2} B_{U_i}(e_i)^{1/2}
 \le C_N\sqrt{(1+L_i)E},\\
 \int_{B_{2D}}|A|^{N-1}|b|\,dx
 &\le C_N(1+H_i)^{1-1/N} E^{1/N}.
 \end{aligned}
\]
For $|x|>2D$, $|Y-A|\le C_ND|x|^{-2}$ and
$|Y|+|A|\le C_N|x|^{-1}$. Thus
\[
 |J(Y)-J(A)|\le C_ND|x|^{-N},\qquad
 D^q\int_{2D}^\infty r^{N-1-Nq}\,dr\le C_N .
\]
The exterior term is $O_N(E^{1/N})$ by H\"older's inequality.
Using $q\log\lambda_i=NH_i+qL_i-(N+q)H_i$ we conclude that
\[
 |q\log\lambda_i-F_0/2|
 \le C_N\bigl[E+\sqrt{F_0 E}+1+H_i\bigr].
\]
Here we used Young's inequality for $(1+H_i)^{1-1/N}E^{1/N}$.
For $i=1$ the bound $H_1\le C_NE$ proves the scale estimate.
For a finite limiting atom Theorem~\ref{thm:finite-bubble-scales}
gives $a_{i,j}\to p_i$ and $\lambda_{i,j}\to\infty$.
Thus $1+H_{i,j}\le\sqrt{F_j}$ eventually. Since $E_j\ge1$,
the same estimate holds there.

\noindent\textbf{The gradient ratio.}
Keep $i$ fixed. Put $V=Y+b$, $c=\nabla w_i=V-A$ and $a=|A|$.
Expanding $R_N(-A,V)$ gives
\[
 R_N(A,c)-|c|^N=(N-2)a^N+|V|^N-R_N(-A,V).
\]
If $|V|\le a$, Lemma~\ref{lem:energy-comparison} bounds
$|V|^N+R_N(-A,V)$ by $C_Na^{N-2}|V|^2$.
If $|V|>a$, apply the mean value theorem to
$|V-A|^N-|V|^N$ and use $a^{N-1}|V|\le a|V|^{N-1}$. Hence
\[
 \bigl||V|^N-R_N(-A,V)\bigr|
 \le C_N\bigl(a^{N-2}|V|^2+a|V|^{N-1}\bigr).
\]
On $B_{2D}$ use
\[
 a^{N-2}|Y|^2\le a^{N-1}|Y|+a|Y|^{N-1},\qquad
 a|b|^{N-1}\le a^{N-2}|b|^2+|b|^N .
\]
The first right-hand side has integral at most $C_N$ by the
cross-term estimate in the proof of \eqref{eq:bubble-uniform-log-energies}.
For the second inequality split into $|b|\le a$ and $|b|>a$.
H\"older's inequality yields
\[
 \int_{B_{2D}}a^{N-2}|b|^2\,dx
 \le\left(\int_{B_{2D}}a^N\,dx\right)^{1-2/N}P(e_i)^{2/N}
 \le C_N(1+H_i)^{1-2/N}E^{2/N}.
\]
As $\int_{B_{2D}}a^N\,dx=NMqH_i+O_N(1)$, we get
\[
 \int_{B_{2D}}\bigl[R_N(A,c)-|c|^N\bigr]\,dx
 =(N-2)NMqH_i+O_N\bigl(E+(1+H_i)^{1-2/N}E^{2/N}\bigr).
\]

On $B_{2D}^c$ estimate the original integrands. Write $d=Y-A$,
so $c=d+b$. The tail bound for $d$ gives
\[
 \int_{B_{2D}^c}\bigl(|d|^N+a^{N-2}|d|^2\bigr)\,dx\le C_N .
\]
Since $a\le|Y|+|d|$,
\[
 \int_{B_{2D}^c}a^{N-2}|b|^2\,dx
 \le C_N\bigl[B_{U_i}(e_i)+P(e_i)^{2/N}\bigr]\le C_NE .
\]
Thus $\int_{B_{2D}^c}(R_N(A,c)+|c|^N)\,dx\le C_NE$.
Sum over $i$, use the exact splitting of $F$ and $P$ and recall
$F(h)+P(h)\le C_NE$. Since $(N-2)q=N-q$,
\[
 \left|F_0-\frac{P(v)}{NM}-(N-q)H\right|
 \le C_N\bigl[E+(1+H)^{1-2/N}E^{2/N}\bigr].
\]
Since $H\le C_N F_0$ and $\theta\le C_N$, the right side is bounded by
$C_N F_0(\theta^N+\theta^2)\le C_N' F_0\theta^2$.
Young's inequality with exponents $N/(N-2)$ and $N/2$ also bounds
it by $(N-q)H/2+C_NE$.
This proves the upper bound in \eqref{eq:quantitative-gradient-ratio}.
For the lower bound use $H_1\le C_NE$ and
$NH_2\le F_0/2+C_NF_0\theta$ since $L_2\ge0$.
Now $1-(N-q)/(2N)=q/2$ and $\theta^2+\theta^N\le C_N\theta$.
\end{proof}

Theorem~\ref{thm:balanced-rigidity} and Proposition~\ref{prop:balanced-realization}
prove the measure assertions in Theorem~\ref{thm:intro-balanced}.
Corollary~\ref{cor:two-bubble-gradient} and
Theorem~\ref{thm:finite-bubble-scales} give the profiles and their
scales. Proposition~\ref{prop:fixed-measures} proves the last assertion.

\section{Reverse entropy and the gradient quotient at infinity}
\label{sec:escape}

\begin{theorem}[Sharp logarithmic growth]\label{thm:sharp-log}
For $N\geq3$ there is a constant $C_N>0$ such that
\[
 S_*(u)\leq\log\bigl(1+C_N\mathcal D_N(u)\bigr)\qquad(u\in X).
\]
There are radial $v_L\in X$ with $\mathcal D_N(v_L)\to\infty$ and
$S_*(v_L)=\log\mathcal D_N(v_L)+O_N(1)$ as $L\to\infty$.
\end{theorem}

\begin{proof}
Take a balanced representative $v$ as in
Lemma~\ref{lem:global-balanced-representative}. Write
$D=\mathcal D_N(u)=\mathcal D_N(v)$ and $\rho=\rho_v$. Then
\[
 f=\log\rho=U+v-\log\int e^{U+v}\,dx\in W^{1,N}_{\rm loc}(\mathbb R^N).
\]
By invariance of the orbit infimum and
\eqref{eq:global-balanced-improvement},
\[
 S_*(v)=S_*(u),\qquad F(v)=2D+2S(v)-F(v)\leq2D+A_N .
\]
Let $H$ be the centered Hardy--Littlewood maximal function of
$|\nabla f|=|\nabla U+\nabla v|$. For $R\geq1$,
\begin{equation}\label{eq:entropy-maximal}
 \int_{B_R}H^N\,dx\leq C_N\bigl(P(v)+\log(2+R)\bigr).
\end{equation}
Indeed, apply the strong $L^N$ maximal inequality to $|\nabla v|$.
For $r\leq|x|/2$, $|\nabla U|\leq C_N/(1+|x|)$ throughout $B_r(x)$.
For $r>|x|/2$ use $B_r(x)\subset B_{3r}(0)$ to get
\[
 \frac1{|B_r|}\int_{B_r(x)}|\nabla U|\,dy
 \leq\frac{C_N}{r^N}\int_0^{3r}\frac{t^{N-1}}{1+t}\,dt
 \leq\frac{C_N}{1+r}\leq\frac{C_N'}{1+|x|}.
\]
Taking the supremum and integrating the $N$th power on $B_R$ gives
\eqref{eq:entropy-maximal}. In particular $H<\infty$ almost everywhere.
If $H(a)=0$, then $\nabla f=0$ almost everywhere on every ball about $a$.
This contradicts $\int e^f\,dx=1$.

Fix a Lebesgue point $a$ of $f$ with $H(a)<\infty$.
Write $f_r$ for the mean of $f$ on $B_r(a)$.
The Poincar\'e inequality gives
\[
 \frac1{|B_r|}\int_{B_r(a)}|f-f_r|\,dx\leq C_N r H(a),
 \qquad |f_r-f_{r/2}|\leq C_N r H(a).
\]
Since $f_{2^{-j}r}\to f(a)$, summing over $j\ge0$ gives
\[
 \int_{B_r(a)}|f-f(a)|\,dx\le C_N r^{N+1}H(a).
\]
For $\tau>0$ let $m_{\tau,a}(x)=\mu_{1/\tau,a}(x)=\tau^{-N}\mu((x-a)/\tau)$.
Since $Nq=N+q$, on $2^j\tau\leq |x-a|<2^{j+1}\tau$, $j\geq0$,
this density is at most $C_N\tau^{-N}2^{-j(N+q)}$.
On $B_\tau(a)$ it is at most $C_N\tau^{-N}$. Thus
\[
 \int |f-f(a)|m_{\tau,a}\,dx
 \leq C_N\tau H(a)\left(1+\sum_{j\geq0}2^{j(1-q)}\right)
 \leq C_N'\tau H(a).
\]
Put $c_0=\int\mu\log\mu\,dx$, which is finite by the decay of $\mu$.
By \eqref{eq:global-reverse-entropy},
\[
 S_*(v)\leq c_0-N\log\tau-\int f m_{\tau,a}\,dx
 \leq c_0-N\log\tau-f(a)+C_N\tau H(a).
\]
Taking $\tau=1/H(a)$, we obtain
\[
 \rho(a)\leq C_N e^{-S_*(v)}H(a)^N\qquad\text{for a.e. }a .
\]

Since $\int v\,d\mu=0$, Jensen's inequality gives $\int e^v\,d\mu\geq1$.
By \eqref{eq:prelim-onofri} and \eqref{eq:prelim-energy-comparison},
$\int e^{2v}\,d\mu\leq e^{F(2v)}\leq e^{C_N F(v)}$.
Cauchy--Schwarz and $\mu(\mathbb R^N\setminus B_R)\leq C_NR^{-q}$ give
\[
 \int_{|x|>R}\rho\,dx\leq C_N R^{-q/2}e^{C_NF(v)}.
\]
Fix $K_N$ large and put $R=e^{K_N(1+F(v))}$.
Then $\int_{B_R}\rho\,dx\geq1/2$. Using \eqref{eq:entropy-maximal},
$P(v)\le F(v)/\alpha_N$ and $F(v)\le2D+A_N$ gives
\[
 \tfrac12e^{S_*(u)}\leq C_N\int_{B_R}H^N dx
 \leq C_N'\bigl(P(v)+\log(2+R)\bigr)\leq C_N''(1+D).
\]
For $D\geq1$ this gives $e^{S_*(u)}-1\leq C_N D$.
For $0\leq D\leq1$ the same conclusion follows from
Corollary~\ref{cor:global-reverse-entropy} and $e^{C_N D}-1\leq(e^{C_N}-1)D$.

For sharpness, let $L>1$, $r=|x|$ and $s=\min\{\max\{1,r\},e^L\}$.
Set
\[
 v_L(r)=U(1)-U(s)-N\log s,\qquad g_L=U+v_L .
\]
The function $v_L$ is bounded for fixed $L$ and has gradient supported
in the closed annulus $1\leq r\leq e^L$. Thus $v_L\in X$.
On the annulus $g_L=U(1)-N\log r$.
For $r>e^L$ one has $e^{g_L}\leq C_N e^{qL}r^{-N-q}$.
Consequently,
\[
 g_L\leq C_N-N\log r,\qquad
 J_L:=\int e^{g_L}\,dx=|\mathbb S^{N-1}|e^{U(1)}L+O_N(1).
\]
Since $|v_L(r)|\leq C_N\log(1+r)$, it follows that
$S(v_L)=\log L+O_N(1)$. On $1<r<e^L$ put
$t=-rU'(r)=Nq r^q/(1+r^q)$. Then $rv_L'=t-N$ and
\[
 r^N R_N(\nabla U,\nabla v_L)
 =N^N+(N-1)t^{N-1}(t-Nq)=N^N+O_N(r^{-q}).
\]
Integration in the radial variable gives
\[
 F(v_L)=\frac{|\mathbb S^{N-1}|N^N}{NM}L+O_N(1)
       =q^{1-N}L+O_N(1).
\]
Thus $\mathcal D_N(v_L)=q^{1-N}L-\log L+O_N(1)$.

The bound on $g_L$ gives, uniformly in $\tau$ and $a$,
\[
 \int g_L m_{\tau,a}\,dx
 \leq C_N-N\log\tau-N\int\log|y+a/\tau|\,d\mu(y)
 \leq C_N'-N\log\tau .
\]
Indeed, for every $b\in\mathbb R^N$,
\[
 \int_{|y+b|<1}-\log|y+b|\,d\mu(y)
 \le \frac1{|B_1|}\int_{B_1}-\log|y|\,dy=\frac1N.
\]
As $\rho_{v_L}=e^{g_L}/J_L$, we obtain
\[
 \operatorname{KL}(m_{\tau,a}\|\rho_{v_L})
 =c_0-N\log\tau-\int g_L m_{\tau,a}\,dx+\log J_L
 \geq\log L-C_N.
\]
Taking the infimum over $(\tau,a)$ gives
\[
 \log L-C_N\leq S_*(v_L)\leq S(v_L)=\log L+O_N(1).
\]
Since $\log\mathcal D_N(v_L)=\log L+O_N(1)$, the coefficient of the
logarithm is sharp.
\end{proof}

\begin{theorem}[The quotient at large gradient distance]\label{thm:escape}
For the constant $C_N$ in Theorem~\ref{thm:sharp-log} and every $L>0$,
\[
 c_*-\frac{\log(1+C_Nc_* L^N)}{L^N}
 \leq\inf_{d_N(u)\geq L}Q(u)<c_* .
\]
In particular the infimum tends to $c_*$ as $L\to\infty$.
If $Q(u_j)\to C_{\mathrm{glob}}^\nabla$, then
\[
 0<\liminf_j d_N(u_j)\leq\limsup_j d_N(u_j)<\infty,
 \qquad \liminf_j S_*(u_j)>0 .
\]
Any balanced representatives $v_j$ are bounded in $X$. After extraction,
for some balanced $v\in X\setminus\mathcal M$,
\[
 v_j\rightharpoonup v\ \text{in }X,\qquad
 v_j\to v\ \text{in }L^2(\mu),\qquad
 \rho_{v_j}\to\rho_v\ \text{in }L^1(dx).
\]
\end{theorem}

\begin{proof}
Let $d=d_N(u)\geq L$. From \eqref{eq:sharp-convexity},
\[
 c_*d^N\leq\inf_T F(G_Tu)=\mathcal D_N(u)+S_*(u).
\]
If $Q(u)<c_*$, Theorem~\ref{thm:sharp-log} gives
\[
 (c_*-Q(u))d^N\leq S_*(u)
 \leq\log(1+C_N Q(u)d^N)\leq\log(1+C_Nc_*d^N).
\]
The function $t\mapsto\log(1+at)/t$ decreases for $a,t>0$
since $\log(1+x)>x/(1+x)$ for $x>0$. Taking $t=d^N\ge L^N$
gives the lower bound. It is immediate for $Q(u)\geq c_*$.

For the strict upper bound first choose $b>1$ with
$p_b=|\mathbb S^{N-1}|(Nq/\sigma_N)^N\log b>L^N$.
With $b$ fixed, Theorem~\ref{thm:strict-gradient} and its proof give
\[
 d_N(u_R)^N\to p_b,\qquad
 Q(u_R)=c_*-\frac{s_b}{p_b}R^{-q}+o_{N,b}(R^{-q}),\qquad s_b>0 .
\]
Hence $d_N(u_R)\ge L$ and $Q(u_R)<c_*$ for all sufficiently large $R$.

Since $C_{\mathrm{glob}}^\nabla<c_*$ by Theorem~\ref{thm:strict-gradient},
a minimizing sequence has bounded $d_N$. If $d_N(u_j)\to0$ on a
subsequence, then $r(u_j)\leq c_N^{-1}\mathcal D_N(u_j)\to0$ by
Theorem~\ref{thm:global-unconditional}. Theorem~\ref{thm:sharp-local-gradient}
would give $\liminf Q(u_j)\geq c_*$ there.
This proves both distance bounds. Moreover,
\[
 \liminf_j S_*(u_j)
 \geq(c_*-C_{\mathrm{glob}}^\nabla)\liminf_j d_N(u_j)^N>0 .
\]

Now $F(v_j)\leq2\mathcal D_N(u_j)+A_N$ is bounded.
By \eqref{eq:prelim-energy-comparison}, \eqref{eq:spectrum-poincare}
and the zero mean, the $v_j$ are bounded in $X$.
By reflexivity in Proposition~\ref{prop:spectrum-space-compatibility}
and compactness in Theorem~\ref{thm:spectrum-complete}, a subsequence satisfies
\[
 v_j\rightharpoonup v\text{ in }X,\qquad
 v_j\to v\text{ in }L^2(\mu)\text{ and a.e.}
\]
By Lemma~\ref{lem:prelim-exponential-continuity},
$\sup_j\int e^{2v_j}\,d\mu<\infty$. Thus $e^{v_j}\to e^v$ in $L^1(\mu)$
by Vitali's theorem, and $\rho_{v_j}\to\rho_v$ in $L^1(dx)$.
The boundedness of $Z$ passes the moment equations to $v$.
If $v\in\mathcal M$, then $\rho_v=\mu_T$ for some fixed $T$.
As $\mu_T/\mu$ is bounded,
\[
 0\leq S_*(u_j)\leq\operatorname{KL}(\mu_T\|\rho_{v_j})
 =\int(v-v_j)\,d\mu_T+\log\frac{\int e^{v_j}\,d\mu}{\int e^v\,d\mu}
 \longrightarrow0 ,
\]
a contradiction.
\end{proof}

Together with the local limits in Section~\ref{sec:global},
Theorem~\ref{thm:escape} proves Theorem~\ref{thm:intro-sharp-constant}.

\begin{proposition}[Failure of weak lower semicontinuity]
\label{prop:oscillations}
For $N\geq3$ and every $c>0$, the functional $\mathcal D_N-cd_N^N$ fails to be
weakly sequentially lower semicontinuous on $X$. The same holds for
$Q$ on $X\setminus\mathcal M$.
\end{proposition}

\begin{proof}
Choose an open ball $B$ with $0\not\in\overline B$ and
$u\in C_c^\infty(\mathbb R^N\setminus\{0\})$ equal to $-U$ on $B$.
Since $\nabla(U+u)=0$ on $B$, we have $u\not\in\mathcal M$.
For $0\ne\phi\in C_c^\infty(B)$ and fixed $0<\varepsilon\leq1$, set
\[
 z_j=\frac{\varepsilon}{j}\phi(x)\operatorname{sin}(jx_1),\qquad u_j=u+z_j .
\]
On the nonempty open set $B\setminus\operatorname{supp}\phi$ we have
$\nabla(U+u_j)=0$. Since $\nabla U_{\lambda,a}$ vanishes only at $a$,
$u_j\not\in\mathcal M$ for every $j$. Also $z_j\to0$ uniformly and
\[
 \nabla z_j=\varepsilon\phi\operatorname{cos}(jx_1)e_1+O(\varepsilon/j)
 \quad\text{on }B .
\]
The Riemann--Lebesgue lemma gives weak convergence of $\nabla z_j$
to zero in $L^N$ and of $A_U^{1/2}\nabla z_j$ to zero in $L^2$.
Indeed, $A_U$ is bounded on $B$ and the gradients vanish off $B$.
Hence $z_j\rightharpoonup0$ in $\mathcal H$. The graph embedding of
Proposition~\ref{prop:spectrum-space-compatibility} gives
$z_j\rightharpoonup0$ in $X$.
Uniform convergence gives $S(u_j)\to S(u)$. On $B$ we have
\[
 NM(F(u_j)-F(u))
 =\int_B\bigl(|\nabla z_j|^N-N|\nabla U|^{N-2}\nabla U\cdot\nabla z_j\bigr)\,dx.
\]
The last term tends to zero. Hence
$\limsup_j\mathcal D_N(u_j)\leq\mathcal D_N(u)+C\varepsilon^N$.

By Lemma~\ref{lem:bubble-orbit-sobolev}, all closest parameters for
$u_j$ lie in one compact set $K$ independent of $j,\varepsilon$.
Indeed $\|\nabla h_T\|_N\leq2\|\nabla u_j\|_N$ at a minimum.
On $B$, $\nabla(u-h_T)=-\nabla U_T$. Lemma~\ref{lem:energy-comparison}
gives, for $T\in K$,
\[
 \begin{aligned}
 P(u_j-h_T)-P(u-h_T)
 &\geq -N\int_B|\nabla U_T|^{N-2}\nabla U_T\cdot\nabla z_j\,dx\\
 &\quad + c_N\int_B|\nabla U_T|^{N-2}|\nabla z_j|^2\,dx .
 \end{aligned}
\]
The first integral tends uniformly to zero. The second differs from
$\tfrac12\varepsilon^2\int_B|\nabla U_T|^{N-2}\phi^2\,dx$ by $o_j(1)$
uniformly on $K$. Indeed the coefficients of $\operatorname{cos}(jx_1)$ and
$\operatorname{cos}(2jx_1)$ range over compact subsets of $L^1(B)$ by continuity
in $T$. A finite net gives uniform Riemann--Lebesgue convergence.
Since $\nabla U_T$ vanishes at just one point,
\[
 \min_{T\in K}\int_B|\nabla U_T|^{N-2}\phi^2\,dx>0 .
\]
Taking a closest parameter for each $u_j$ yields
\[
 \liminf_j d_N(u_j)^N\geq d_N(u)^N+c_1\varepsilon^2
\]
with $c_1>0$ independent of $\varepsilon$.
For $C\varepsilon^{N-2}<cc_1$ we obtain
\[
 \limsup_j\bigl(\mathcal D_N(u_j)-cd_N(u_j)^N\bigr)
 \leq\mathcal D_N(u)-cd_N(u)^N-\varepsilon^2(cc_1-C\varepsilon^{N-2}).
\]
Choose $c=Q(u)>0$ and then $\varepsilon$ as above.
As $0<d_N(u_j)\leq\|\nabla u_j\|_N\leq C'$, we obtain
\[
 \limsup_j Q(u_j)\le Q(u)
 -\frac{\varepsilon^2}{(C')^N}(cc_1-C\varepsilon^{N-2})<Q(u).
\]
\end{proof}

\appendix

\section{Uniform tests along dilations}
\label{sec:dilation-tests}

For $\lambda>0$ put $w_\lambda=U_{\lambda,0}-U$ and recall
$B_V(f)=\int A_V\nabla f\cdot\nabla f\,dx$ for $V=U,U_{\lambda,0}$.

\begin{proposition}\label{prop:dilation-profile-test}
Let $N\geq3$ and $L=\log\lambda\geq1$. For each $T>0$, uniformly for $|t|\leq T$,
\begin{align*}
 F(tw_\lambda)&=q|t|^NL+O_{N,T}(1),\\
 S(tw_\lambda)&=qL\max\{Nt-N+1,0\}
                         +O_{N,T}(\log(2+L)),\\
 \mathcal D_N(tw_\lambda)
 &=qL\bigl(|t|^N-\max\{Nt-N+1,0\}\bigr)
                         +O_{N,T}(\log(2+L)).
\end{align*}
Moreover, as $L\to\infty$,
\[
 P(w_\lambda)=NMqL+O_N(1),\qquad
 B_U(w_\lambda)\longrightarrow\frac{NM}{N-2},\qquad
 B_{U_{\lambda,0}}(w_\lambda)=N^2ML+O_N(1).
\]
\end{proposition}

\begin{proof}
Put $h(s)=e^{qs}/(1+e^{qs})$ and
$d_L(s)=h(s+L)-h(s)$. With $r=e^s$,
\[
 rU'(r)=-Nqh(s),\qquad rw_\lambda'(r)=-Nqd_L(s).
\]
Hence
\[
 F(tw_\lambda)=q\int_{\mathbb R}
 \bigl(|h+td_L|^N-h^N-Nth^{N-1}d_L\bigr)\,ds.
\]
Let $H=\boldsymbol1_{(0,\infty)}$ and $D_L=H(\cdot+L)-H$.
Then
\[
 D_L=\boldsymbol1_{(-L,0)}\quad\text{a.e.},\qquad
 \|d_L-D_L\|_1\leq2\|h-H\|_1<\infty .
\]
The integrand is Lipschitz in $(h,d_L)\in[0,1]^2$, uniformly for
$|t|\leq T$. Replacing $(h,d_L)$ by $(H,D_L)$ therefore costs
$O_{N,T}(1)$ and gives $q|t|^NL$. Similarly,
\[
 P(w_\lambda)=|\mathbb S^{N-1}|(Nq)^N\int_{\mathbb R}d_L^N\,ds
              =NMq\bigl(L+O_N(1)\bigr).
\]

Set $a=e^{-qL}$ and
\[
 \xi_L=w_\lambda+qL
 =N\log\frac{1+|x|^q}{|x|^q+a},\qquad k=Nt-N+1.
\]
Since $0\leq\xi_L\leq N\log(1+|x|^{-q})\in L^1(\mu)$,
its mean is bounded independently of $L$. The substitution $z=r^q$
gives
\[
 I_L(t):=\int e^{t\xi_L}\,d\mu
 =(N-1)\int_0^\infty
 z^{N-2}(1+z)^{N(t-1)}(z+a)^{-Nt}\,dz.
\]
Split the integral at $a$ and $1$. On $(0,1)$ one has
$(1+z)^{N(t-1)}\asymp_{N,T}1$ and $z+a\asymp\max\{z,a\}$.
On $(1,\infty)$ the integrand is comparable to $z^{-2}$.
With $s=-\log z$ on $(a,1)$, this gives
\[
 I_L(t)\asymp_{N,T}
 1+e^{qLk}+\int_0^{qL}e^{ks}\,ds.
\]
In particular,
\[
 c_{N,T}e^{qL\max\{k,0\}}
 \leq I_L(t)
 \leq C_{N,T}(1+L)e^{qL\max\{k,0\}}.
\]
Taking logarithms and using
$S(tw_\lambda)=\log I_L(t)-t\int\xi_L\,d\mu$ gives the entropy
estimate.

The radial eigenvalue of $A_U$ is $(N-1)|U'|^{N-2}$. Consequently,
\[
 B_U(w_\lambda)
 =(N-1)|\mathbb S^{N-1}|(Nq)^N
 \int_{\mathbb R}h(s)^{N-2}d_L(s)^2\,ds.
\]
For $N>2$, the integrable function $h^{N-2}(1-h)^2$ dominates the
integrand. Since $h'=qh(1-h)$, dominated convergence gives
\[
 \int h^{N-2}d_L^2\,ds
 \longrightarrow\frac1q\int_0^1z^{N-3}(1-z)\,dz
 =\frac1{q(N-1)(N-2)}.
\]
For the moving weight, the Lipschitz bound on $[0,1]^2$ gives
\[
 \left\|h(\cdot+L)^{N-2}d_L^2-H(\cdot+L)^{N-2}D_L^2\right\|_1
 \le C_N\bigl(\|h-H\|_1+\|d_L-D_L\|_1\bigr).
\]
Hence
\[
 \int_{\mathbb R}h(s+L)^{N-2}d_L^2\,ds
 =\int_{\mathbb R}H(s+L)^{N-2}D_L^2\,ds+O_N(1)=L+O_N(1).
\]
Since $(N-1)|\mathbb S^{N-1}|(Nq)^N=N^2M$, this yields the stated
asymptotic for $B_{U_{\lambda,0}}(w_\lambda)$.
\end{proof}

\begin{remark}
For fixed $t\neq(N-1)/N$, the expression for $I_L(t)$ gives an
$O_{N,t}(1)$ entropy error. At $t_c=(N-1)/N$, it gives
$I_L(t_c)\asymp_N1+L$, and hence
\[
 \mathcal D_N(t_cw_\lambda)
 =qt_c^NL-\log L+O_N(1).
\]
At $t=0,1$ the deficit vanishes exactly.
\end{remark}

\begin{proposition}[Failure of both fixed-weight estimates]\label{prop:fixed-weight}
Let $N\geq3$ and set
\[
 r_0(u)=\inf_{w\in\mathcal M}\{B_U(u-w)+P(u-w)\}.
\]
Then
\[
 \inf_{u\in X\setminus\mathcal M}\frac{\mathcal D_N(u)}{r_0(u)}=0,
 \qquad
 \sup_{u\in X\setminus\mathcal M}\frac{\mathcal D_N(u)}{r_0(u)}=\infty.
\]
More precisely, let $0\ne\psi\in C_c^\infty(\{1<|x|<2\})$,
$\lambda=\varepsilon^2$, and $v_\varepsilon=w_\lambda+\varepsilon\psi$.
As $\varepsilon\downarrow0$,
\[
 \mathcal D_N(v_\varepsilon)
   =\frac{P(\psi)}{NM}\varepsilon^N+o(\varepsilon^N),
 \qquad
 r_0(v_\varepsilon)=B_U(\psi)\varepsilon^2+o(\varepsilon^2).
\]
\end{proposition}
\begin{proof}
Lemma~\ref{lem:bubble-orbit-sobolev} gives $r_0(u)\geq d_N(u)^N>0$
off $\mathcal M$. Put $K=\operatorname{supp}\psi$ and
$d\mu_\lambda=e^{U_{\lambda,0}}dx/M$. The Bregman identity in
Lemma~\ref{lem:invariance} gives
\[
 \mathcal D_N(v_\varepsilon)
 =\frac1{NM}\int_K R_N(\nabla U_{\lambda,0},\varepsilon\nabla\psi)\,dx
 -\left(\log\int e^{\varepsilon\psi}\,d\mu_\lambda
                       -\varepsilon\int\psi\,d\mu_\lambda\right).
\]
We have $\|\nabla U_{\lambda,0}\|_\infty\leq C\lambda=o(\varepsilon)$.
By homogeneity and dominated convergence,
\[
 \varepsilon^{-N}\int_K R_N(\nabla U_{\lambda,0},\varepsilon\nabla\psi)\,dx
 =\int_K R_N(\varepsilon^{-1}\nabla U_{\lambda,0},\nabla\psi)\,dx
 \longrightarrow P(\psi).
\]
Call the entropy in parentheses $S_\lambda$. Jensen's inequality
and $\log z\leq z-1$ give
\[
 0\leq S_\lambda
 \leq\int_K(e^{\varepsilon\psi}-1-\varepsilon\psi)\,d\mu_\lambda
 \leq C_\psi\varepsilon^2\mu_\lambda(K)
 =O(\varepsilon^2\lambda^N)=o(\varepsilon^N).
\]
Indeed, $d\mu_\lambda/dx\leq\lambda^N/|B_1|$.

Testing $r_0$ at $w_\lambda$ gives
\[
 r_0(v_\varepsilon)\leq
 \varepsilon^2 B_U(\psi)+\varepsilon^N P(\psi).
\]
Choose $h=h_{\lambda',a'}$ with
$B_U(v_\varepsilon-h)+P(v_\varepsilon-h)\leq r_0(v_\varepsilon)+\varepsilon^3$.
Then $P(v_\varepsilon-h)=O(\varepsilon^2)$ and
\[
 \|\nabla (h_{\lambda',a'}-w_\lambda)\|_N
 \leq O(\varepsilon^{2/N})+\varepsilon\|\nabla\psi\|_N=o(1).
\]
Under $y=\lambda x$, the left-hand side equals
$\|\Phi(\log(\lambda'/\lambda),\lambda a')\|_N$.
By Lemma~\ref{lem:bubble-orbit-sobolev},
$\lambda'/\lambda\to1$ and $\lambda a'\to0$. In particular,
$\|\nabla U_{\lambda',a'}\|_\infty\leq C\lambda'=O(\varepsilon^2)$.
On $K$ we have uniformly
\[
 \frac{\nabla(v_\varepsilon-h_{\lambda',a'})}{\varepsilon}
 =\nabla\psi+
   \frac{\nabla U_{\lambda,0}-\nabla U_{\lambda',a'}}{\varepsilon}
 \longrightarrow\nabla\psi .
\]
Since $P\geq0$ and $A_U$ is bounded on $K$,
\[
 \liminf_{\varepsilon\downarrow0}\frac{r_0(v_\varepsilon)}{\varepsilon^2}
 \geq\lim_{\varepsilon\downarrow0}\int_K A_U
 \frac{\nabla(v_\varepsilon-h)}{\varepsilon}\cdot
 \frac{\nabla(v_\varepsilon-h)}{\varepsilon}\,dx
 =B_U(\psi)>0 .
\]
The two expansions yield $\mathcal D_N(v_\varepsilon)/r_0(v_\varepsilon)
\sim\varepsilon^{N-2}P(\psi)/(NM B_U(\psi))\to0$.

For the supremum fix $0<\varepsilon<1$ and take
$u_{\varepsilon,L}=(1+\varepsilon)w_{e^L}$.
Since $1+\varepsilon>(N-1)/N$, Proposition~\ref{prop:dilation-profile-test}
and the estimate for $I_L(1+\varepsilon)$ give
\[
 \begin{aligned}
 r_0(u_{\varepsilon,L})
 &\leq\varepsilon^2 B_U(w_{e^L})+\varepsilon^NP(w_{e^L})
 =NMq\varepsilon^NL+O_{N,\varepsilon}(1),\\
 \mathcal D_N(u_{\varepsilon,L})
 &=q\big((1+\varepsilon)^N-1-N\varepsilon\big)L
     +O_{N,\varepsilon}(1).
 \end{aligned}
\]
The deficit is positive for large $L$. Taking first $L\to\infty$
and then $\varepsilon\downarrow0$ gives
\[
 \liminf_{L\to\infty}
 \frac{\mathcal D_N(u_{\varepsilon,L})}{r_0(u_{\varepsilon,L})}
 \geq\frac{(1+\varepsilon)^N-1-N\varepsilon}{NM\varepsilon^N}
 \sim\frac{N-1}{2M}\varepsilon^{2-N}\to\infty .
\]
\end{proof}

\section*{Data availability}
No datasets were generated or analyzed in this study.

\section*{Declaration of generative AI and AI-assisted technologies in the manuscript preparation process}
During the preparation of this manuscript, the authors used ChatGPT (OpenAI) to improve the clarity of the exposition.
They also used it to check proof steps and to assist with the
four-dimensional test in Lemma~\ref{lem:half-space-pair} and
Proposition~\ref{prop:four-positive}, the construction in
Proposition~\ref{prop:fixed-measures} and the estimates in
Theorem~\ref{thm:quantitative-scales}.
The authors reviewed and edited all suggested changes and take full responsibility for the content of the manuscript.

\end{document}